\documentclass[11pt,reqno,english]{amsart}
\usepackage[T1]{fontenc}
\usepackage[latin9]{inputenc}
\usepackage{color}
\definecolor{corr}{rgb}{0.929688, 0.109375, 0.550781}
\usepackage{babel}
\usepackage{mathtools}
\usepackage{bm}
\usepackage{amstext}
\usepackage{amsthm}
\usepackage{amssymb}
\usepackage{stmaryrd}
\usepackage{geometry}
\usepackage{setspace}
\usepackage{esint}
\usepackage[pdfusetitle,
 bookmarks=true,bookmarksnumbered=false,bookmarksopen=false,
 breaklinks=false,pdfborder={0 0 1},backref=section,colorlinks=false]
 {hyperref}

\makeatletter
\numberwithin{equation}{section}
\numberwithin{figure}{section}

\usepackage{babel}
\usepackage{mathrsfs}
\usepackage{bm}
\usepackage{amsbsy}
\usepackage{amstext}
\usepackage{cite}
\usepackage{tikz}
\usetikzlibrary[patterns]
\usetikzlibrary{arrows.meta}
\usetikzlibrary{mindmap}
\usetikzlibrary{decorations.pathreplacing}
\definecolor{diffadd}{rgb}{0.8,0,0.8}
\definecolor{diffdel}{rgb}{1,0.5,0}

\ifdefined\showcaptionsetup
\fi

\theoremstyle{plain}
\newtheorem{thm}{\protect\theoremname}[section]
\newtheorem{prop}[thm]{\protect\propositionname}
\newtheorem{lem}[thm]{\protect\lemmaname}

\newtheorem{assumption}[thm]{\protect\assumptionname}

\theoremstyle{remark}
\newtheorem{rem}[thm]{\protect\remarkname}

\newtheorem*{notation*}{\protect\notationname}
\newtheorem*{acknowledgement*}{\protect\acknowledgementname}

\theoremstyle{definition}
\newtheorem{defn}[thm]{\protect\definitionname}

\providecommand{\acknowledgementname}{Acknowledgement}
\providecommand{\assumptionname}{Assumption}
\providecommand{\definitionname}{Definition}
\providecommand{\lemmaname}{Lemma}
\providecommand{\propositionname}{Proposition}
\providecommand{\corollaryname}{Corollary}
\providecommand{\remarkname}{Remark}
\providecommand{\theoremname}{Theorem}
\providecommand{\notationname}{Notation}

\newcommand{\mf}[1]{{\mathfrak #1}}

\ifdefined\showcaptionsetup
 \PassOptionsToPackage{caption=false}{subfig}
\fi
\usepackage{subfig}
\makeatother

\providecommand\theoremname{Theorem}
\providecommand\remarkname{Remark}
\providecommand\lemmaname{Lemma}
\providecommand\definitionname{Definition}
\providecommand\propositionname{Proposition}
\begin{document}
\title[Metastability for Parabolic Equations with Slowly Varying Drift]{Metastability for One-Dimensional Parabolic Equations with Slowly Varying Drift}
\author{Claudio Landim, Jungkyoung Lee}
\begin{abstract}
	We study the small-diffusivity limit of one-dimensional backward parabolic equations with drift generated by slowly varying double-well or multiple-well potentials.
	Away from critical switching times, the solution converges to the terminal datum evaluated at an explicitly determined local minimum of the potential at the terminal time.
	We obtain this result through a deterministic model reduction for the associated small-noise diffusions, which remains valid even when the number of transitions between wells diverges.
	We also identify regimes in which the rescaled transition times are asymptotically deterministic.
	The double-well and spatially periodic multiple-well settings are related to stochastic resonance and persistent currents, respectively.
	The proofs compare time-inhomogeneous diffusions with suitable time-homogeneous processes.
\end{abstract}

\address{C. Landim. IMPA, Brazil and Univ. Rouen Normandie, CNRS, France.}
\email{landim@impa.br}
\address{J. Lee. Department of Mathematics Education, Inha University, Republic
of Korea.}
\email{jungkyoung@inha.ac.kr}
\maketitle

\section{Introduction}

Let $U:\mathbb{R}\times\mathbb{R}\to\mathbb{R}$ be a smooth, time-dependent potential.
We consider the one-dimensional time-inhomogeneous backward parabolic equation with terminal condition:
\begin{equation}
	\begin{cases}
		\partial_{t}u^{T}_{\epsilon}(t,x)-\,\partial_{x}U(t/\theta_{\epsilon},x)\,\partial_{x}u^{T}_{\epsilon}(t,x)+\epsilon\,\partial_{xx}u^{T}_{\epsilon}(t,x)=0, & t<\theta_{\epsilon}T,\\
		u^{T}_{\epsilon}(\theta_{\epsilon}T,x)=g(x),
	\end{cases}\label{e: PDE}
\end{equation}
where $T\in\mathbb{R}$ is the rescaled terminal time,
$(\theta_{\epsilon})_{\epsilon>0}$ is a family of positive real numbers,
and $g:\mathbb{R}\to\mathbb{R}$ is a bounded continuous function.
Throughout the article, $u_\epsilon^T$ denotes the unique bounded classical solution of \eqref{e: PDE}.
We study its asymptotic behavior as $\epsilon\to0$ in the regime $\theta_\epsilon\to\infty$,
in which the drift varies slowly in time.

\subsection*{Diffusion processes}
To represent $u_\epsilon^T$ probabilistically, we introduce a family of diffusions indexed by the initial time $s$ and position $x$. 
For  $s,x\in\mathbb{R}$, consider the stochastic differential equation
\begin{equation}
	\begin{cases}
		{\rm d}\bm{x}^{s,x}_{\epsilon}(t)=-\partial_{x}U\left(s+t/\theta_{\epsilon},\bm{x}^{s,x}_{\epsilon}(t)\right){\rm d}t+\sqrt{2\epsilon}{\rm d}B_{t}, & t\ge0,\\
		\bm{x}^{s,x}_{\epsilon}(0)=x,
	\end{cases}\label{e: SDE}
\end{equation}
where $(B_{t})_{t\ge0}$ is a standard Brownian motion, and $\epsilon>0$ represents the temperature.
When $s=0$, we write $\bm{x}_{\epsilon}^{x}=\bm{x}_{\epsilon}^{0,x}$.
Let $\mathbb{P}$ be the probability measure associated with
$(B_t)_{t\ge0}$ and $\mathbb{E}$ the corresponding expectation.

Since $U$ is smooth, the SDE \eqref{e: SDE} admits a unique strong solution up to its explosion time.
Throughout this article, we assume that for every compact interval $I\subset\mathbb{R}$, there exists a constant $C_I>0$ such that
\begin{equation}
	-x\partial_x U(t,x)\le C_I(1+x^2)
	\qquad\text{for all }(t,x)\in I\times\mathbb{R}.\label{e: nonex}
\end{equation}
Under this assumption, a standard Lyapunov argument with
$V(x)=1+x^2$ shows that the solution of \eqref{e: SDE} is nonexplosive for every $\epsilon>0$ and $(s,x)\in\mathbb{R}^2$ (see, e.g., \cite[Theorem~10.2.1]{SV}).

Nonexplosion, together with the smoothness of the coefficients and the positivity of $\epsilon$, allows us to apply \cite[Proposition~2.3]{BS} on each finite time interval ending at $\theta_\epsilon T$ to obtain a unique bounded classical solution $u_\epsilon^T$ of \eqref{e: PDE}.
By It\^{o}'s formula and localization (cf.~the proof of \cite[Theorem~5.7.6]{KS}), this solution satisfies
\begin{equation}
	u^{T}_{\epsilon}(\theta_\epsilon s,x)=\mathbb{E}\left[g(\bm{x}^{s,x}_{\epsilon}(\theta_{\epsilon}(T-s)))\right] \quad ; \quad s<T.\label{e: sol_probabilistic}
\end{equation}
Since $g$ is bounded and continuous, it suffices to determine the limiting distribution of $\bm{x}_\epsilon^{s,x}(\theta_\epsilon(T-s))$ to obtain the limit of $u_\epsilon^T(\theta_\epsilon s,x)$.

To illustrate, take a frozen Morse potential $U(t,x)=U_0(x)$ with multiple local minima and confining quadratic tails. At low temperatures (as $\epsilon\to0$), the diffusion remains near a local minimum for a long time before moving to another
well.  More precisely, by the Freidlin--Wentzell theory \cite{FW}, if
the process starts at the minimum of a well of barrier height $D>0$,
its exit time $\tau_{\epsilon}$ from this well satisfies
$\epsilon\log\mathbb{E}[\tau_{\epsilon}]\to D$ as $\epsilon\to0$.  To
study the interplay between these exponential time-scales and the slow
variation of $U$, we assume
\begin{equation}
	\mathfrak{A}:=\lim_{\epsilon\to0}\epsilon\log\theta_{\epsilon}\in(0,\infty)\,,\quad\text{that is},\quad\theta_{\epsilon}=e^{(\mathfrak{A}+o(1))/\epsilon}.\label{e: period}
\end{equation}

Accordingly, we speed up time by $\theta_{\epsilon}$: at the rescaled
time $t$, the process $\bm{x}^{x}_{\epsilon}(\theta_{\epsilon}t)$
evolves in the potential $U(t,\cdot)$, which does not depend on
$\epsilon$.  On a short interval of rescaled time around
$s\in\mathbb{R}$, the potential is almost frozen, and the process
behaves as the time-homogeneous diffusion with potential $U(s,\cdot)$,
which we call the frozen dynamics.  Applying the exit-time asymptotics
above to the frozen dynamics, we obtain from \eqref{e: period} that
the exit time $\tau_{\epsilon}$ from a well of barrier height $D$
satisfies
\[
\lim_{\epsilon\to0}\frac{\mathbb{E}[\tau_{\epsilon}]}{\theta_{\epsilon}}=\begin{cases}
\infty & \text{if}\ D>\mathfrak{A},\\
0 & \text{if}\ D<\mathfrak{A}.
\end{cases}
\]
This suggests the following picture on the time-scale
$\theta_{\epsilon}$.  As long as the barrier heights of the well
occupied by the process remain above $\mathfrak{A}$, the process stays
in this well, close to its moving minimum.  When the barrier height of
the occupied well falls below $\mathfrak{A}$, the process leaves the
well in a time negligible with respect to $\theta_{\epsilon}$.  The
level $\mathfrak{A}$ thus acts as a critical barrier height.

This picture does not locate the process when both wells of a double-well potential have barrier heights smaller than $\mathfrak{A}$, since the process then jumps back and forth between them.
Another mechanism takes over in this case.
The relaxation time of the frozen dynamics is governed by the barrier height of the shallower well (cf.~\cite{BGK}) and is therefore much shorter than $\theta_{\epsilon}$.
At each rescaled time $t$, the process should thus be approximately distributed according to the Gibbs measure proportional to $e^{-U(t,x)/\epsilon}{\rm d}x$. At phases when the wells have different
depths, this measure concentrates near the minimum of the deeper well, that is, the well whose minimum has the lower potential value.

\subsection*{Physical motivation}
Our two examples illustrate how slowly varying potentials can
give rise to qualitatively different patterns of metastable motion.
In
the double-well setting, $U$ is periodic in time and, for each $t$,
the potential $U(t,\cdot)$ has exactly two wells, separated by a local
maximum.  This is the framework of \emph{stochastic resonance}, a
phenomenon in which a suitable noise intensity amplifies the periodic
response of a system.  Stochastic resonance was introduced in
stochastic climate models to explain the (long) periodicity of glacial
cycles \cite{BPSV,BSV} and has since been extensively studied; see the
monograph \cite{HIPP} for a comprehensive account.

In the multiple-well setting, $U(t,\cdot)$ has infinitely many wells,
the main example being a potential that is periodic both in time and
in space.  In this example, the diffusion can be regarded as a process
on the one-dimensional torus whose frozen dynamics is reversible with
respect to its Gibbs measure.  Nevertheless, under suitable conditions
on the barrier heights, the slow modulation of the potential induces a
directed motion from well to well.  This motion is a metastable
version of the \emph{persistent currents} of condensed-matter
physics.
Examples include currents persisting without an
applied voltage, as in a mesoscopic normal-metal ring threaded by a
magnetic flux \cite{BIL83,LDDB}, and currents produced by the mechanism
of \emph{stochastic pumps}, a related nonequilibrium phenomenon in
which a temporal modulation of the environment induces a nonzero net
current although, as here, the frozen dynamics satisfies detailed
balance \cite{HJ09,Par98,RSJ16}.

\subsection*{The state of the art}

For time-independent potentials, the metastable behavior of small-noise diffusions is by now understood far beyond the exit-time asymptotics recalled above.
Sharp spectral asymptotics and the exponential law of suitably rescaled transition times are available \cite{BGK,LpM}, while scaling limits \cite{RS} and model reductions on all metastable time-scales \cite{LLS1,LLS2} describe the diffusion through finite-state Markov chains whose states correspond to sets of local minima.
In a related time-homogeneous setting, Freidlin and Koralov
\cite{FK26} identified the metastable distributions of small
perturbations of degenerate diffusions and derived the asymptotics of solutions to the associated parabolic Cauchy problem on
different time-scales.

For slowly varying potentials, Freidlin \cite{Freidlin} used large deviation theory to describe stochastic resonance as quasi-deterministic metastable switching, in the spirit of the heuristics above, and obtained convergence in probability in a time-occupation sense on exponential time-scales.
Berglund and Gentz \cite{BerGen} developed a sample-path approach for periodically modulated double-well potentials, identifying a critical noise intensity and showing that transitions are concentrated in time windows around the times of minimal barrier height.
For a double-well potential modulated by a slowly varying
stochastic phase, Berglund \cite{Ber21} established an
Eyring--Kramers law for the mean transition time between
the two wells for a range of forcing frequencies.

Another line of research concerns the characterization of stochastic resonance and its robustness under model reduction.
Imkeller and Pavlyukevich \cite{ImkPav} compared the periodically forced diffusion with a reduced two-state Markov chain describing the inter-well transitions, and studied optimal tuning through spectral power amplification (SPA), which measures the spectral energy of the averaged trajectory at the forcing frequency.
They showed that the diffusion and the reduced chain can have different SPA tuning patterns, because SPA is sensitive to intra-well fluctuations.
Herrmann and Imkeller \cite{HerIm} proposed a more robust
criterion based on the probabilities of transitions within
prescribed time windows.

Freidlin and Koralov \cite{FK17} studied exit-time and exit-location asymptotics for small-noise diffusions with slowly evolving drift and diffusion coefficients.
A rate description of Fokker--Planck processes with slowly varying parameters was derived in \cite{TL}.
Finally, time-dependent parabolic equations have been studied through evolution families and their long-time asymptotics \cite{KLL,LLZ}.

\subsection*{Novelty of the article}

One of the main results of this article is the characterization of the asymptotic behavior of the solution to the parabolic equation \eqref{e: PDE}, even in regimes where the number of transitions between wells diverges as $\epsilon\to0$.

Descriptions based on exit and transition times, such as those in \cite{Freidlin,ImkPav}, capture the mechanism of metastable transitions.
They do not, however, directly provide the fixed-time distributions needed to determine the asymptotic behavior of the PDE solution.
Nor do they apply directly in regimes where the number of transitions diverges.
The key to our analysis is that model reduction remains valid even in such regimes.

\smallskip{}
\noindent\emph{Model reduction.} Theorems~\ref{t: main_reduction1} and \ref{t: main_reduction2} establish the convergence of the finite-dimensional distributions of the rescaled process $\bm{x}^{x}_{\epsilon}(\theta_{\epsilon}\,\cdot\,)$, thus extending the model reduction of the time-homogeneous case to slowly varying potentials.
In contrast with that case, the limit is deterministic: at any finite collection of rescaled times, away from certain critical switching times, the process is found, with probability tending to one, near local minima determined explicitly by the initial position, the barrier heights, and the level $\mathfrak{A}$.
In the double-well setting, four barrier-height thresholds distinguish at most five regimes  with qualitatively different behaviors (cf. Theorem~\ref{t: main_reduction1}).
The symmetric example of Section~\ref{sec_sym} has three regimes: a subcritical regime, in which no transition occurs on bounded intervals of rescaled time; an intermediate regime, in which, after a possible initial transition, the process switches wells twice per period, once in each direction; and a supercritical regime, in which the process is found at fixed times in the deeper well.
The intermediate regime is the one associated with stochastic resonance.

\smallskip{}
\noindent\emph{Transition times.} In the multiple-well setting and in the double-well
regimes covered by Theorem~\ref{t: transition1}, the
rescaled transition times converge in probability to deterministic values that may be infinite (Theorems~\ref{t: transition1} and \ref{t:
transition3}), in contrast with the exponential law of the
time-homogeneous case.  In the multiple-well setting, the process
moves asymptotically only to the right, one well at a time.

When $\mathfrak{A}$ exceeds the common barrier height of the two wells at one of the times at which they have the same depth, there are intervals of rescaled time on which both barrier heights are smaller than $\mathfrak{A}$, and the number of transitions on such intervals diverges as $\epsilon\to0$
(Theorem~\ref{t: transition2}).
Despite this divergence, model reduction remains valid:
at each fixed rescaled time away from the critical switching times,
the location of the process is still asymptotically deterministic (Theorem~\ref{t: main_reduction1}).

\smallskip{}
\noindent\emph{Parabolic equations.}
The solution $u^{T}_{\epsilon}$ of the backward parabolic equation \eqref{e: PDE},
with terminal condition $g$ at time $\theta_{\epsilon}T$, satisfies $u^{T}_{\epsilon}(\theta_\epsilon s,x) =\mathbb{E}[g(\bm{x}^{s,x}_{\epsilon} (\theta_{\epsilon}(T-s)))]$.
Hence, the convergence of the finite dimensional distributions yields the limit of $u^{T}_{\epsilon}(\theta_\epsilon s,x)$ (Theorems~\ref{t: PDE1} and \ref{t: PDE2}).

Our model reduction results allow us to determine the limit of
$u^{T}_{\epsilon}(\theta_\epsilon s,x)$ even in regimes where
the number of transitions diverges.
In all regimes covered by Theorems~\ref{t: PDE1} and \ref{t: PDE2},
this limit is given by the value of $g$ at the local minimum of the well occupied by the process at the rescaled time $T$.
This yields a unified description of the asymptotic behavior of
the solution to the parabolic equation across the different metastable regimes.

\smallskip{}
\noindent\emph{Comparison method.}
To make the frozen-potential heuristics rigorous, we adapt the comparison method of Herrmann and Imkeller \cite{HerIm}.
In particular, we extend this method to potentials whose critical points vary with time and to the multiple-well setting.
On short intervals of rescaled time, we construct two time-independent potentials whose drifts bound $-\partial_{x}U$ from below and from above on a compact spatial interval, and whose wells have approximately the same barrier heights as those of $U$.
By the comparison principle for one-dimensional SDEs driven by the same Brownian motion, the time-inhomogeneous diffusion is squeezed between the two associated time-homogeneous diffusions until it leaves this interval.
This reduces the analysis to time-homogeneous estimates: the exit-time asymptotics recalled above, ODE approximations \cite{FW}, and the finite-dimensional convergence of \cite{LLS1,LLS2}.
The last ingredient locates the process in the deeper well once the barrier height of the shallower well falls below $\mathfrak{A}$, in particular when transitions are frequent.

\smallskip
The article is organized as follows.
In Section~\ref{sec: glance}, we illustrate the main results in two particular cases, relate them to stochastic resonance and persistent currents, and state the corresponding results for parabolic equations.
In Section~\ref{sec: model}, we introduce the general double-well and multiple-well settings and state the main results.
The proofs are presented in Sections~\ref{sec: main}--\ref{sec: pf} and Appendix~\ref{app_LR}; an outline is given at the end of Section~\ref{sec: model}.

\begin{notation*}
	We collect notation used throughout the article.
	\begin{itemize}
		\item For $a,b\in\mathbb{R}$,
		\[
		\llbracket a,b\rrbracket:=[a,b]\cap\mathbb{Z} \quad \text{and} \quad \llbracket a,\infty\rrbracket:=[a,\infty)\cap\mathbb{Z}.
		\]
		\item For two families of positive real numbers $(\alpha_\epsilon)_{\epsilon>0}$ and $(\beta_\epsilon)_{\epsilon>0}$ such that $\lim_{\epsilon\to0}\alpha_\epsilon/\beta_\epsilon=0$, we write
		\[
		\alpha_\epsilon \prec \beta_\epsilon \quad \text{or} \quad \beta_\epsilon \succ \alpha_\epsilon.
		\]
		\item For $a_{1},\dots,a_{n}\in\mathbb{R}$,
		\[
		a_{1}\vee\cdots\vee a_{n}:=\max\{a_{1},\,\dots,\,a_{n}\},\quad  a_{1}\wedge\cdots\wedge a_{n}:=\min\{a_{1},\,\dots,\,a_{n}\}.
		\]
		\item For $a\in\mathbb{R}$,
		\[
		[a]:=\sup\{n\in\mathbb{Z}:n\le a\}.
		\]
		\item We adopt the conventions $\sup\varnothing=-\infty$ and $\inf\varnothing=\infty$.
		\item For a family of random variables $(Z_\epsilon)_{\epsilon>0}$ and $a\in[-\infty,\infty]$, we write
		\[
		Z_\epsilon \xrightarrow{\mathbb{P}} a
		\]
		if $(Z_\epsilon)_{\epsilon>0}$ converges in probability to $a$, i.e., for every $r>0$,
		\[
		\begin{cases}
			\lim_{\epsilon\to0}\mathbb{P}\left[|Z_\epsilon-a|>r\right]=0\  & \text{if}\ a\in\mathbb{R},\\ 
			\lim_{\epsilon\to0}\mathbb{P}\left[Z_\epsilon<r\right]=0\ & \text{if}\ a=\infty,\\
			\lim_{\epsilon\to0}\mathbb{P}\left[Z_\epsilon>-r\right]=0\ & \text{if}\ a=-\infty.
		\end{cases}
		\]
	\end{itemize}
\end{notation*}

\section{A first glance at the main results: particular cases}\label{sec: glance}

In this section, we illustrate the main results through two special cases.
\subsection{Symmetric potential}\label{sec_sym}

Let $V:\mathbb{R}\to\mathbb{R}$ be smooth and symmetric:
\[
V(-x)=V(x)\quad\text{for all}\ x\in\mathbb{R}.
\]
Suppose that there exists $\mathfrak{z}>0$ such that 
\begin{equation}
	V'\ \text{is strictly increasing on each of}\ (-\infty,-\mathfrak{z})\ \text{and}\ (\mathfrak{z},\infty),\ \text{and strictly decreasing on}\ (-\mathfrak{z},\mathfrak{z}).\label{V-z}
\end{equation}
By symmetry, $V'$ is odd and $V'(0)=0$. By \eqref{V-z}, its maximum on
$(-\infty,0)$ and minimum on $(0,\infty)$ occur at $-\mathfrak{z}$ and
$\mathfrak{z}$, respectively. 

\begin{figure}
	\centering \begin{tikzpicture}[x=4cm,y=5cm]
		% Model: V'(x)=x^3-x, so that z=1/sqrt(3) and A_max=V'(-z)=2/(3sqrt(3)).
		% Here A=0.2; the critical points of V_A solve V'(x)=-A.
		\def\Aval{0.2}
		\def\Amax{0.3849}
		\def\zz{0.5774}
		\def\mMinus{-1.0880}
		\def\sigA{0.2091}
		\def\mPlus{0.8789}
		
		% D_A^- and D_A^+: areas between the graph of V' and the line y=-A
		\fill[gray!25] plot[domain=\mMinus:\sigA,samples=100] (\x,{\x*\x*\x-\x}) -- cycle;
		\fill[gray!25] plot[domain=\sigA:\mPlus,samples=100] (\x,{\x*\x*\x-\x}) -- cycle;
		
		% axes
		\draw[->] (-1.32,0) -- (1.38,0) node[right] {$x$};
		\draw[->] (0,-0.66) -- (0,0.74);
		
		% the line y=-A and the levels A_max=V'(-z), -A_max=V'(z)
		\draw (-1.26,-\Aval) -- (1.26,-\Aval);
		\node[below left] at (0,-\Aval) {$-A$};
		\draw[dashed] (-\zz,\Amax) -- (0,\Amax) node[right] {$A_{\max}$};
		\draw[dashed] (\zz,-\Amax) -- (0,-\Amax) node[left] {$-A_{\max}$};
		
		% graph of V'
		\draw[line width=0.4mm] plot[domain=-1.22:1.22,samples=200,smooth] (\x,{\x*\x*\x-\x}) node[right] {$V'$};
		
		% critical points of V_A: m_A^- < sigma_A < m_A^+
		\foreach \xc/\lab in {\mMinus/\mathfrak{m}^{-}_{A}, \sigA/\sigma_{A}, \mPlus/\mathfrak{m}^{+}_{A}} {
			\draw[dashed] (\xc,-\Aval) -- (\xc,0);
			\fill (\xc,-\Aval) circle (1.5pt);
			\node[above] at (\xc,0) {$\lab$};
		}
		
		% barrier heights
		\node at (-0.5,0.16) {$D^{-}_{A}$};
		\node at (0.55,-0.29) {$D^{+}_{A}$};
	\end{tikzpicture}\caption{Graph of $V'$ and of the line at height $-A$, for some $A\in(0,A_{\max})$.
		The critical points $\mathfrak{m}^{-}_{A}<\sigma_{A}<\mathfrak{m}^{+}_{A}$ of $V_{A}$ are the solutions of $V'(x)=-A$.
		Since $D^{-}_{A}=\int_{\mathfrak{m}^{-}_{A}}^{\sigma_{A}}(V'(x)+A)\,{\rm d}x$ and $D^{+}_{A}=\int_{\sigma_{A}}^{\mathfrak{m}^{+}_{A}}(-V'(x)-A)\,{\rm d}x$,
		the barrier heights are the areas of the two shaded regions.}
	\label{fig_Vprime}
\end{figure}
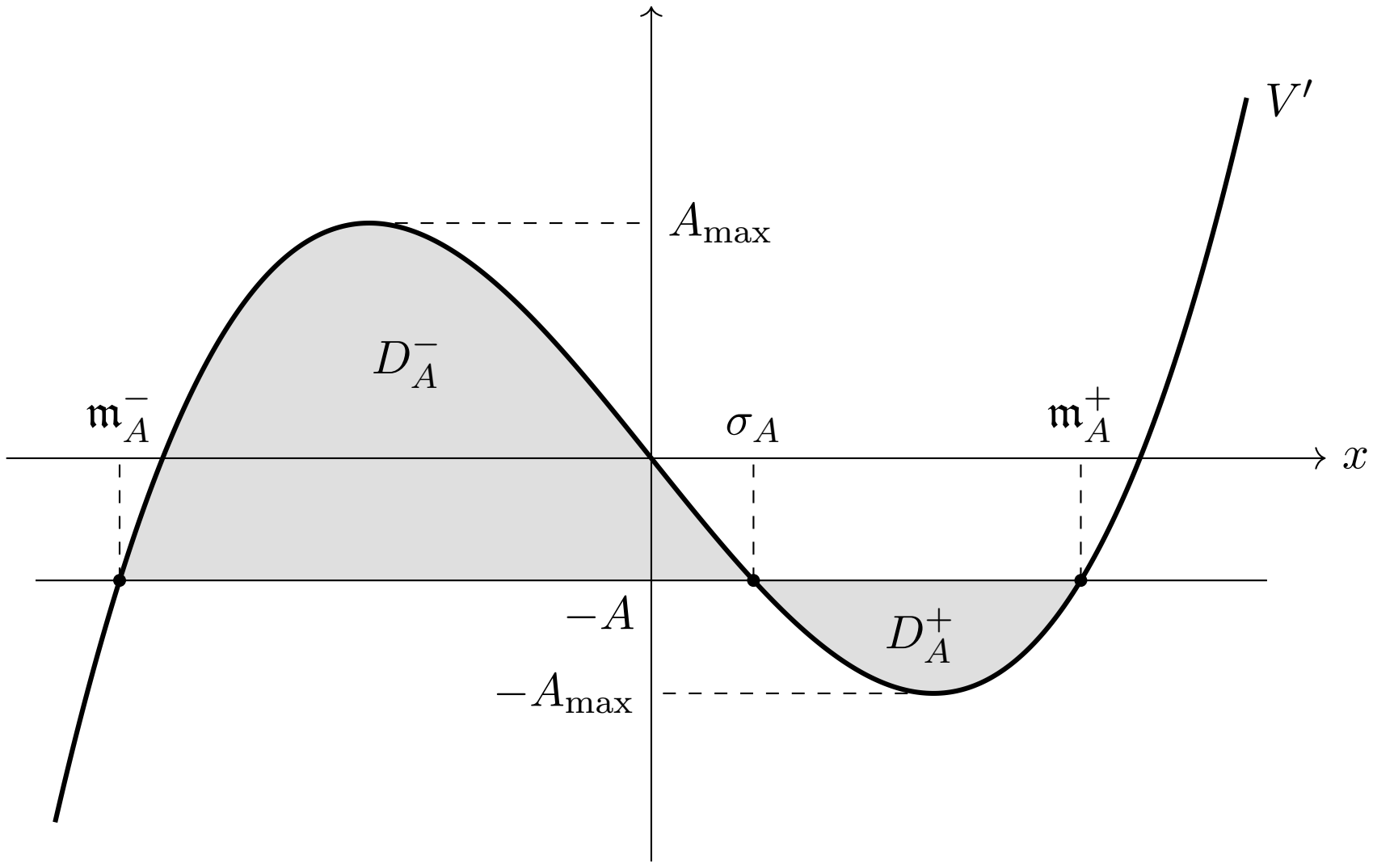

Define
\[
A_{\max}:=\max_{x<0}V'(x)=V'(-\mathfrak{z})>0.
\]
Figure~\ref{fig_Vprime} illustrates these definitions and those introduced below.
By symmetry,
\[
\min_{x>0}V'(x)=V'(\mathfrak{z})=-A_{\max}<0.
\]
Suppose further that 
\begin{equation}
	\lim_{x\to\infty}V'(x)>A_{\max}.\label{V-K}
\end{equation}
By \eqref{V-K} and \eqref{V-z}, $V$ has exactly three critical points:
a local maximum at $0$ and local minima $\pm\mathfrak{m}$, where $\mathfrak{m}>0$.
For $A\in(-A_{\max},A_{\max})$, let $V_{A}$ be the potential defined
by 
\[
V_{A}(x)=V(x)+Ax.
\]
Since $|A|<A_{\max}$, \eqref{V-z} and \eqref{V-K} imply that $V_{A}$
possesses three critical points: local minima $\mathfrak{m}^{-}_{A}<\mathfrak{m}^{+}_{A}$
and a local maximum $\sigma_{A}\in(\mathfrak{m}^{-}_{A},\mathfrak{m}^{+}_{A})$.
For $0<A<A_{\max}$, it holds that 
\[
\mathfrak{m}^{-}_{A}<-\mathfrak{m}<0<\sigma_{A}<\mathfrak{m}^{+}_{A}<\mathfrak{m}.
\]

Denote the barrier heights of the left and right wells of $V_{A}$ by 
\[
D^{\pm}_{A}:=V_{A}(\sigma_{A})-V_{A}(\mathfrak{m}^{\pm}_{A}).
\]
As $A\in(-A_{\max},A_{\max})$ increases,
\begin{equation}
	D^{-}_{A}\ \text{is strictly increasing and}\ D^{+}_{A}\ \text{is strictly decreasing}.\label{D_A}
\end{equation}
Let $-A_{\max}<A_1<A_2<A_{\max}$. By \eqref{V-z},
\[
\mathfrak{m}^-_{A_2}< \mathfrak{m}^-_{A_1} < \sigma_{A_1} <
\sigma_{A_2} < \mathfrak{m}^+_{A_2} < \mathfrak{m}^+_{A_1}.
\]
We claim that $D^-_{A_2} > D^-_{A_1}$ and $D^+_{A_1} >
D^+_{A_2}$. Indeed, since $V'(x)+A_2>0$ on
$(\mathfrak{m}^-_{A_2},\sigma_{A_2})$,
\begin{align*}
	D^-_{A_2} & = \int_{\mathfrak{m}^-_{A_2}}^{\sigma_{A_2}}(V'(x)+A_2){\rm d} x \ge \int_{\mathfrak{m}^-_{A_1}}^{\sigma_{A_1}}(V'(x)+A_2){\rm d} x\\
	& =
        \int_{\mathfrak{m}^-_{A_1}}^{\sigma_{A_1}}(V'(x)+A_1+A_2-A_1){\rm
        d} x \,=\,  D^-_{A_1} + (A_2 - A_1)(\sigma_{A_1} -
        \mathfrak{m}^-_{A_1}) \,>\, D^-_{A_1}\,. 
\end{align*}
Similarly, one shows that $D^+_{A_1} >
D^+_{A_2}$.

By symmetry, $D^{-}_{A}=D^{+}_{-A}$ for all $A\in(-A_{\max},A_{\max})$. In particular,
\begin{equation}
	D^{-}_{0}=D^{+}_{0}.\label{D_0}
\end{equation}

Fix $A_{0}\in(0,A_{\max})$ and $t^{(0)}\in(0,1)$. Let $A:\mathbb{R}\to\mathbb{R}$
be a smooth $1$-periodic function such that\\
\noindent $\bullet$ $A(0)=A_{0}$ and $A(t^{(0)})=-A_{0}$;\\
\noindent $\bullet$ $A'(t)<0$ for $t\in(0,t^{(0)})$ and $A'(t)>0$ for $t\in(t^{(0)},1)$.\\
Thus, $A(\cdot)$ attains its maximum $A_0$ on $\mathbb{Z}$ and minimum $-A_0$ on $t^{(0)}+\mathbb{Z}$.
Let $t^{(1)}<t^{(2)}$ be its two zeros in $(0,1)$:
\[
A(t^{(1)})=A(t^{(2)})=0.
\]
Clearly, $0<t^{(1)}<t^{(0)}<t^{(2)}<1$. 

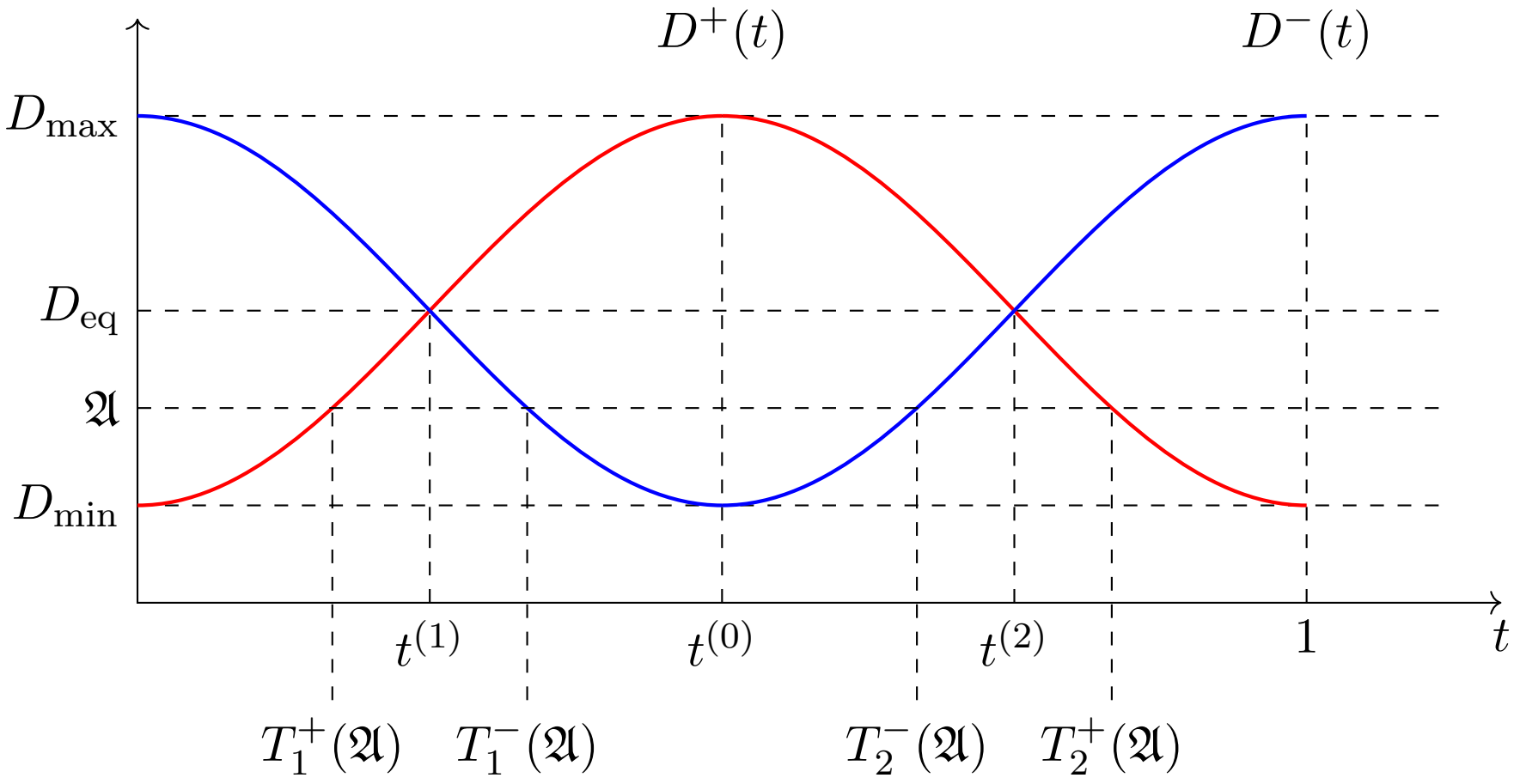
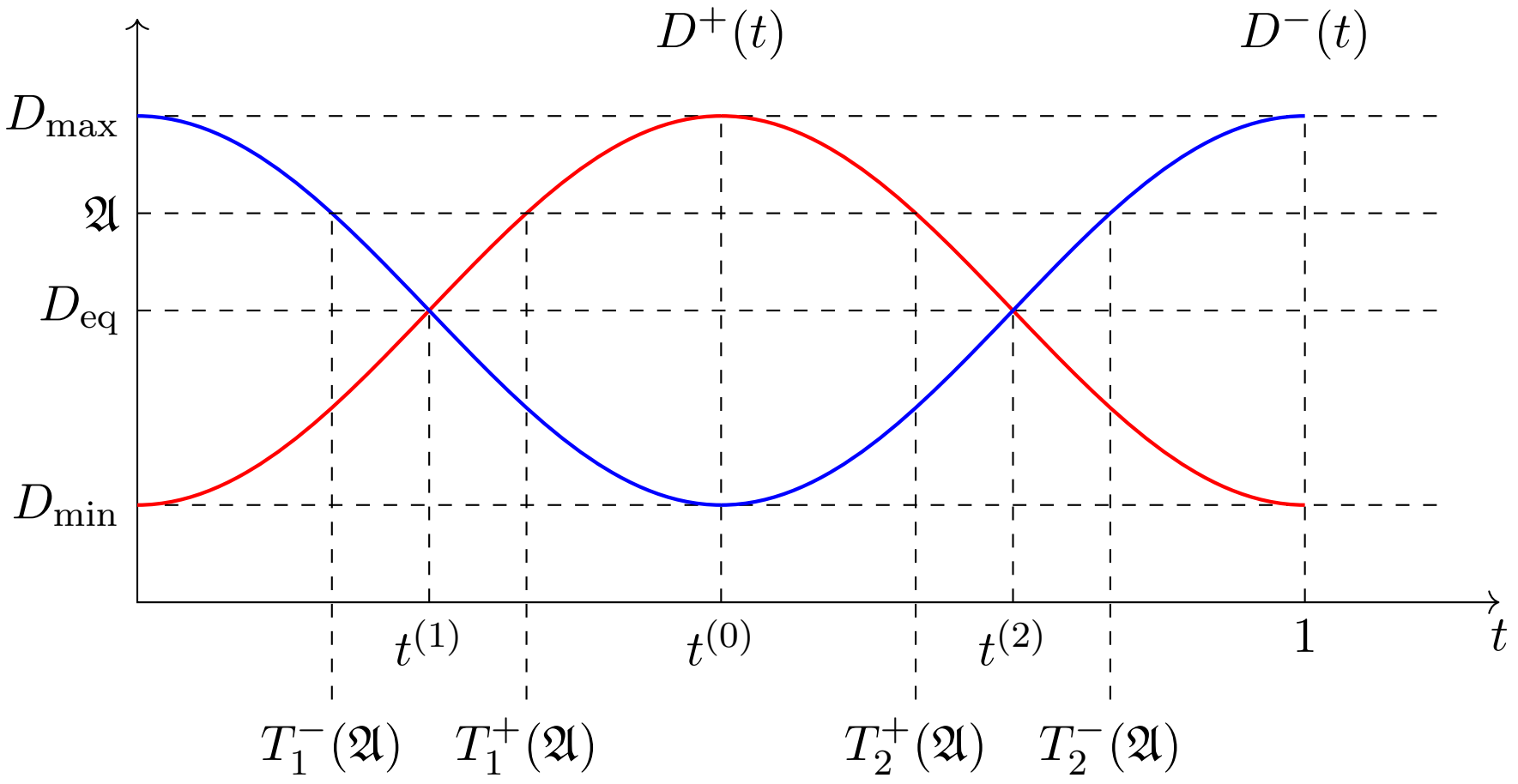
\begin{figure}
	\subfloat[$D_{\min}<\mathfrak{A}<D_{{\rm eq}}$]{\centering \begin{tikzpicture}[scale=1.5]
			\draw[<->] (0,3) -- (0,0) -- (7,0);
			\node[below] at (7,0) {$t$};
			\node[left] at (0,0.5) {$D_{\min}$};
			\node[left] at (0,1.5) {$D_{\rm{eq}}$};
			\node[left] at (0,2.5) {$D_{\max}$};
			
			\draw[dashed] (0,0.5) to (6.7,0.5);
			\draw[dashed] (0,1.5) to (6.7,1.5);
			\draw[dashed] (0,2.5) to (6.7,2.5);
			
			\node[below] at (1.5,0) {$t^{(1)}$};
			\node[below] at (3,0) {$t^{(0)}$};
			\node[below] at (4.5,0) {$t^{(2)}$};
			\node[below] at (6,0) {$1$};
			
			\draw[dashed] (1.5,0) to (1.5,1.5);
			\draw[dashed] (3,0) to (3,2.5);
			\draw[dashed] (4.5,0) to (4.5,1.5);
			\draw[dashed] (6,0) to (6,2.5);
			
			\draw[thick, red] (0,0.5) cos (1.5,1.5); \draw[thick, red] (1.5,1.5) sin (3,2.5);
			\draw[thick, red] (3,2.5) cos (4.5,1.5); \draw[thick, red] (4.5,1.5) sin (6,0.5);
			
			\draw[thick, blue] (0,2.5) cos (1.5,1.5); \draw[thick, blue] (1.5,1.5) sin (3,0.5);
			\draw[thick, blue] (3,0.5) cos (4.5,1.5); \draw[thick, blue] (4.5,1.5) sin (6,2.5);
			
			\node[above] at (3,2.7) {$D^{+}(t)$};
			\node[above] at (6,2.7) {$D^{-}(t)$};
			
			\node[left] at (0,1) {$\mathfrak{A}$};
			\draw[dashed] (0,1) to (6.7,1);
			\draw[dashed] (2,-0.5) to (2,1);
			\draw[dashed] (5,-0.5) to (5,1);
			\node[below] at (2,-0.5) {$T_{1}^{-}(\mathfrak{A})$};
			\node[below] at (5,-0.5) {$T_{2}^{+}(\mathfrak{A})$};
			\draw[dashed] (1,-0.5) to (1,1);
			\draw[dashed] (4,-0.5) to (4,1);
			\node[below] at (1,-0.5) {$T_{1}^{+}(\mathfrak{A})$};
			\node[below] at (4,-0.5) {$T_{2}^{-}(\mathfrak{A})$};
		\end{tikzpicture}
		
	}\\
	\subfloat[$D_{{\rm eq}}<\mathfrak{A}<D_{\max}$]{\centering \begin{tikzpicture}[scale=1.5]
			\draw[<->] (0,3) -- (0,0) -- (7,0);
			\node[below] at (7,0) {$t$};
			\node[left] at (0,0.5) {$D_{\min}$};
			\node[left] at (0,1.5) {$D_{\rm{eq}}$};
			\node[left] at (0,2.5) {$D_{\max}$};
			
			\draw[dashed] (0,0.5) to (6.7,0.5);
			\draw[dashed] (0,1.5) to (6.7,1.5);
			\draw[dashed] (0,2.5) to (6.7,2.5);
			
			\node[below] at (1.5,0) {$t^{(1)}$};
			\node[below] at (3,0) {$t^{(0)}$};
			\node[below] at (4.5,0) {$t^{(2)}$};
			\node[below] at (6,0) {$1$};
			
			\draw[dashed] (1.5,0) to (1.5,1.5);
			\draw[dashed] (3,0) to (3,2.5);
			\draw[dashed] (4.5,0) to (4.5,1.5);
			\draw[dashed] (6,0) to (6,2.5);
			
			\draw[thick, red] (0,0.5) cos (1.5,1.5); \draw[thick, red] (1.5,1.5) sin (3,2.5);
			\draw[thick, red] (3,2.5) cos (4.5,1.5); \draw[thick, red] (4.5,1.5) sin (6,0.5);
			
			\draw[thick, blue] (0,2.5) cos (1.5,1.5); \draw[thick, blue] (1.5,1.5) sin (3,0.5);
			\draw[thick, blue] (3,0.5) cos (4.5,1.5); \draw[thick, blue] (4.5,1.5) sin (6,2.5);
			
			\node[above] at (3,2.7) {$D^{+}(t)$};
			\node[above] at (6,2.7) {$D^{-}(t)$};
			
			\node[left] at (0,2) {$\mathfrak{A}$};
			\draw[dashed] (0,2) to (6.7,2);
			\draw[dashed] (2,-0.5) to (2,2);
			\draw[dashed] (5,-0.5) to (5,2);
			\node[below] at (2,-0.5) {$T_{1}^{+}(\mathfrak{A})$};
			\node[below] at (5,-0.5) {$T_{2}^{-}(\mathfrak{A})$};
			\draw[dashed] (1,-0.5) to (1,2);
			\draw[dashed] (4,-0.5) to (4,2);
			\node[below] at (1,-0.5) {$T_{1}^{-}(\mathfrak{A})$};
			\node[below] at (4,-0.5) {$T_{2}^{+}(\mathfrak{A})$};
		\end{tikzpicture}
		
	}\caption{Graphs of $D^{\pm}(t)$ and $\mathfrak{A}$.}
	\label{fig_simple} 
\end{figure}

For the time-periodic potential $V_{A(t)}$, define (see Figure~\ref{fig_simple})
\[
D^{\pm}(t):=D^{\pm}_{A(t)}.
\]
By \eqref{D_A} and the assumptions on $A(\cdot)$, 
\begin{equation}
	D^{-}(\cdot)\ \text{is strictly decreasing on}\ (0,t^{(0)})\ \text{and strictly increasing on}\ (t^{(0)},1).\label{D^-}
\end{equation}
Its minimum and maximum values are
\[
D_{\min}:=\inf\{D^{-}(t):t\in[0,1]\}=D^{-}(t^{(0)}),\quad D_{\max}:=\sup\{D^{-}(t):t\in[0,1]\}=D^{-}(0).
\]
By symmetry, 
\begin{equation}
	D^{+}(\cdot)\ \text{is strictly increasing on}\ (0,t^{(0)})\ \text{and strictly decreasing on}\ (t^{(0)},1).\label{D^+}
\end{equation}
Hence, it attains its minimum at $t\in\mathbb{Z}$ and its maximum
at $t\in t^{(0)}+\mathbb{Z}$, and 
\[
\inf\{D^{+}(t):t\in[0,1]\}=D^{+}(0)=D_{\min},\quad\sup\{D^{+}(t):t\in[0,1]\}=D^{+}(t^{(0)})=D_{\max}.
\]
Thus, one well is deepest when the other is shallowest. By \eqref{D_0} and the assumptions on $A(\cdot)$,
\[
D^{\pm}_{A\left(t^{(1)}\right)}=D^{\pm}_{A\left(t^{(2)}\right)}=D^{\pm}_{0}.
\]
We denote this common barrier height by 
\[
D_{{\rm {eq}}}:=D^{\pm}_{0}.
\]

For $D\in(D_{\min},D_{\max})$, define $T^{\pm}_{0}(D):=0$, and for
$k\ge1$, 
\[
T^{\pm}_{k}(D):=\inf\{\,t>T^{\pm}_{k-1}(D):D^{\pm}(t)=D\,\}\,.
\]

\subsubsection{Behavior of the diffusion}
\label{sec: diff_sym}

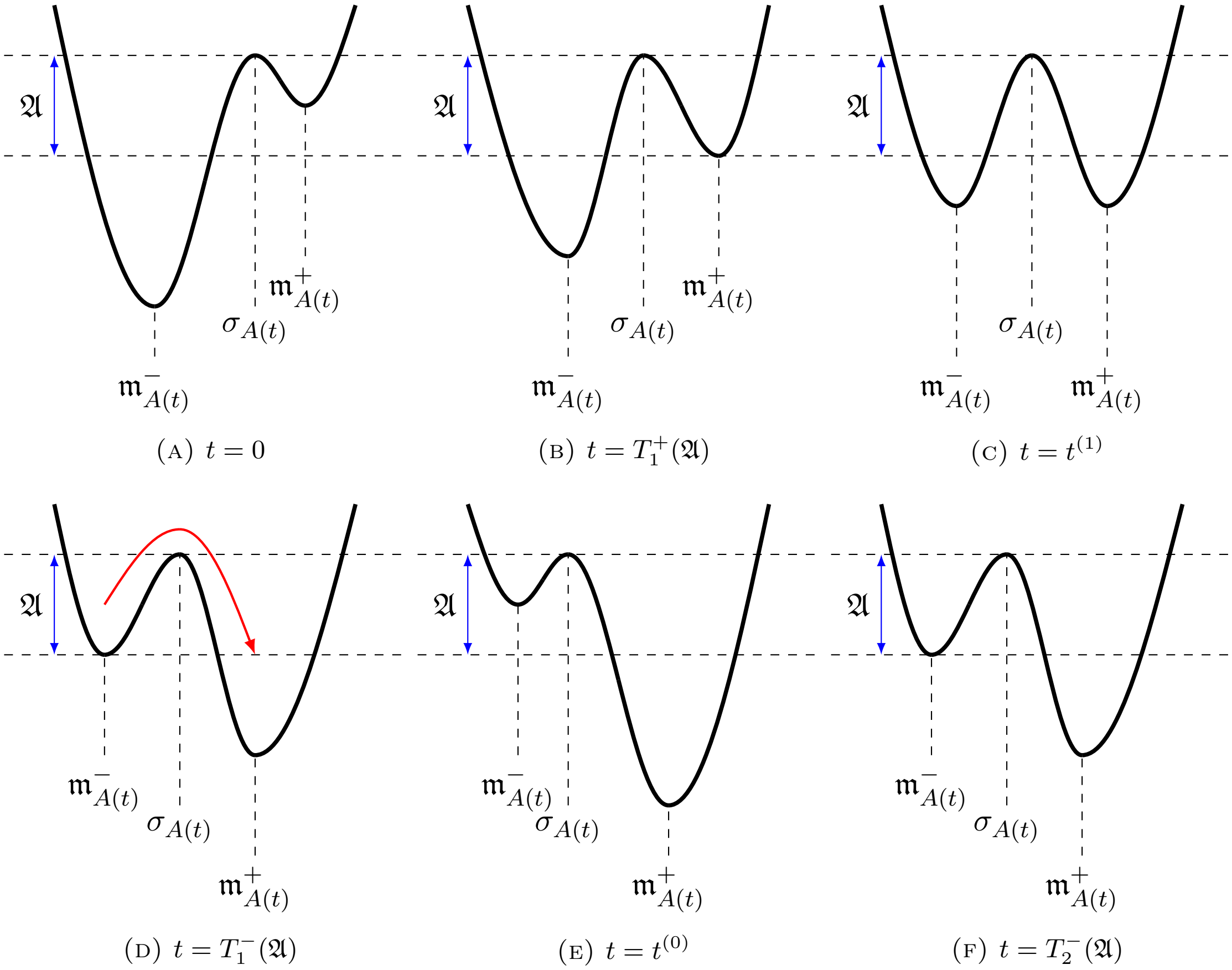
\begin{figure}
	\subfloat[$t=0$]{\centering \begin{tikzpicture}[scale=0.6]
			\draw[line width=0.50mm] (0,7) sin (2,1);
			\draw[line width=0.50mm] (2,1) cos (3,3.5); \draw[line width=0.50mm] (3,3.5) sin (4,6);
			\draw[line width=0.50mm] (4,6) cos (4.5,5.5); \draw[line width=0.50mm] (4.5,5.5) sin (5,5);
			\draw[line width=0.50mm] (5,5) cos (6,7);
			
			\draw [dashed] (-1,4) -- (7,4);
			\draw [dashed] (-1,6) -- (7,6);
			
			\draw [latex-latex,blue] (0,4)--(0,6);
			\node [left] at (0,5) {$\mathfrak{A}$};
			
			\draw [dashed] (2,0) to (2,1);
			\draw [dashed] (4,1) to (4,6);
			\draw [dashed] (5,2) to (5,5);
			
			\node [below] at (2,0) {$\mathfrak{m}^{-}_{A(t)}$};
			\node [below] at (4,1) {$\sigma_{A(t)}$};
			\node [below] at (5,2) {$\mathfrak{m}^{+}_{A(t)}$};
		\end{tikzpicture}
		
	}\subfloat[$t=T^{+}_{1}(\mathfrak{A})$]{\centering \begin{tikzpicture}[scale=0.6]
			\draw[line width=0.50mm] (0,7) sin (2,2);
			\draw[line width=0.50mm] (2,2) cos (2.75,4); \draw[line width=0.50mm] (2.75,4) sin (3.5,6);
			\draw[line width=0.50mm] (3.5,6) cos (4.25,5); \draw[line width=0.50mm] (4.25,5) sin (5,4);
			\draw[line width=0.50mm] (5,4) cos (6,7);
			
			\draw [dashed] (-1,4) -- (7,4);
			\draw [dashed] (-1,6) -- (7,6);
			
			\draw[latex-latex,blue] (0,4)--(0,6);
			\node [left] at (0,5) {$\mathfrak{A}$};
			
			\draw [dashed] (2,0) to (2,2);
			\draw [dashed] (3.5,1) to (3.5,6);
			\draw [dashed] (5,2) to (5,4);
			
			\node [below] at (2,0) {$\mathfrak{m}^{-}_{A(t)}$};
			\node [below] at (3.5,1) {$\sigma_{A(t)}$};
			\node [below] at (5,2) {$\mathfrak{m}^{+}_{A(t)}$};
		\end{tikzpicture}
		
	}\subfloat[$t=t^{(1)}$]{\centering \begin{tikzpicture}[scale=0.6]
			\draw[line width=0.50mm] (0,7) sin (1.5,3);
			\draw[line width=0.50mm] (1.5,3) cos (2.25,4.5); \draw[line width=0.50mm] (2.25,4.5) sin (3,6);
			\draw[line width=0.50mm] (3,6) cos (3.75,4.5); \draw[line width=0.50mm] (3.75,4.5) sin (4.5,3);
			\draw[line width=0.50mm] (4.5,3) cos (6,7);
			
			\draw [dashed] (-1,4) -- (7,4);
			\draw [dashed] (-1,6) -- (7,6);
			
			\draw[latex-latex,blue] (0,4)--(0,6);
			\node [left] at (0,5) {$\mathfrak{A}$};
			
			\draw [dashed] (1.5,0) to (1.5,3);
			\draw [dashed] (3,1) to (3,6);
			\draw [dashed] (4.5,0) to (4.5,3);
			
			\node [below] at (1.5,0) {$\mathfrak{m}^{-}_{A(t)}$};
			\node [below] at (3,1) {$\sigma_{A(t)}$};
			\node [below] at (4.5,0) {$\mathfrak{m}^{+}_{A(t)}$};
		\end{tikzpicture}
		
	}\\
	\subfloat[$t=T^{-}_{1}(\mathfrak{A})$]{\centering \begin{tikzpicture}[scale=0.6]
			\draw[line width=0.50mm] (0,7) sin (1,4);
			\draw[line width=0.50mm] (1,4) cos (1.75,5); \draw[line width=0.50mm] (1.75,5) sin (2.5,6);
			\draw[line width=0.50mm] (2.5,6) cos (3.25,4); \draw[line width=0.50mm] (3.25,4) sin (4,2);
			\draw[line width=0.50mm] (4,2) cos (6,7);
			
			\draw [dashed] (-1,4) -- (7,4);
			\draw [dashed] (-1,6) -- (7,6);
			
			\draw[latex-latex,blue] (0,4)--(0,6);
			\node [left] at (0,5) {$\mathfrak{A}$};
			
			\draw [dashed] (1,2) to (1,4);
			\draw [dashed] (2.5,1) to (2.5,6);
			\draw [dashed] (4,0) to (4,2);
			
			\node [below] at (1,2) {$\mathfrak{m}^{-}_{A(t)}$};
			\node [below] at (2.5,1) {$\sigma_{A(t)}$};
			\node [below] at (4,0) {$\mathfrak{m}^{+}_{A(t)}$};
			
			\draw[thick,red] (1,5) sin (2.5,6.5); \draw[thick,-latex,red] (2.5,6.5) cos (4,4);
		\end{tikzpicture}
		
	}\subfloat[$t=t^{(0)}$]{\centering \begin{tikzpicture}[scale=0.6]
			\draw[line width=0.50mm] (0,7) sin (1,5);
			\draw[line width=0.50mm] (1,5) cos (1.5,5.5); \draw[line width=0.50mm] (1.5,5.5) sin (2,6);
			\draw[line width=0.50mm] (2,6) cos (3,3.5); \draw[line width=0.50mm] (3,3.5) sin (4,1);
			\draw[line width=0.50mm] (4,1) cos (6,7);
			
			\draw [dashed] (-1,4) -- (7,4);
			\draw [dashed] (-1,6) -- (7,6);
			
			\draw[latex-latex,blue] (0,4)--(0,6);
			\node [left] at (0,5) {$\mathfrak{A}$};
			
			\draw [dashed] (1,2) to (1,5);
			\draw [dashed] (2,1) to (2,6);
			\draw [dashed] (4,0) to (4,1);
			
			\node [below] at (1,2) {$\mathfrak{m}^{-}_{A(t)}$};
			\node [below] at (2,1) {$\sigma_{A(t)}$};
			\node [below] at (4,0) {$\mathfrak{m}^{+}_{A(t)}$};
		\end{tikzpicture}
		
	}\subfloat[$t=T^{-}_{2}(\mathfrak{A})$]{\centering \begin{tikzpicture}[scale=0.6]
			\draw[line width=0.50mm] (0,7) sin (1,4);
			\draw[line width=0.50mm] (1,4) cos (1.75,5); \draw[line width=0.50mm] (1.75,5) sin (2.5,6);
			\draw[line width=0.50mm] (2.5,6) cos (3.25,4); \draw[line width=0.50mm] (3.25,4) sin (4,2);
			\draw[line width=0.50mm] (4,2) cos (6,7);
			
			\draw [dashed] (-1,4) -- (7,4);
			\draw [dashed] (-1,6) -- (7,6);
			
			\draw[latex-latex,blue] (0,4)--(0,6);
			\node [left] at (0,5) {$\mathfrak{A}$};
			
			\draw [dashed] (1,2) to (1,4);
			\draw [dashed] (2.5,1) to (2.5,6);
			\draw [dashed] (4,0) to (4,2);
			
			\node [below] at (1,2) {$\mathfrak{m}^{-}_{A(t)}$};
			\node [below] at (2.5,1) {$\sigma_{A(t)}$};
			\node [below] at (4,0) {$\mathfrak{m}^{+}_{A(t)}$};
		\end{tikzpicture}
		
	}\caption{Evolution of the potential $U(t,x)=V_{A(t)}(x)=V(x)+A(t)x$ from $t=0$
		to $t=T^{-}_{2}(\mathfrak{A})$. In the intermediate regime, a process
		starting in the left well makes its first transition to the right
		well at $\theta_\epsilon T^{-}_{1}(\mathfrak{A})$, when the barrier height of the left well
		crosses the level $\mathfrak{A}$ from above. A process starting in
		the right well first makes a rapid transition to the left well
		and then has the same limiting behavior.}
	
	\label{fig:transition} 
\end{figure}

In the static case, i.e., when the potential $U$ is independent of time, the diffusion spends most of the time near a local minimum and the expected exit time from a well of barrier height $D>0$ is of exponential order $e^{D/\epsilon}$ \cite{FW, RS}.
The diffusion with slowly varying potential exhibits analogous behavior. In the subcritical regime ($\mathfrak{A}<D_{\min}$), both barrier heights remain above $\mathfrak{A}$.
The probability of a transition therefore tends to zero, and the process is found near the minimum of its initial well:

$\bullet$ If $x<\sigma_{A(0)}$, then $\bm{x}^{x}_{\epsilon}(\theta_{\epsilon}t)\xrightarrow{\mathbb{P}}\mathfrak{m}^{-}_{A(t)}$
for all $t>0$.

$\bullet$ If $x>\sigma_{A(0)}$, then $\bm{x}^{x}_{\epsilon}(\theta_{\epsilon}t)\xrightarrow{\mathbb{P}}\mathfrak{m}^{+}_{A(t)}$
for all $t>0$.

In the intermediate regime ($D_{\min}<\mathfrak{A}<D_{{\rm {eq}}}$), the right well initially has depth below $\mathfrak{A}$ and the left well has depth above $\mathfrak{A}$.
On the time-scale $\theta_\epsilon$, a process starting in the right well jumps instantaneously to the left well.
The long-time behavior is therefore independent of the initial state, and we may assume that the process starts in the left well.

Since $D_{\min}<\mathfrak{A}<D_{{\rm {eq}}}$, the critical times satisfy (see Figure~\ref{fig_simple})
\begin{equation}
	0<T^{+}_{1}(\mathfrak{A})<t^{(1)}<T^{-}_{1}(\mathfrak{A})<t^{(0)}<T^{-}_{2}(\mathfrak{A})<t^{(2)}<T^{+}_{2}(\mathfrak{A})<1\,.\label{01}
\end{equation}
By \eqref{01} and the monotonicity of $D^{\pm}$, the barrier heights behave as follows. (a) For
$t\in(0,T^{-}_{1}(\mathfrak{A}))$, $\mathfrak{A}<D^{-}(t)$. (b)
At $t=T^{-}_{1}(\mathfrak{A})$, $D^{-}(T^{-}_{1}(\mathfrak{A}))=\mathfrak{A}$
and $D^{+}(T^{-}_{1}(\mathfrak{A}))>\mathfrak{A}$. (c) For $t\in(T^{-}_{1}(\mathfrak{A}),T^{+}_{2}(\mathfrak{A}))$,
$\mathfrak{A}<D^{+}(t)$. (d) At $t=T^{+}_{2}(\mathfrak{A})$, $D^{+}(T^{+}_{2}(\mathfrak{A}))=\mathfrak{A}$
and $D^{-}(T^{+}_{2}(\mathfrak{A}))>\mathfrak{A}$. (e) For $t\in(T^{+}_{2}(\mathfrak{A}),T^{-}_{1}(\mathfrak{A})+1)$,
$\mathfrak{A}<D^{-}(t)$. (f) This behavior is 1-periodic.

In consequence, the diffusion exhibits the following behavior.

\noindent (a) Until $T^{-}_{1}(\mathfrak{A})$, the barrier height of the left well exceeds $\mathfrak{A}$, so the process stays near $\mathfrak{m}^{-}_{A(\cdot)}$:
\[
\bm{x}^{x}_{\epsilon}(\theta_{\epsilon}t)\xrightarrow{\mathbb{P}}\mathfrak{m}^{-}_{A(t)}\quad \text{for all}\ t\in\left(0,T^{-}_{1}(\mathfrak{A})\right).
\]

\noindent (b) At $T^{-}_{1}(\mathfrak{A})$, $D^{-}$ crosses $\mathfrak{A}$ from above while $D^{+}$ remains greater than $\mathfrak{A}$.
The process therefore transitions at $\theta_{\epsilon}T^{-}_{1}(\mathfrak{A})$; see Figure~\ref{fig:transition}.

\noindent (c) Since $D^{+}$ remains greater than $\mathfrak{A}$ until $T^{+}_{2}(\mathfrak{A})$, the process stays near $\mathfrak{m}^{+}_{A(\cdot)}$:
\[
\bm{x}^{x}_{\epsilon}(\theta_{\epsilon}t)\xrightarrow{\mathbb{P}}\mathfrak{m}^{+}_{A(t)}\quad \text{for all}\ t\in\left(T^{-}_{1}(\mathfrak{A}),T^{+}_{2}(\mathfrak{A})\right).
\]

\noindent (d), (e) Similarly, a second transition occurs at $\theta_{\epsilon}T^{+}_{2}(\mathfrak{A})$.
The process then stays in the left well until $T^{-}_{1}(\mathfrak{A})+1$:
\[
\bm{x}^{x}_{\epsilon}(\theta_{\epsilon}t)\xrightarrow{\mathbb{P}}\mathfrak{m}^{-}_{A(t)}\quad \text{for all}\ t\in\left(T^{+}_{2}(\mathfrak{A}),T^{-}_{1}(\mathfrak{A})+1\right).
\]

\noindent (f) Finally, by the periodicity of $V_{A(t)}$, for all $x\in\mathbb{R}$ and $t>0$,
\[
\begin{aligned} & \bm{x}^{x}_{\epsilon}(\theta_{\epsilon}t)\xrightarrow{\mathbb{P}}\mathfrak{m}^{-}_{A(t)}\quad \text{whenever}\ t-[t]\in\left[0,T^{-}_{1}(\mathfrak{A})\right)\cup\left(T^{+}_{2}(\mathfrak{A}),1\right),\\
	& \bm{x}^{x}_{\epsilon}(\theta_{\epsilon}t)\xrightarrow{\mathbb{P}}\mathfrak{m}^{+}_{A(t)}\quad \text{whenever}\ t-[t]\in\left(T^{-}_{1}(\mathfrak{A}),T^{+}_{2}(\mathfrak{A})\right).
\end{aligned}
\]

\begin{figure}
	\subfloat[$t=0$]{\centering \begin{tikzpicture}[scale=0.6]
			\draw[line width=0.50mm] (0,7) sin (2,1);
			\draw[line width=0.50mm] (2,1) cos (3,3.5); \draw[line width=0.50mm] (3,3.5) sin (4,6);
			\draw[line width=0.50mm] (4,6) cos (4.5,5.5); \draw[line width=0.50mm] (4.5,5.5) sin (5,5);
			\draw[line width=0.50mm] (5,5) cos (6,7);
			
			\draw [dashed] (-1,2) -- (7,2);
			\draw [dashed] (-1,6) -- (7,6);
			
			\draw [latex-latex,blue] (0,2)--(0,6);
			\node [left] at (0,4) {$\mathfrak{A}$};
			
			\draw [dashed] (2,0) to (2,1);
			\draw [dashed] (4,1) to (4,6);
			\draw [dashed] (5,2) to (5,5);
			
			\node [below] at (2,0) {$\mathfrak{m}^{-}_{A(t)}$};
			\node [below] at (4,1) {$\sigma_{A(t)}$};
			\node [below] at (5,2) {$\mathfrak{m}^{+}_{A(t)}$};
		\end{tikzpicture}
		
	}\subfloat[$t=T^{-}_{1}(\mathfrak{A})$]{\centering \begin{tikzpicture}[scale=0.6]
			\draw[line width=0.50mm] (0,7) sin (2,2);
			\draw[line width=0.50mm] (2,2) cos (2.75,4); \draw[line width=0.50mm] (2.75,4) sin (3.5,6);
			\draw[line width=0.50mm] (3.5,6) cos (4.25,5); \draw[line width=0.50mm] (4.25,5) sin (5,4);
			\draw[line width=0.50mm] (5,4) cos (6,7);
			
			\draw [dashed] (-1,2) -- (7,2);
			\draw [dashed] (-1,6) -- (7,6);
			
			\draw [latex-latex,blue] (0,2)--(0,6);
			\node [left] at (0,4) {$\mathfrak{A}$};
			
			\draw [dashed] (2,0) to (2,2);
			\draw [dashed] (3.5,1) to (3.5,6);
			\draw [dashed] (5,2) to (5,4);
			
			\node [below] at (2,0) {$\mathfrak{m}^{-}_{A(t)}$};
			\node [below] at (3.5,1) {$\sigma_{A(t)}$};
			\node [below] at (5,2) {$\mathfrak{m}^{+}_{A(t)}$};
			
			\draw[thick,red] (2,5) sin (3.5,6.5); \draw[thick,-latex,red] (3.5,6.5) cos (5,5);
		\end{tikzpicture}
		
	}\subfloat[$(T^{-}_{1}(\mathfrak{A}),t^{(1)})$]{\centering \begin{tikzpicture}[scale=0.6]
			\draw[line width=0.50mm] (0,7) sin (2,2.5);
			\draw[line width=0.50mm] (2,2.5) cos (2.75,4.25); \draw[line width=0.50mm] (2.75,4.25) sin (3.5,6);
			\draw[line width=0.50mm] (3.5,6) cos (4.25,4.75); \draw[line width=0.50mm] (4.25,4.75) sin (5,3.5);
			\draw[line width=0.50mm] (5,3.5) cos (6,7);
			
			\draw [dashed] (-1,2) -- (7,2);
			\draw [dashed] (-1,6) -- (7,6);
			
			\draw [latex-latex,blue] (0,2)--(0,6);
			\node [left] at (0,4) {$\mathfrak{A}$};
			
			\draw [dashed] (2,0) to (2,2.5);
			\draw [dashed] (3.5,1) to (3.5,6);
			\draw [dashed] (5,2) to (5,3.5);
			
			\node [below] at (2,0) {$\mathfrak{m}^{-}_{A(t)}$};
			\node [below] at (3.5,1) {$\sigma_{A(t)}$};
			\node [below] at (5,2) {$\mathfrak{m}^{+}_{A(t)}$};
			
			\draw[thick,latex-,red] (2,5) sin (3.5,6.5); \draw[thick,-latex,red] (3.5,6.5) cos (5,5);
		\end{tikzpicture}
		
	}\\
	\subfloat[$t=t^{(1)}$]{\centering \begin{tikzpicture}[scale=0.6]
			\draw[line width=0.50mm] (0,7) sin (1.5,3);
			\draw[line width=0.50mm] (1.5,3) cos (2.25,4.5); \draw[line width=0.50mm] (2.25,4.5) sin (3,6);
			\draw[line width=0.50mm] (3,6) cos (3.75,4.5); \draw[line width=0.50mm] (3.75,4.5) sin (4.5,3);
			\draw[line width=0.50mm] (4.5,3) cos (6,7);
			
			\draw [dashed] (-1,2) -- (7,2);
			\draw [dashed] (-1,6) -- (7,6);
			
			\draw [latex-latex,blue] (0,2)--(0,6);
			\node [left] at (0,4) {$\mathfrak{A}$};
			
			\draw [dashed] (1.5,0) to (1.5,3);
			\draw [dashed] (3,1) to (3,6);
			\draw [dashed] (4.5,0) to (4.5,3);
			
			\node [below] at (1.5,0) {$\mathfrak{m}^{-}_{A(t)}$};
			\node [below] at (3,1) {$\sigma_{A(t)}$};
			\node [below] at (4.5,0) {$\mathfrak{m}^{+}_{A(t)}$};
			
			\draw[thick,latex-,red] (1.5,5) sin (3,6.5); \draw[thick,-latex,red] (3,6.5) cos (4.5,5);
		\end{tikzpicture}
		
	}\subfloat[$(t^{(1)},T^{+}_{1}(\mathfrak{A}))$]{\centering \begin{tikzpicture}[scale=0.6]
			\draw[line width=0.50mm] (0,7) sin (1,3.5);
			\draw[line width=0.50mm] (1,3.5) cos (1.75,4.75); \draw[line width=0.50mm] (1.75,4.75) sin (2.5,6);
			\draw[line width=0.50mm] (2.5,6) cos (3.25,4.25); \draw[line width=0.50mm] (3.25,4.25) sin (4,2.5);
			\draw[line width=0.50mm] (4,2.5) cos (6,7);
			
			\draw [dashed] (-1,2) -- (7,2);
			\draw [dashed] (-1,6) -- (7,6);
			
			\draw [latex-latex,blue] (0,2)--(0,6);
			\node [left] at (0,4) {$\mathfrak{A}$};
			
			\draw [dashed] (1,2) to (1,3.5);
			\draw [dashed] (2.5,1) to (2.5,6);
			\draw [dashed] (4,0) to (4,2.5);
			
			\node [below] at (1,2) {$\mathfrak{m}^{-}_{A(t)}$};
			\node [below] at (2.5,1) {$\sigma_{A(t)}$};
			\node [below] at (4,0) {$\mathfrak{m}^{+}_{A(t)}$};
			
			\draw[thick,latex-,red] (1,5) sin (2.5,6.5); \draw[thick,-latex,red] (2.5,6.5) cos (4,5);
		\end{tikzpicture}
		
	}\subfloat[$t=T^{+}_{1}(\mathfrak{A})$]{\centering \begin{tikzpicture}[scale=0.6]
			\draw[line width=0.50mm] (0,7) sin (1,4);
			\draw[line width=0.50mm] (1,4) cos (1.75,5); \draw[line width=0.50mm] (1.75,5) sin (2.5,6);
			\draw[line width=0.50mm] (2.5,6) cos (3.25,4); \draw[line width=0.50mm] (3.25,4) sin (4,2);
			\draw[line width=0.50mm] (4,2) cos (6,7);
			
			\draw [dashed] (-1,2) -- (7,2);
			\draw [dashed] (-1,6) -- (7,6);
			
			\draw [latex-latex,blue] (0,2)--(0,6);
			\node [left] at (0,4) {$\mathfrak{A}$};
			
			\draw [dashed] (1,2) to (1,4);
			\draw [dashed] (2.5,1) to (2.5,6);
			\draw [dashed] (4,0) to (4,2);
			
			\node [below] at (1,2) {$\mathfrak{m}^{-}_{A(t)}$};
			\node [below] at (2.5,1) {$\sigma_{A(t)}$};
			\node [below] at (4,0) {$\mathfrak{m}^{+}_{A(t)}$};
		\end{tikzpicture}
		
	}\caption{Evolution of the potential $U(t,x)=V_{A(t)}(x)=V(x)+A(t)x$ from $t=0$	to $t=T^{+}_{1}(\mathfrak{A})$.
		For $D_{\rm eq}<\mathfrak{A}<D_{\max}$, the first left-to-right transition occurs at the rescaled time $T_1^-(\mathfrak{A})$, followed by frequent	transitions between the wells during the interval $(T_1^-(\mathfrak{A}),T_1^+(\mathfrak{A}))$.}
	
	\label{fig:transition_many} 
\end{figure}
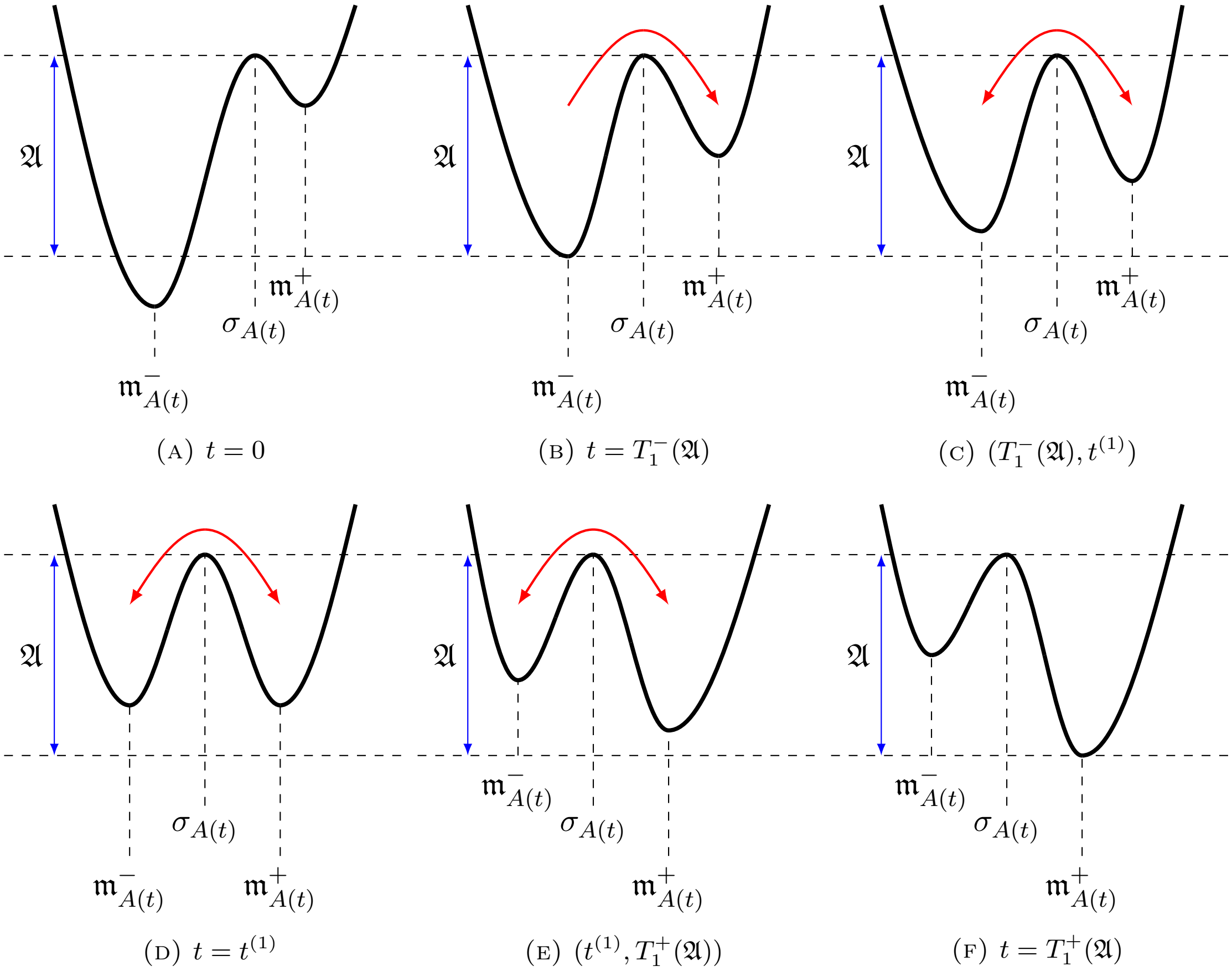

Next, consider the supercritical regime ($D_{{\rm {eq}}}\le\mathfrak{A}$).
First, suppose that $D_{{\rm eq}}<\mathfrak{A}<D_{\max}$. In this
case, 
\[
D^{+}(0)<D_{{\rm {eq}}}<\mf A<D^{-}(0).
\]
As in the intermediate regime, the long-time behavior is independent of the starting point, so we may start in the left well.
In this regime, the critical times satisfy (cf. Figure~\ref{fig_simple})
\begin{equation}
	0<T^{-}_{1}(\mathfrak{A})<t^{(1)}<T^{+}_{1}(\mathfrak{A})<t^{(0)}<T^{+}_{2}(\mathfrak{A})<t^{(2)}<T^{-}_{2}(\mathfrak{A})<1\,.\label{02}
\end{equation}
By \eqref{02} and the monotonicity of $D^{\pm}$, the barrier heights behave as follows.
(a) For $t\in(0,T^{-}_{1}(\mathfrak{A}))$,
$\mathfrak{A}<D^{-}(t)$. (b) At $t=T^{-}_{1}(\mathfrak{A})$, $D^{-}(T^{-}_{1}(\mathfrak{A}))=\mathfrak{A}$
and $D^{+}(T^{-}_{1}(\mathfrak{A}))<\mathfrak{A}$. (c) For $t\in(T^{-}_{1}(\mathfrak{A}),t^{(1)})$,
$D^{+}(t)<D^{-}(t)<\mathfrak{A}$. (d) At $t=t^{(1)}$, $D^{+}(t)=D^{-}(t)<\mathfrak{A}$.
(e) For $t\in(t^{(1)},T^{+}_{1}(\mathfrak{A}))$, $D^{-}(t)<D^{+}(t)<\mathfrak{A}$.
(f) At $t=T^{+}_{1}(\mathfrak{A})$, $D^{-}(T^{+}_{1}(\mathfrak{A}))<D^{+}(T^{+}_{1}(\mathfrak{A}))=\mathfrak{A}$.
(g) For $t\in(T^{+}_{1}(\mathfrak{A}),T^{+}_{2}(\mathfrak{A}))$,
$D^{-}(t)<\mathfrak{A}<D^{+}(t)$. (h) At $t=T^{+}_{2}(\mathfrak{A})$,
$D^{-}(T^{+}_{2}(\mathfrak{A}))<\mathfrak{A}=D^{+}(T^{+}_{2}(\mathfrak{A}))$.
(i) For $t\in(T^{+}_{2}(\mathfrak{A}),t^{(2)})$, $D^{-}(t)<D^{+}(t)<\mathfrak{A}$.
(j) At $t=t^{(2)}$, $D^{+}(t)=D^{-}(t)<\mathfrak{A}$. (k) For $t\in(t^{(2)},T^{-}_{2}(\mathfrak{A}))$,
$D^{+}(t)<D^{-}(t)<\mathfrak{A}$. (l) At $t=T^{-}_{2}(\mathfrak{A})$,
$D^{+}(T^{-}_{2}(\mathfrak{A}))<D^{-}(T^{-}_{2}(\mathfrak{A}))=\mathfrak{A}$.
(m) For $t\in(T^{-}_{2}(\mathfrak{A}),T^{-}_{1}(\mathfrak{A})+1)$,
$D^{+}(t)<\mathfrak{A}<D^{-}(t)$. (n) The same behavior repeats periodically.

In consequence, the diffusion exhibits the following asymptotic behavior.

\noindent (a) Since $D^{-}>\mathfrak{A}$, the process remains near the left minimum:
\[
\bm{x}^{x}_{\epsilon}(\theta_{\epsilon}t)\xrightarrow{\mathbb{P}}\mathfrak{m}^{-}_{A(t)}\quad \text{for all}\ t\in\left(0,T^{-}_{1}(\mathfrak{A})\right).
\]    

\noindent (b) At time $T^{-}_{1}(\mathfrak{A})$, the barrier height of the left well
reaches the level $\mathfrak{A}$, but the left well is still deeper
than the right one. Thus,
\[
\bm{x}^{x}_{\epsilon}(\theta_{\epsilon}T_1^-(\mathfrak{A}))\xrightarrow{\mathbb{P}}\mathfrak{m}^{-}_{A(T_1^-(\mathfrak{A}))}.
\]

\noindent (c--e) On $(T^{-}_{1}(\mathfrak{A}),T^{+}_{1}(\mathfrak{A}))$, both barrier heights are below $\mathfrak{A}$, and transitions are frequent (Figure~\ref{fig:transition_many}).
Exit-time estimates alone do not determine the limiting distribution.
Using the model reduction in \cite{LLS1,LLS2}, we show that, at each fixed rescaled time other than $t^{(1)}$, the process concentrates near the minimum of the deeper well:
\[
\begin{aligned}
	& \bm{x}^{x}_{\epsilon}(\theta_{\epsilon}t)\xrightarrow{\mathbb{P}}\mathfrak{m}^{-}_{A(t)}\quad\text{for all}\ t\in\left(T^{-}_{1}(\mathfrak{A}),t^{(1)}\right),\\
	& \bm{x}^{x}_{\epsilon}(\theta_{\epsilon}t)\xrightarrow{\mathbb{P}}\mathfrak{m}^{+}_{A(t)}\quad\text{for all}\ t\in\left(t^{(1)},T^{+}_{1}(\mathfrak{A})\right).
\end{aligned}
\]
The behavior at $t^{(1)}$, where $D^{+}(t^{(1)})=D^{-}(t^{(1)})<\mathfrak{A}$, remains undetermined.

\noindent (f) At time $T^{+}_{1}(\mathfrak{A})$, the right barrier reaches $\mathfrak{A}$ from below. Since $D^{-}(T^{+}_{1}(\mathfrak{A}))<\mathfrak{A}=D^{+}(T^{+}_{1}(\mathfrak{A}))$,
the process is observed in the deeper right well:
\[
\bm{x}^{x}_{\epsilon}(\theta_{\epsilon}T^{+}_{1}(\mathfrak{A})) \xrightarrow{\mathbb{P}} \mathfrak{m}^{+}_{A(T^{+}_{1}(\mathfrak{A}))}.
\]

\noindent (g) On the interval $(T^{+}_{1}(\mathfrak{A}),T^{+}_{2}(\mathfrak{A}))$, the barrier height of the right well remains greater than $\mathfrak{A}$,
so the probability of a transition back to the left well tends to zero:
\[
\bm{x}^{x}_{\epsilon}(\theta_{\epsilon}t)\xrightarrow{\mathbb{P}}\mathfrak{m}^{+}_{A(t)}\quad \text{for all}\ t\in\left(T^{+}_{1}(\mathfrak{A}),T^{+}_{2}(\mathfrak{A})\right).
\]

\noindent (h) At time $T^{+}_{2}(\mathfrak{A})$, the right barrier
reaches $\mathfrak{A}$ from above. Since $D^{-}(T^{+}_{2}(\mathfrak{A}))<\mathfrak{A}=D^{+}(T^{+}_{2}(\mathfrak{A}))$,
the right well is still deeper, and the process is observed there:
\[
\bm{x}^{x}_{\epsilon}(\theta_{\epsilon}T_2^+(\mathfrak{A}))\xrightarrow{\mathbb{P}}\mathfrak{m}^{+}_{A(T_2^+(\mathfrak{A}))}.
\]

\noindent (i--k) As in (c--e), both barrier heights are below $\mathfrak{A}$ on $(T^{+}_{2}(\mathfrak{A}),T^{-}_{2}(\mathfrak{A}))$.
Transitions are frequent, but the process is observed in the deeper well:
\[
\begin{aligned} 
	& \bm{x}^{x}_{\epsilon}(\theta_{\epsilon}t)\xrightarrow{\mathbb{P}}\mathfrak{m}^{+}_{A(t)}\quad\text{for all}\ t\in\left(T^{+}_{2}(\mathfrak{A}),t^{(2)}\right),\\
	& \bm{x}^{x}_{\epsilon}(\theta_{\epsilon}t)\xrightarrow{\mathbb{P}}\mathfrak{m}^{-}_{A(t)}\quad\text{for all}\ t\in\left(t^{(2)},T^{-}_{2}(\mathfrak{A})\right).
\end{aligned}
\]
The behavior at $t^{(2)}$, where $D^{+}(t^{(2)})=D^{-}(t^{(2)})<\mathfrak{A}$,
is likewise undetermined.

\noindent (l) At time $T^{-}_{2}(\mathfrak{A})$, the barrier height of the
left well reaches $\mathfrak{A}$ from below. Since $D^{+}(T^{-}_{2}(\mathfrak{A}))<\mathfrak{A}=D^{-}(T^{-}_{2}(\mathfrak{A}))$,
the process is observed in the deeper left well:
\[
\bm{x}^{x}_{\epsilon}(\theta_{\epsilon}T_2^-(\mathfrak{A}))\xrightarrow{\mathbb{P}}\mathfrak{m}^{-}_{A(T_2^-(\mathfrak{A}))}.
\]

\noindent (m) For $t\in(T^{-}_{2}(\mathfrak{A}),T^{-}_{1}(\mathfrak{A})+1)$,
where $D^{+}(t)<\mathfrak{A}<D^{-}(t)$, 
\[
\bm{x}^{x}_{\epsilon}(\theta_{\epsilon}t)\xrightarrow{\mathbb{P}}\mathfrak{m}^{-}_{A(t)}\quad \text{for all}\ t\in\left(T^{-}_{2}(\mathfrak{A}),T^{-}_{1}(\mathfrak{A})+1\right).
\]

When $\mathfrak{A}=D_{{\rm eq}}$, the relation \eqref{02} becomes
\[
0<T^{-}_{1}(\mathfrak{A})=t^{(1)}=T^{+}_{1}(\mathfrak{A})<t^{(0)}<T^{+}_{2}(\mathfrak{A})=t^{(2)}=T^{-}_{2}(\mathfrak{A})<1\,.
\]
Thus, (b--f) and (h--l) collapse to $t^{(1)}$ and $t^{(2)}$, respectively.
Away from these times, the conclusions for $\mathfrak{A}>D_{{\rm eq}}$ still hold.
By periodicity, for all $x\in\mathbb{R}$ and $t>0$,
\begin{equation}
	\begin{aligned}
		& \bm{x}^{x}_{\epsilon}(\theta_{\epsilon}t)\xrightarrow{\mathbb{P}}\mathfrak{m}^{-}_{A(t)}\quad \text{whenever}\ t-[t]\in\left[0,t^{(1)}\right)\cup\left(t^{(2)},1\right),\\
		& \bm{x}^{x}_{\epsilon}(\theta_{\epsilon}t)\xrightarrow{\mathbb{P}}\mathfrak{m}^{+}_{A(t)}\quad \text{whenever}\ t-[t]\in\left(t^{(1)},t^{(2)}\right).
	\end{aligned}
	\label{eq: inter_simple}
\end{equation}

Finally, if $\mathfrak{A}\ge D_{\max}$, both barrier heights are at most $\mathfrak{A}$.
Every interval of positive length contains a subinterval on which both are strictly below $\mathfrak{A}$, so the number of transitions diverges as $\epsilon\to0$.
Nevertheless, the process is observed in the deeper well away from $t^{(1)}$ and $t^{(2)}$ modulo $1$, and \eqref{eq: inter_simple} still holds.

\subsubsection{Behavior of the PDE}
Fix $s<T$, and let $u_\epsilon^T$ be the solution to \eqref{e: PDE}.
For the symmetric potential, the discussion in Section~\ref{sec: diff_sym} concerns the diffusion started at time $s=0$,
whereas \eqref{e: sol_probabilistic} involves a diffusion started at phase $s$.
The same comparison and confinement arguments apply to this shifted process,
whose potential at elapsed rescaled time $v\ge0$ is $V(x)+A(s+v)x$.
Its initial well is determined by $x$ relative to $\sigma_{A(s)}$,
and its subsequent evolution is governed by the barrier heights $D^\pm$ on $[s,T]$.

In the intermediate regime, both barrier heights may initially exceed
$\mathfrak A$, so the limiting occupied well may depend on the
initial position for some time after $s$.
For $\mathfrak{A}>0$ and $s\in\mathbb R$, define
\[
	\tau_{\mathfrak A}(s):=\inf\{t>s:\min\{D^-(t),D^+(t)\}<\mathfrak A\}.
\]
Then $\tau_{\mathfrak A}(s)=\infty$ if $\mathfrak{A} \le D_{\min}$,
and $\tau_{\mathfrak A}(s)=s$ if $\mathfrak{A}\ge D_{\rm eq}$ for every $s\in\mathbb{R}$.
For $\mathfrak{A}\in(D_{\min},D_{\rm eq})$, periodicity yields
\[
\tau_{\mathfrak A}(s) =
\begin{cases}
	[s]+T_1^-(\mathfrak A),
	&s-[s]\in[T_1^+(\mathfrak A),T_1^-(\mathfrak A)),\\
	[s]+T_2^+(\mathfrak A),
	&s-[s]\in[T_2^-(\mathfrak A),T_2^+(\mathfrak A)),\\
	s,&\text{otherwise}.
\end{cases}
\]
For $\mathfrak{A}\ne D_{\min}$, at a fixed time $T\in(s,\tau_{\mathfrak A}(s))$, the process is found
near the minimum of its initial well, provided that $x\ne\sigma_{A(s)}$
and the barrier height of this well at $s$ is strictly greater
than $\mathfrak A$.
For $T>\tau_{\mathfrak A}(s)$ away from the transition times,
the limiting occupied well is independent of the initial position
and follows the periodic pattern described in
Section~\ref{sec: diff_sym}.
For $s=0$ and $\mathfrak{A}>D_{\min}$, we have $\tau_{\mathfrak A}(0)=0$, so there is no such
initial interval. If $\mathfrak{A}\le D_{\min}$, $\tau_{\mathfrak{A}}(s)=\infty$ for all $s\in\mathbb{R}$.

Since $g$ is bounded and continuous, \eqref{e: sol_probabilistic}
then yields the following special case of Theorem~\ref{t: PDE1}.
\begin{thm}
	\label{t: PDE_sym}
	Let $U$ be given by 
	\[
	U(t,x)=V_{A(t)}(x)=V(x)+A(t)x,\ t\in\mathbb{R},
	\]
	where $V,A:\mathbb{R}\to\mathbb{R}$ are defined as in Section~\ref{sec_sym}.
	Fix $s<T$. Let $u^{T}_{\epsilon}$ be the solution to \eqref{e: PDE}.
	\begin{enumerate}
		\item \textbf{Subcritical regime ($\mathfrak{A}<D_{\min}$):} For every
		$x\in\mathbb{R}\setminus\{\sigma_{A(s)}\}$,
		\[
		\lim_{\epsilon\to0}u^{T}_{\epsilon}(\theta_\epsilon s,\,x)=\begin{cases}
			g(\mathfrak{m}^{-}_{A(T)}) & \text{if} \ x<\sigma_{A(s)},\\
			g(\mathfrak{m}^{+}_{A(T)}) & \text{if} \ x>\sigma_{A(s)}.
		\end{cases}
		\]
		\item \textbf{Intermediate regime ($D_{\min}<\mathfrak{A}<D_{{\rm eq}}$):}
		If $s<T<\tau_{\mathfrak A}(s)$, $x\ne\sigma_{A(s)}$, and the
		barrier height of the initial well at time $s$ exceeds $\mathfrak{A}$, then
		\[
		\lim_{\epsilon\to0}u_\epsilon^T(\theta_\epsilon s,x)=
		\begin{cases}
			g(\mathfrak{m}_{A(T)}^-),&x<\sigma_{A(s)}, \ D^{-}(s)>\mathfrak{A},\\
			g(\mathfrak{m}_{A(T)}^+),&x>\sigma_{A(s)}, \ D^{+}(s)>\mathfrak{A}.
		\end{cases}
		\]
		If $T>\tau_{\mathfrak A}(s)$ and
		$T-[T]\notin\{T_1^-(\mathfrak A),T_2^+(\mathfrak A)\}$, then,
		for every $x\in\mathbb R$,
		\[
		\lim_{\epsilon\to0}u_\epsilon^T(\theta_\epsilon s,x)=
		\begin{cases}
			g(\mathfrak{m}_{A(T)}^-),&T-[T]\in[0,T_1^-(\mathfrak A))\cup(T_2^+(\mathfrak A),1),\\
			g(\mathfrak{m}_{A(T)}^+),&T-[T]\in(T_1^-(\mathfrak A),T_2^+(\mathfrak A)).
		\end{cases}
		\]
		\item \textbf{Supercritical regime ($D_{{\rm eq}}\le\mathfrak{A}$):} For
		every $x\in\mathbb{R}$, provided that $T-[T]\notin\{t^{(1)},t^{(2)}\}$,
		\[
		\lim_{\epsilon\to0}u^{T}_{\epsilon}(\theta_\epsilon s,\,x)=\begin{cases}
			g(\mathfrak{m}^{-}_{A(T)}) & \text{if}\ T-[T]\in\left[0,t^{(1)}\right)\cup\left(t^{(2)},1\right),\\
			g(\mathfrak{m}^{+}_{A(T)}) & \text{if}\ T-[T]\in\left(t^{(1)},t^{(2)}\right).
		\end{cases}
		\]
	\end{enumerate}
\end{thm}

\begin{rem}
	The three regimes correspond to qualitatively different responses of the process to the periodic modulation of the potential.
	In the subcritical regime, the barrier heights of both wells exceed $\mathfrak{A}$ at all times, and the process remains in its initial well.
	In the two other regimes, since $D_{\min}<\mathfrak{A}$, the process transitions back and forth.
	However, these two regimes differ in the switching times.
	In the intermediate regime, after a possible initial transition, the process leaves a well when its barrier height crosses the level $\mathfrak{A}$ from above, that is, at the times $T^{-}_{1}(\mathfrak{A})$ and $T^{+}_{2}(\mathfrak{A})$ modulo $1$.
	By \eqref{01}, these transitions occur after the times $t^{(1)}$ and $t^{(2)}$ at which the deeper well changes, so that the process spends the intervals $(t^{(1)},T^{-}_{1}(\mathfrak{A}))$ and $(t^{(2)},T^{+}_{2}(\mathfrak{A}))$, modulo $1$, in the shallower well.
	This delay decreases as $\mathfrak{A}$ increases and tends to zero as $\mathfrak{A}\uparrow D_{{\rm eq}}$.
	In the supercritical regime, the process is found in the deeper well at fixed times away from $t^{(1)}$ and $t^{(2)}$ modulo $1$, and the switching times $t^{(1)}$ and $t^{(2)}$ do not depend on $\mathfrak{A}$.
	If $\mathfrak{A}>D_{{\rm eq}}$, this holds even though the number of transitions diverges on every interval of rescaled time on which both barrier heights are smaller than $\mathfrak{A}$ (Theorem~\ref{t: transition2}): on the intervals $(T^{-}_{1}(\mathfrak{A}),T^{+}_{1}(\mathfrak{A}))$ and $(T^{+}_{2}(\mathfrak{A}),T^{-}_{2}(\mathfrak{A}))$ of each period if $\mathfrak{A}<D_{\max}$, and on every interval if $\mathfrak{A}\ge D_{\max}$.
\end{rem}

\begin{rem}
	\label{rem: cri1}
	In the intermediate regime ($D_{\min}<\mathfrak{A}<D_{{\rm eq}}$),
	Theorem~\ref{t: PDE_sym} does not determine the limiting behavior
	when the terminal time is $T^{-}_{1}(\mathfrak{A})$ or $T^{+}_{2}(\mathfrak{A})$ modulo $1$.
	At these times, the barrier height of one of the wells is decreasing and equals $\mathfrak{A}$. If that well is occupied, the strict exit-time estimates used in our arguments
	do not determine the limiting distribution. In particular, the limiting
	behavior may depend on finer asymptotics beyond the exponential scale
	considered here.
	
	In contrast, when $D_{{\rm eq}}<\mathfrak{A}<D_{\max}$, localization
	at the times $T^{\pm}_{k}(\mathfrak{A})$ when a barrier height reaches $\mathfrak{A}$ is included
	in the supercritical result: the asymptotic distribution is concentrated
	near the minimum of the deeper well. However, the behavior at $t^{(1)}$
	and $t^{(2)}$ is not determined. At these times, the two wells have
	equal barrier heights, and the arguments identifying the deeper well do not
	apply. Determining the limiting behavior there would require a more
	refined analysis. For these reasons, the results are stated only away from the corresponding unresolved critical times.
\end{rem}

\begin{rem}
	\label{rem: cri2}
	The case $\mathfrak{A}=D_{\min}$ is not covered by our method. Our argument identifies a transition when the barrier height of the well occupied by the process crosses the level $\mathfrak{A}$ from above, that is, when it changes from being strictly greater than $\mathfrak{A}$ to being strictly smaller than $\mathfrak{A}$. However, when $\mathfrak{A}=D_{\min}$ and the process starts in the left well at time $s=0$, the barrier height of this well reaches the level $\mathfrak{A}$ at $t^{(0)}$ without crossing it from above.
	When the process starts from the right well, the barrier height of the initial well equals $\mathfrak{A}$ at time zero and it becomes greater than $\mathfrak{A}$ immediately. Consequently, our method does not determine whether a transition occurs in either case.
\end{rem}

\begin{rem}
	Suppose that $\mathfrak{A}\in(D_{\min},D_{{\rm {eq}}})$ and that the
	process starts in the left well, i.e., $x<\sigma_{A(0)}$.  Choose
	$r>0$ sufficiently small as in Theorem~\ref{t: transition1}, and let
	${\bf T}^{x,r}_{k}$ denote the $k$-th transition time (see
	Section~\ref{sec_trans} for the precise definition). By
	Theorem~\ref{t: transition1}, for every $k\in\mathbb{N}$,
	\[
	\begin{aligned} & \frac{{\bf T}^{x,r}_{k}}{\theta_{\epsilon}} \xrightarrow{\mathbb{P}} T_{1}^{-}(\mathfrak{A})+\frac{k-1}{2}\quad\text{if}\ k\ \text{is odd},\\
		& \frac{{\bf T}^{x,r}_{k}}{\theta_{\epsilon}} \xrightarrow{\mathbb{P}} T_{2}^{+}(\mathfrak{A})+\frac{k-2}{2}\quad\text{if}\ k\ \text{is even}.
	\end{aligned}
	\]
	Thus, the transition times are asymptotically deterministic, whereas in the time-homogeneous setting suitably rescaled transition times typically converge in distribution to exponential random variables; see \cite{BGK,LpM}.
\end{rem}

\subsubsection{Stochastic resonance}

Write $\theta=\theta_{\epsilon}$ for the period and $\mathfrak{a}_\theta = \sqrt{2 \epsilon}$ for the noise amplitude.
Since $\theta_{\epsilon}\to\infty$ as $\epsilon\to0$, we have $\mathfrak{a}_{\theta}\to0$ as $\theta\to\infty$ along this family.
Moreover, by \eqref{e: period},
\[
\lim_{\theta\to\infty}\frac{\mathfrak{a}_{\theta}^2}{2}\log\theta=\mathfrak{A}.
\]

The behavior of the diffusion on the time-scale $\theta$ depends on the noise amplitude $\mathfrak{a}_{\theta}$.
If $\mathfrak{A}<D_{\min}$, the noise is too weak to induce transitions as $\theta\to\infty$.
Hence, with probability tending to one, the diffusion concentrates near the minimum of its initial well and follows the periodic motion of its minimum.

At the other extreme, when $\mathfrak{A}>D_{{\rm {eq}}}$, the noise is so strong that the number of transitions between the two wells diverges on certain intervals as $\theta\to\infty$, and individual transitions lose their periodic switching pattern.
Nevertheless, the limiting probabilities of finding the diffusion near
each minimum remain periodic.

Between these two regimes lies the intermediate regime
\[
\mathfrak{A}\in\left(D_{\min},D_{{\rm {eq}}}\right),
\]
which is the regime associated with \emph{stochastic resonance}.
In our long-period limit, after a possible initial transition, left-to-right and right-to-left transitions occur at asymptotically deterministic times
$\theta\,(T_1^-(\mathfrak{A})+k)$ and $\theta\,(T_2^+(\mathfrak{A})+k)$, respectively, for $k\ge0$.
The resulting macroscopic periodic oscillation has amplitude comparable to $\mathfrak{m}^{+}_{A(\cdot)}-\mathfrak{m}^{-}_{A(\cdot)}$.

\subsection{Spatially periodic potential}\label{sec_per}

Next, let $U$ be a smooth potential that is $1$-periodic in both time and space, with exactly two local minima and two local maxima in $[0,1)$, whose locations are independent of time.
Taking one local maximum as the origin, write
\[
\sigma_{0}=0<\mathfrak{m}_{1}<\sigma_{1}<\mathfrak{m}_{2}<1=\sigma_{2}.
\]
Here, $\sigma_2=1$ is the periodic copy of $\sigma_0=0$. Assume also that
\[
U(t,0)=U(t,1)=0\quad;\quad t\in\mathbb{R}.
\]

For $n\in\{1,2\}$ and $t\in\mathbb{R}$, define the barrier heights
for exiting the well $(\sigma_{n-1},\sigma_{n})$ to the right and
to the left, respectively, by 
\[
\begin{aligned}D^{\to}_{n}(t) & :=U\left(t,\sigma_{n}\right)-U\left(t,\mathfrak{m}_{n}\right),\\
	D^{\leftarrow}_{n}(t) & :=U\left(t,\sigma_{n-1}\right)-U\left(t,\mathfrak{m}_{n}\right).
\end{aligned}
\]
We assume that there exist 
\[
0<T_{1}<1\quad\text{and}\quad\varrho_{1}\in\left(0,\frac{\min\{T_{1},1-T_{1}\}}{2}\right)
\]
such that the following conditions hold: 
\begin{itemize}
	\item $D^{\leftarrow}_{1}(t)>\mathfrak{A}$ for $t\in[-\varrho_{1},T_{1}+\varrho_{1}]$
	and $D^{\leftarrow}_{2}(t)>\mathfrak{A}$ for $t\in[T_{1}-\varrho_{1},1+\varrho_{1}]$.
	\item $D^{\to}_{1}(t)>\mathfrak{A}$ for $-\varrho_{1}\le t<T_{1}$, $D^{\to}_{1}(T_{1})=\mathfrak{A}$,
	and $D^{\to}_{1}(t)<\mathfrak{A}$ for $t\in(T_{1},T_{1}+\varrho_{1}]$. 
	\item $D^{\to}_{2}(t)>\mathfrak{A}$ for $T_{1}-\varrho_{1}\le t<1$, $D^{\to}_{2}(1)=\mathfrak{A}$,
	and $D^{\to}_{2}(t)<\mathfrak{A}$ for $t\in(1,1+\varrho_{1}]$. 
\end{itemize}
Let $T_{0}=0$, and for $k\in\mathbb{Z}$, write 
\[
\mathfrak{m}_{k+2}=\mathfrak{m}_{k}+1,\ \sigma_{k+2}=\sigma_{k}+1,\ \text{and}\ T_{k+2}=T_{k}+1.
\]

Thus, for each $k\in\mathbb{N}$, both barriers of $(\sigma_{k-1},\sigma_k)$ exceed $\mathfrak{A}$ on $[T_{k-1},T_k)$.
At $T_k$, the right barrier crosses $\mathfrak{A}$ from above while the left barrier remains above it.

\subsubsection{Behavior of the diffusion}

Let $x\in(\sigma_0,\sigma_1)$. As in Section~\ref{sec_sym}, since both barriers exceed $\mathfrak{A}$ on $(0,T_1)$, the probability of a transition tends to zero and the process is found near $\mathfrak{m}_1$:
\[
\bm{x}^{x}_{\epsilon}(\theta_{\epsilon}t) \xrightarrow{\mathbb{P}} \mathfrak{m}_{1} \quad \text{for all}\ t\in\left(0,T_{1}\right).
\]
At $\theta_\epsilon T_1$, the process transitions to the second well as the first well's right barrier crosses $\mathfrak{A}$.
Since both barriers of this well exceed $\mathfrak{A}$ on $(T_1,T_2)$, the process then stays near $\mathfrak{m}_2$:
\[
\bm{x}^{x}_{\epsilon}(\theta_{\epsilon}t) \xrightarrow{\mathbb{P}} \mathfrak{m}_{2} \quad \text{for all}\ t\in\left(T_{1},T_{2}\right).
\]
By the same reasoning, the process moves successively to the next well on its right, and 
\[
\bm{x}^{x}_{\epsilon}(\theta_{\epsilon}t) \xrightarrow{\mathbb{P}} \mathfrak{m}_{k} \quad \text{for all}\ t\in\left(T_{k-1},T_{k}\right).
\]

\subsubsection{Behavior of the PDE}
In the spatially periodic setting, the behavior of the diffusion yields the following special case of Theorem~\ref{t: PDE2}:
the PDE limit is determined by the minimum of the well occupied at the terminal time $T$.
\begin{thm}
	\label{t: PDE_period} Let $U$ be as in Section~\ref{sec_per}.
	Then, for every $n\in\mathbb{N}$, $k\in\llbracket n,\infty\rrbracket$, $s\in[T_{n-1},T_n)$, $x\in(\sigma_{n-1},\sigma_{n})$, and $T\in(T_{k-1},T_{k})$ such that $s<T$,
	the solution $u^{T}_{\epsilon}$ to \eqref{e: PDE} satisfies
	\[
	\lim_{\epsilon\to0}u^{T}_{\epsilon}(\theta_\epsilon s,x)=g(\mathfrak{m}_{k}).
	\]
	In particular, by periodicity of $U$, for $T>0$ and $s<T$, if $s-[s]\in(0,T_1)$ and $x-[x]\in(0,\sigma_1)$, or if $s-[s]\in(T_1,1)$ and $x-[x]\in(\sigma_1,1)$,
	\[
	\lim_{\epsilon\to0}u^{T}_{\epsilon}(\theta_\epsilon s,\,x)=\begin{cases}
		g(\mathfrak{m}_1 +[x]+[T]-[s]) & \text{if}\ T-[T]\in\left(0,T_1\right),\\
		g(\mathfrak{m}_2 +[x]+[T]-[s]) & \text{if}\ T-[T]\in\left(T_1,1\right).
	\end{cases}
	\]
\end{thm}

\begin{rem}
	The assumptions of Section~\ref{sec_per} do not prescribe whether the barrier heights of the first well $(0,\sigma_1)$ are above or below $\mathfrak A$ throughout $(T_1+\varrho_1,1-\varrho_1)$ nor whether those of the second well $(\sigma_1,1)$ are above or below $\mathfrak A$ throughout $(\varrho_1,T_1-\varrho_1)$.
	Consequently, the theorem does not provide a general limiting profile for initial data satisfying
	\[
	s-[s]\in(T_1+\varrho_1,1-\varrho_1)
	\quad\text{and}\quad
	x-[x]\in(0,\sigma_1),
	\]
	or
	\[
	s-[s]\in(\varrho_1,T_1-\varrho_1) \quad\text{and}\quad x-[x]\in(\sigma_1,1).
	\]
	Such cases require separate consideration of the relevant barrier heights.
\end{rem}

\subsubsection{Persistent current}

Starting from $x\in(\sigma_0,\sigma_1)$, our diffusion exhibits a
metastable version of the persistent current phenomenon.  By spatial
periodicity, it defines a diffusion on the one-dimensional torus,
whose dynamics at each frozen time $s$ is reversible with respect to
the Gibbs measure proportional to
\[
e^{-U(s,x)/\epsilon}{\rm d}x,
\]
and thus satisfies instantaneous detailed balance.
Nevertheless, the evolving potential induces rightward motion from well to well, with asymptotically negligible leftward transitions.
This yields a persistent directed current on the metastable time-scale through a stochastic-pump mechanism.

\section{Model and Results}\label{sec: model}
Recall that our main object of study is the following time-inhomogeneous parabolic equation:
\begin{equation}
	\begin{cases}
		\partial_{t}u^{T}_{\epsilon}(t,x)-\partial_{x}U(t/\theta_{\epsilon},x)\partial_{x}u^{T}_{\epsilon}(t,x)+\epsilon\partial_{xx}u^{T}_{\epsilon}(t,x)=0, & t<\theta_{\epsilon}T,\\
		u^{T}_{\epsilon}(\theta_{\epsilon}T,x)=g(x),
	\end{cases}\label{e: PDE-main}
\end{equation}
where $T\in\mathbb{R}$ and $g:\mathbb{R}\to\mathbb{R}$ is a bounded continuous function.
Throughout this article, $U:\mathbb{R}\times\mathbb{R}\to\mathbb{R}$ is smooth, and every critical point of $U(t,\cdot)$ is a local minimum or maximum.
We consider double-well and multiple-well settings, related to stochastic resonance and persistent current, respectively.
These settings generalize the examples in Sections~\ref{sec_sym} and \ref{sec_per}, respectively.

By the probabilistic representation \eqref{e: sol_probabilistic}, we study the long-time behavior of the solution $u_\epsilon^T$ by analyzing the diffusion $\bm{x}^{s,x}_{\epsilon}$, $s,x\in\mathbb{R}$, defined by
\begin{equation}
	\begin{cases}
		{\rm d}\bm{x}^{s,x}_{\epsilon}(t)=-\partial_{x}U\left(s+t/\theta_{\epsilon},\bm{x}^{s,x}_{\epsilon}(t)\right){\rm d}t+\sqrt{2\epsilon}{\rm d}B_{t}, & t\ge0,\\
		\bm{x}^{s,x}_{\epsilon}(0)=x.
	\end{cases}\label{eq: SDE-main}
\end{equation}

\subsection{ Double-well potential}\label{sec: Double}

Suppose that $U:\mathbb{R}\times\mathbb{R}\to\mathbb{R}$ is periodic
in time with period $1$, and that for each $t\in\mathbb{R}$, $U(t,\cdot)$
has exactly three critical points: two local minima $\mathfrak{m}_{1}(t)$
and $\mathfrak{m}_{2}(t)$, and one local maximum $\sigma(t)$, satisfying
\[
\mathfrak{m}_{1}(t)<\sigma(t)<\mathfrak{m}_{2}(t).
\]
Assume that $\mathfrak{m}_{1},\mathfrak{m}_{2},\sigma:\mathbb{R}\to\mathbb{R}$
are continuous and that $U$ satisfies the growth condition
\begin{equation}
	\label{eq: growth}
	\lim_{R\to\infty}\inf_{t\in[0,1]}\inf_{|x|\ge R}U(t,x)=\infty.
\end{equation}
This condition ensures that the potential is uniformly confining.

The intervals $(-\infty,\sigma(t))$ and $(\sigma(t),\infty)$, containing $\mathfrak{m}_1(t)$ and $\mathfrak{m}_2(t)$, are the left and right \emph{wells}. Their barrier heights are defined by
\[
D_{1}(t):=U(t,\sigma(t))-U(t,\mathfrak{m}_{1}(t)),\quad D_{2}(t):=U(t,\sigma(t))-U(t,\mathfrak{m}_{2}(t)).
\]
Since $U:\mathbb{R}\times\mathbb{R}\to\mathbb{R}$ and $\mathfrak{m}_1,\mathfrak{m}_2,\sigma:\mathbb{R}\to\mathbb{R}$ are continuous, the barrier heights $D_1$ and $D_2$ are continuous.
To simplify the exposition, we impose the following assumptions, although the results hold more generally.
By time periodicity, we regard time as an element of $\mathbb{R}/\mathbb{Z}$.
\begin{assumption} \label{hyp1} The following conditions hold. 
	\begin{enumerate}
		\item For $i=1,2$, $D_{i}$ attains its unique minimum $D^{\min}_{i}$
		at $t^{\min}_{i}\in(0,1]$ and its unique maximum $D^{\max}_{i}$
		at $t^{\max}_{i}\in(0,1]$. 
		\item For $i=1,2$, $D_{i}$ is strictly increasing from its minimum to
		its maximum and strictly decreasing from its maximum to its minimum,
		with time regarded modulo $1$. 
		\item The functions $D_{1}$ and $D_{2}$ coincide at exactly two points
		$t^{(1)}<t^{(2)}$ in $(0,1)$. 
		\item The initial barrier heights satisfy 
		\[
		D_{1}(0) \ge D_{2}(0).
		\]
		\item The following energy hierarchy holds: 
		\[
		D^{\min}_{1}\le D^{\min}_{2}<D^{{\rm {eq},(1)}}\le D^{{\rm {eq},(2)}}<D^{\max}_{1}\le D^{\max}_{2},
		\]
		where 
		\[
		D^{{\rm eq},(1)}:=D_{1}(t^{(1)})=D_{2}(t^{(1)}),\quad D^{{\rm eq},(2)}:=D_{1}(t^{(2)})=D_{2}(t^{(2)}).
		\]
		\item The critical times satisfy 
		\[
		0<t^{(1)}<t^{\min}_{1}\le t^{\max}_{2}<t^{(2)}<t^{\max}_{1}\le t^{\min}_{2}\le1.
		\]
	\end{enumerate}
\end{assumption}

\begin{figure}
	\centering \begin{tikzpicture}[scale=0.92]
		\draw[line width=0.4mm] (0.5,2.5) cos (3.5,4.5); \draw[line width=0.4mm] (3.5,4.5) sin (6.5,6.5);
		\draw[line width=0.4mm] (6.5,6.5) cos (9.5,4.5); \draw[line width=0.4mm] (9.5,4.5) sin (12.5,2.5);
		\draw[line width=0.4mm] (12.5,2.5) cos (15.5,4.5);
		
		\draw[line width=0.4mm] (0,5) cos (3,3); \draw[line width=0.4mm] (3,3) sin (6,1);
		\draw[line width=0.4mm] (6,1) cos (9,3); \draw[line width=0.4mm] (9,3) sin (12,5);
		\draw[line width=0.4mm] (12,5) cos (15,3);
		
		\fill[white] (14.5,1.9) rectangle (16.1,6.1);
		\fill[white] (-0.1,1.9) rectangle (1.5,6.1);
		
		\draw[dashed] (2,0.6) to (2,6.8);
		\draw[dashed] (14,0.6) to (14,6.8);
		\node[below] at (2,0.3) {$0$};
		\node[below] at (14,0.3) {$1$};
		
		\draw[dashed] (2.5,0.6) to (2.5,3.5);
		\draw[dashed] (10,0.6) to (10,4);
		\node[below] at (2.5,0.3) {$t^{(1)}$};
		\node[below] at (10,0.3) {$t^{(2)}$};
		
		\draw[dashed] (1,6.5) to (6.5,6.5);
		\draw[dashed] (1,2.5) to (12.5,2.5);
		\node[left] at (1,6.5) {$D_{2}^{\max}$};
		\node[left] at (1,2.5) {$D_{2}^{\min}$};
		
		\draw[dashed] (6.5,0.6) to (6.5,6.5);
		\draw[dashed] (12.5,0.6) to (12.5,2.5);
		\node[below] at (6.8,0.45) {$t_{2}^{\max}$};
		\node[below] at (12.8,0.45) {$t_{2}^{\min}$};
		
		\draw[dashed] (1,5) to (12,5);
		\draw[dashed] (1,1) to (6,1);
		\node[left] at (1,5) {$D_{1}^{\max}$};
		\node[left] at (1,1) {$D_{1}^{\min}$};
		
		\draw[dashed] (12,0.6) to (12,5);
		\draw[dashed] (6,0.6) to (6,1);
		\node[below] at (12.1,0.45) {$t_{1}^{\max}$};
		\node[below] at (6.1,0.45) {$t_{1}^{\min}$};
		
		\node[right] at (10,5.5) {$D_{2}(t)$};
		\node[right] at (8,1) {$D_{1}(t)$};
		\draw[-latex,dash pattern=on 1.5pt off 1pt] (10,5.5) to (9,5.2);
		\draw[-latex,dash pattern=on 1.5pt off 1pt] (8,1) to (7.2,1.3);
	\end{tikzpicture}\caption{Graph of $D_{1}(t)$ and $D_{2}(t)$.}
	\label{fig_D} 
\end{figure}
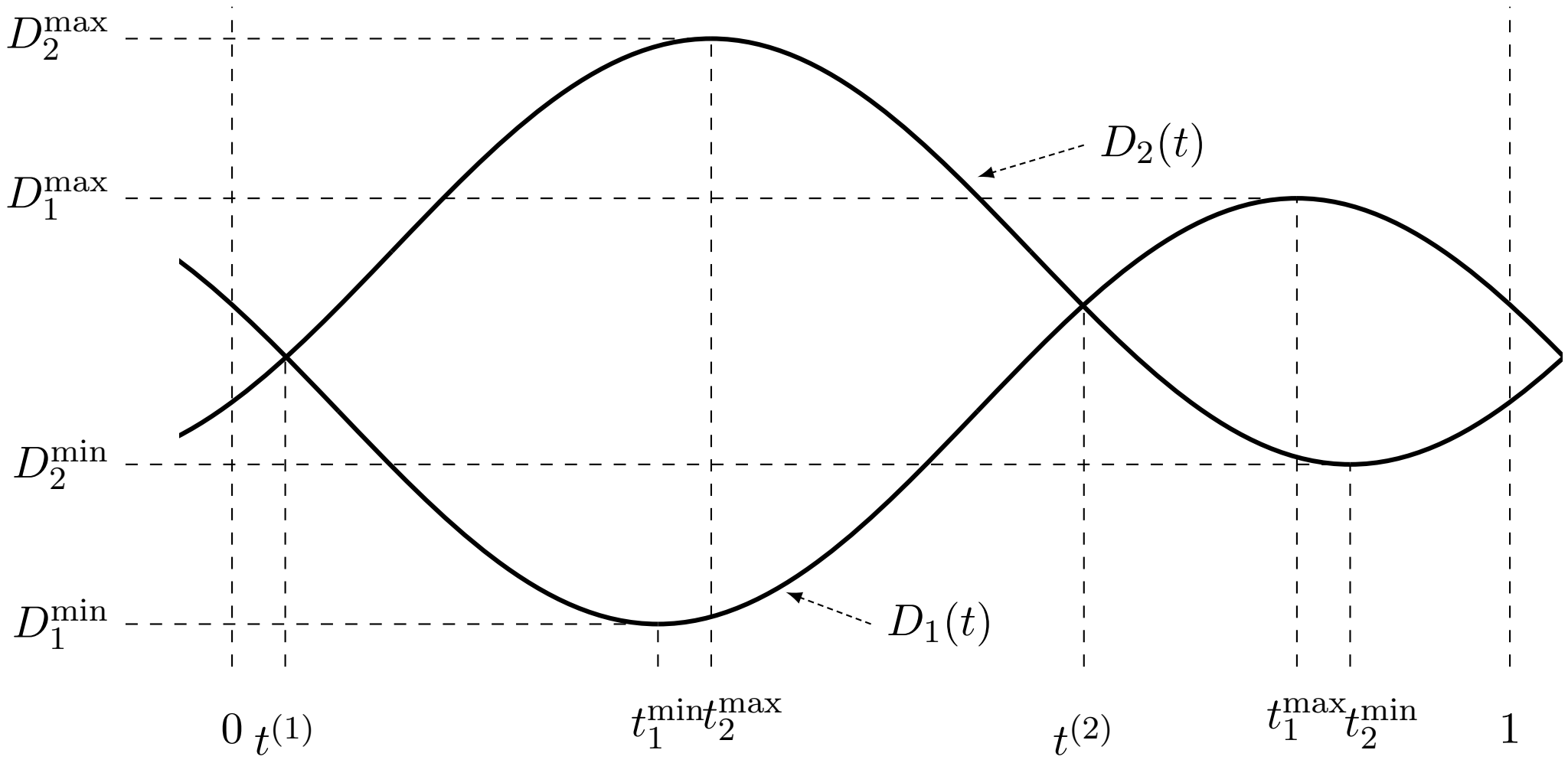

Figure~\ref{fig_D} shows barrier heights $D_1$ and $D_2$ satisfying Assumption~\ref{hyp1}.

\begin{figure}
	\subfloat[$\mathfrak{A}\in(0,D^{\min}_{1})$]{\centering \begin{tikzpicture}[scale=0.46]
			\draw[line width=0.4mm] (0.5,2.5) cos (3.5,4.5); \draw[line width=0.4mm] (3.5,4.5) sin (6.5,6.5);
			\draw[line width=0.4mm] (6.5,6.5) cos (9.5,4.5); \draw[line width=0.4mm] (9.5,4.5) sin (12.5,2.5);
			\draw[line width=0.4mm] (12.5,2.5) cos (15.5,4.5);
			
			\draw[line width=0.4mm] (0,5) cos (3,3); \draw[line width=0.4mm] (3,3) sin (6,1);
			\draw[line width=0.4mm] (6,1) cos (9,3); \draw[line width=0.4mm] (9,3) sin (12,5);
			\draw[line width=0.4mm] (12,5) cos (15,3);
			
			\fill[white] (14.5,1.9) rectangle (16.1,6.1);
			\fill[white] (-0.1,1.9) rectangle (1.5,6.1);
			
			\draw[dashed] (2,0.6) to (2,6.8);
			\draw[dashed] (14,0.6) to (14,6.8);
			\node[below] at (2,0.3) {$0$};
			\node[below] at (14,0.3) {$1$};
			
			\node[right] at (10,5.5) {$D_{2}(t)$};
			\node[right] at (8,1) {$D_{1}(t)$};
			\draw[-latex,dash pattern=on 1.5pt off 1pt] (10,5.5) to (9,5.2);
			\draw[-latex,dash pattern=on 1.5pt off 1pt] (8,1) to (7.2,1.3);
			
			\draw[dashed] (1,0.7) to (15,0.7);
			\node[left] at (1,0.7) {$\mathfrak{A}$};
		\end{tikzpicture}
		
	}\subfloat[$\mathfrak{A}\in(D^{\min}_{1},D^{\min}_{2})$]{\centering \begin{tikzpicture}[scale=0.46]
			\draw[line width=0.4mm] (0.5,2.5) cos (3.5,4.5); \draw[line width=0.4mm] (3.5,4.5) sin (6.5,6.5);
			\draw[line width=0.4mm] (6.5,6.5) cos (9.5,4.5); \draw[line width=0.4mm] (9.5,4.5) sin (12.5,2.5);
			\draw[line width=0.4mm] (12.5,2.5) cos (15.5,4.5);
			
			\draw[line width=0.4mm] (0,5) cos (3,3); \draw[line width=0.4mm] (3,3) sin (6,1);
			\draw[line width=0.4mm] (6,1) cos (9,3); \draw[line width=0.4mm] (9,3) sin (12,5);
			\draw[line width=0.4mm] (12,5) cos (15,3);
			
			\fill[white] (14.5,1.9) rectangle (16.1,6.1);
			\fill[white] (-0.1,1.9) rectangle (1.5,6.1);
			
			\draw[dashed] (2,0.6) to (2,6.8);
			\draw[dashed] (14,0.6) to (14,6.8);
			\node[below] at (2,0.3) {$0$};
			\node[below] at (14,0.3) {$1$};
			
			\node[right] at (10,5.5) {$D_{2}(t)$};
			\node[right] at (8,1) {$D_{1}(t)$};
			\draw[-latex,dash pattern=on 1.5pt off 1pt] (10,5.5) to (9,5.2);
			\draw[-latex,dash pattern=on 1.5pt off 1pt] (8,1) to (7.2,1.3);
			
			\draw[dashed] (1,1.5) to (15,1.5);
			\node[left] at (1,1.5) {$\mathfrak{A}$};
			
			\draw[dashed] (4.6,0.6) to (4.6,1.5);
			\node[below] at (4.6,0.5) {$T_{1}(\mathfrak{A})$};
		\end{tikzpicture}
		
	}\\
	\subfloat[$\mathfrak{A}\in(D^{\min}_{2},D_{2}(0))$]{\centering \begin{tikzpicture}[scale=0.46]
			\draw[line width=0.4mm] (0.5,2.5) cos (3.5,4.5); \draw[line width=0.4mm] (3.5,4.5) sin (6.5,6.5);
			\draw[line width=0.4mm] (6.5,6.5) cos (9.5,4.5); \draw[line width=0.4mm] (9.5,4.5) sin (12.5,2.5);
			\draw[line width=0.4mm] (12.5,2.5) cos (15.5,4.5);
			
			\draw[line width=0.4mm] (0,5) cos (3,3); \draw[line width=0.4mm] (3,3) sin (6,1);
			\draw[line width=0.4mm] (6,1) cos (9,3); \draw[line width=0.4mm] (9,3) sin (12,5);
			\draw[line width=0.4mm] (12,5) cos (15,3);
			
			\fill[white] (14.5,1.9) rectangle (16.1,6.1);
			\fill[white] (-0.1,1.9) rectangle (1.5,6.1);
			
			\draw[dashed] (2,0.6) to (2,6.8);
			\draw[dashed] (14,0.6) to (14,6.8);
			\node[below] at (2,0.3) {$0$};
			\node[below] at (14,0.3) {$1$};
			
			\node[right] at (10,5.5) {$D_{2}(t)$};
			\node[right] at (8,1) {$D_{1}(t)$};
			\draw[-latex,dash pattern=on 1.5pt off 1pt] (10,5.5) to (9,5.2);
			\draw[-latex,dash pattern=on 1.5pt off 1pt] (8,1) to (7.2,1.3);
			
			\draw[dashed] (1,2.7) to (15,2.7);
			\node[left] at (1,2.7) {$\mathfrak{A}$};
			
			\draw[dashed] (3.3,0.6) to (3.3,2.7);
			\node[below] at (3.45,0.5) {$T_{1}(\mathfrak{A})$};
			\draw[dashed] (11.5,0.6) to (11.5,2.7);
			\node[below] at (12.35,0.5) {$T_{2}(\mathfrak{A})$};
		\end{tikzpicture}
		
	}\subfloat[$\mathfrak{A}\in(D_{2}(0),D^{{\rm eq},(1)})$]{\centering \begin{tikzpicture}[scale=0.46]
			\draw[line width=0.4mm] (0.5,2.5) cos (3.5,4.5); \draw[line width=0.4mm] (3.5,4.5) sin (6.5,6.5);
			\draw[line width=0.4mm] (6.5,6.5) cos (9.5,4.5); \draw[line width=0.4mm] (9.5,4.5) sin (12.5,2.5);
			\draw[line width=0.4mm] (12.5,2.5) cos (15.5,4.5);
			
			\draw[line width=0.4mm] (0,5) cos (3,3); \draw[line width=0.4mm] (3,3) sin (6,1);
			\draw[line width=0.4mm] (6,1) cos (9,3); \draw[line width=0.4mm] (9,3) sin (12,5);
			\draw[line width=0.4mm] (12,5) cos (15,3);
			
			\fill[white] (14.5,1.9) rectangle (16.1,6.1);
			\fill[white] (-0.1,1.9) rectangle (1.5,6.1);
			
			\draw[dashed] (2,0.6) to (2,6.8);
			\draw[dashed] (14,0.6) to (14,6.8);
			\node[below] at (2,0.3) {$0$};
			\node[below] at (14,0.3) {$1$};
			
			\node[right] at (10,5.5) {$D_{2}(t)$};
			\node[right] at (8,1) {$D_{1}(t)$};
			\draw[-latex,dash pattern=on 1.5pt off 1pt] (10,5.5) to (9,5.2);
			\draw[-latex,dash pattern=on 1.5pt off 1pt] (8,1) to (7.2,1.3);
			
			\draw[dashed] (1,3.3) to (15,3.3);
			\node[left] at (1,3.3) {$\mathfrak{A}$};
			
			\draw[dashed] (2.7,0.6) to (2.7,3.3);
			\node[below] at (3.45,0.5) {$T_{1}(\mathfrak{A})$};
			\draw[dashed] (10.8,0.6) to (10.8,3.3);
			\node[below] at (11.2,0.5) {$T_{2}(\mathfrak{A})$};
		\end{tikzpicture}
		
	}\\
	\subfloat[$\mathfrak{A}\in[D^{{\rm eq},(1)},D^{{\rm eq},(2)})$]{\centering \begin{tikzpicture}[scale=0.46]
			\draw[line width=0.4mm] (0.5,2.5) cos (3.5,4.5); \draw[line width=0.4mm] (3.5,4.5) sin (6.5,6.5);
			\draw[line width=0.4mm] (6.5,6.5) cos (9.5,4.5); \draw[line width=0.4mm] (9.5,4.5) sin (12.5,2.5);
			\draw[line width=0.4mm] (12.5,2.5) cos (15.5,4.5);
			
			\draw[line width=0.4mm] (0,5) cos (3,3); \draw[line width=0.4mm] (3,3) sin (6,1);
			\draw[line width=0.4mm] (6,1) cos (9,3); \draw[line width=0.4mm] (9,3) sin (12,5);
			\draw[line width=0.4mm] (12,5) cos (15,3);
			
			\fill[white] (14.5,1.9) rectangle (16.1,6.1);
			\fill[white] (-0.1,1.9) rectangle (1.5,6.1);
			
			\draw[dashed] (2,0.6) to (2,6.8);
			\draw[dashed] (14,0.6) to (14,6.8);
			\node[below] at (2,0.3) {$0$};
			\node[below] at (14,0.3) {$1$};
			
			\node[right] at (10,5.5) {$D_{2}(t)$};
			\node[right] at (8,1) {$D_{1}(t)$};
			\draw[-latex,dash pattern=on 1.5pt off 1pt] (10,5.5) to (9,5.2);
			\draw[-latex,dash pattern=on 1.5pt off 1pt] (8,1) to (7.2,1.3);
			
			\draw[dashed] (1,3.7) to (15,3.7);
			\node[left] at (1,3.7) {$\mathfrak{A}$};
			
			\draw[dashed] (2.5,0.6) to (2.5,3.5);
			\node[below] at (3,0.3) {$t^{(1)}$};
			\draw[dashed] (10.3,0.6) to (10.3,3.7);
			\node[below] at (10.5,0.3) {$T_{2}(\mathfrak{A})$};
		\end{tikzpicture}
		
	}\subfloat[$\mathfrak{A}\in[D^{{\rm eq},(2)},\infty)$]{\centering \begin{tikzpicture}[scale=0.46]
			\draw[line width=0.4mm] (0.5,2.5) cos (3.5,4.5); \draw[line width=0.4mm] (3.5,4.5) sin (6.5,6.5);
			\draw[line width=0.4mm] (6.5,6.5) cos (9.5,4.5); \draw[line width=0.4mm] (9.5,4.5) sin (12.5,2.5);
			\draw[line width=0.4mm] (12.5,2.5) cos (15.5,4.5);
			
			\draw[line width=0.4mm] (0,5) cos (3,3); \draw[line width=0.4mm] (3,3) sin (6,1);
			\draw[line width=0.4mm] (6,1) cos (9,3); \draw[line width=0.4mm] (9,3) sin (12,5);
			\draw[line width=0.4mm] (12,5) cos (15,3);
			
			\fill[white] (14.5,1.9) rectangle (16.1,6.1);
			\fill[white] (-0.1,1.9) rectangle (1.5,6.1);
			
			\draw[dashed] (2,0.6) to (2,6.8);
			\draw[dashed] (14,0.6) to (14,6.8);
			\node[below] at (2,0.3) {$0$};
			\node[below] at (14,0.3) {$1$};
			
			\node[right] at (10,5.5) {$D_{2}(t)$};
			\node[right] at (7.5,1) {$D_{1}(t)$};
			\draw[-latex,dash pattern=on 1.5pt off 1pt] (10,5.5) to (9,5.2);
			\draw[-latex,dash pattern=on 1.5pt off 1pt] (7.8,1) to (7.2,1.3);
			
			\draw[dashed] (1,4.5) to (15,4.5);
			\node[left] at (1,4.5) {$\mathfrak{A}$};
			
			\draw[dashed] (2.5,0.6) to (2.5,3.5);
			\draw[dashed] (10,0.6) to (10,4);
			\node[below] at (3,0.3) {$t^{(1)}$};
			\node[below] at (10,0.3) {$t^{(2)}$};
		\end{tikzpicture}
		
	}
	
	\caption{Transition thresholds in the different regimes of $\mathfrak{A}$.}
	\label{fig:A} 
\end{figure}
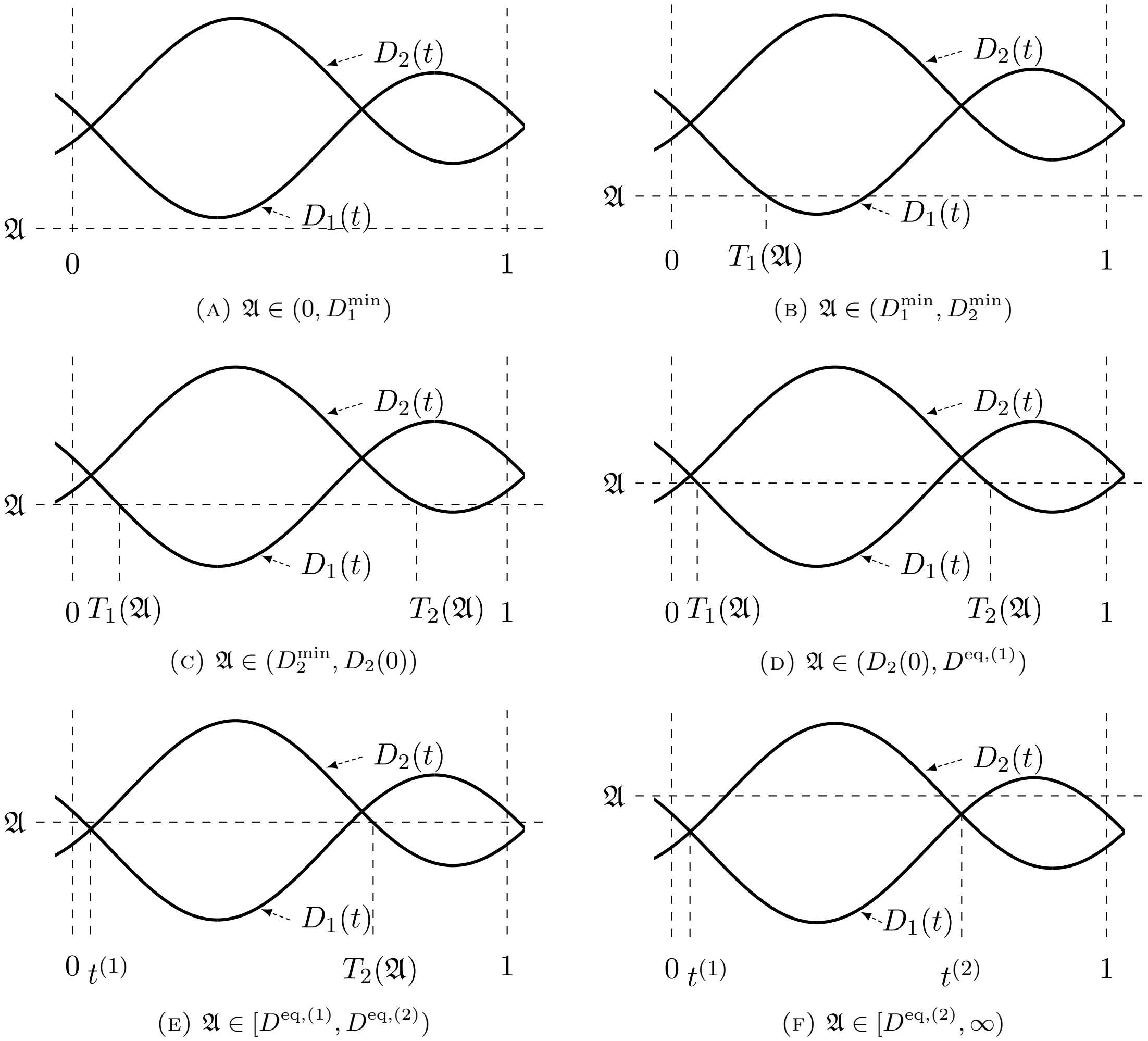

For $D>0$, define 
\[
\begin{aligned}T_{1}(D) & :=\inf\{t>0:D_{1}(t)=D\},\\
	T_{2}(D) & :=\inf\{t>t^{\max}_{2}:D_{2}(t)=D\}.
\end{aligned}
\]
Figure~\ref{fig:A} shows $T_1(\mathfrak{A})$, $T_2(\mathfrak{A})$, $t^{(1)}$, and $t^{(2)}$ in the different regimes.

\begin{rem}
	Consider the symmetric case $U(t,x)=V(x)+A(t)x$, with $V,A:\mathbb{R}\to\mathbb{R}$
	as in Section~\ref{sec_sym}. With the identification
	\[
	D_{1}=D^{-}\qquad\text{and}\qquad D_{2}=D^{+},
	\]
	the critical times and barrier heights satisfy Assumption~\ref{hyp1} as follows:
	\begin{itemize}
		\item $t^{\min}_{1}=t^{\max}_{2}=t^{(0)}$ and $t^{\max}_{1}=t^{\min}_{2}=1$.
		\smallskip{}
		
		\item $D^{\min}_{1}=D^{\min}_{2}$, $D^{\max}_{1}=D^{\max}_{2}$, and $D^{{\rm eq},(1)}=D^{{\rm eq},(2)}$. 
	\end{itemize}
	Thus, Section~\ref{sec_sym} is a special case of this setting.
\end{rem}

For $\mathfrak{A}>0$ and $s\in\mathbb R$, define
\begin{equation}
	\label{e: tau}
	\tau_{\mathfrak A}(s):=\inf\{t>s:\min\{D_1(t),D_2(t)\}<\mathfrak A\}.
\end{equation}
The time $\tau_{\mathfrak A}(s)$ marks the beginning of the first time interval after $s$ during which the smaller barrier height is less than $\mathfrak{A}$.
If such an interval begins at or contains $s$, then $\tau_{\mathfrak A}(s)=s$;
if there is no such interval, then $\tau_{\mathfrak A}(s)=\infty$.

The following theorem, which is one of our main results,
describes the asymptotic behavior of the solution $u_\epsilon^T$ to \eqref{e: PDE-main}.
\begin{thm}
	\label{t: PDE1}
	Suppose that $\mathfrak A\notin\{D_1^{\min},D_2^{\min}\}$.
	Fix $s<T$ and $(s_\epsilon)_{\epsilon>0}$ such that $s_\epsilon \to s$ as $\epsilon\to0$. Let $u_\epsilon^T$ solve \eqref{e: PDE-main}.
	\begin{enumerate}
		\item If $T<\tau_{\mathfrak A}(s)$, $x\ne\sigma(s)$, and the barrier height of the initial well at time $s$ exceeds $\mathfrak{A}$, then
		\[
		\lim_{\epsilon\to0}u_\epsilon^T(\theta_\epsilon s_\epsilon,x)=
		\begin{cases}
			g(\mathfrak{m}_1(T)),&x<\sigma(s),\quad D_1(s)>\mathfrak A,\\
			g(\mathfrak{m}_2(T)),&x>\sigma(s),\quad D_2(s)>\mathfrak A.
		\end{cases}
		\]
		In particular, if $\mathfrak A<D_1^{\min}$, this conclusion holds for
		every $s<T$ and $x\ne\sigma(s)$.
		\item If $T>\tau_{\mathfrak A}(s)$, the following hold for every $x\in\mathbb R$.
		\begin{enumerate}
			\item If $D_1^{\min}<\mathfrak A<D_2^{\min}$, then
			\[
			\lim_{\epsilon\to0}u_\epsilon^T(\theta_\epsilon s_\epsilon,x)=g(\mathfrak{m}_2(T)).
			\]
			\item If $D_2^{\min}<\mathfrak A<D^{{\rm eq},(1)}$ and
			$T-[T]\notin\{T_1(\mathfrak A),T_2(\mathfrak A)\}$, then
			\[
			\lim_{\epsilon\to0}u_\epsilon^T(\theta_\epsilon s_\epsilon,x)=
			\begin{cases}
				g(\mathfrak{m}_1(T)),&T-[T]\in[0,T_1(\mathfrak A))\cup(T_2(\mathfrak A),1),\\
				g(\mathfrak{m}_2(T)),&T-[T]\in(T_1(\mathfrak A),T_2(\mathfrak A)).
			\end{cases}
			\]
			\item If $D^{{\rm eq},(1)}\leq\mathfrak A<D^{{\rm eq},(2)}$ and
			$T-[T]\notin\{t^{(1)},T_2(\mathfrak A)\}$, then
			\[
			\lim_{\epsilon\to0}u_\epsilon^T(\theta_\epsilon s_\epsilon,x)=
			\begin{cases}
				g(\mathfrak{m}_1(T)),&T-[T]\in[0,t^{(1)})\cup(T_2(\mathfrak A),1),\\
				g(\mathfrak{m}_2(T)),&T-[T]\in(t^{(1)},T_2(\mathfrak A)).
			\end{cases}
			\]
			\item If $D^{{\rm eq},(2)}\leq\mathfrak A$ and
			$T-[T]\notin\{t^{(1)},t^{(2)}\}$, then
			\[
			\lim_{\epsilon\to0}u_\epsilon^T(\theta_\epsilon s_\epsilon,x)=
			\begin{cases}
				g(\mathfrak{m}_1(T)),&T-[T]\in[0,t^{(1)})\cup(t^{(2)},1),\\
				g(\mathfrak{m}_2(T)),&T-[T]\in(t^{(1)},t^{(2)}).
			\end{cases}
			\]
		\end{enumerate}
	\end{enumerate}
\end{thm}

\begin{rem}
	\label{rem_Ds}
	Let $i$ be the index of the initial well and suppose that $D_i(s)=\mathfrak{A}$.
	If $D_i<\mathfrak{A}$ for some interval $(s,s+\delta]$, then $\tau_{\mathfrak A}(s)=s$, and part (2) applies.
	If $D_i>\mathfrak{A}$ immediately after $s$ and $\tau_{\mathfrak A}(s)>s$,
	our assumptions do not determine the limiting probability of escape near $s$ (cf. Remark~\ref{rem: cri2}).
	Consequently, for terminal times $s<T<\tau_{\mathfrak A}(s)$, part (1) gives no general formula for the limit.
\end{rem}

\begin{rem}
	\label{rem_tau}
	Suppose that $\tau_{\mathfrak{A}}(s)<\infty$.
	On an interval immediately after $\tau_{\mathfrak A}(s)$, the barrier height of the shallower well is below $\mathfrak A$, so escape from that well takes a time negligible compared with $\theta_\epsilon$.
	At admissible fixed rescaled times in this interval, the diffusion concentrates near the minimum of the deeper well, regardless of its initial position.
	The subsequent transitions follow the pattern described in part (2).
	Hence, for every admissible terminal time $T>\tau_{\mathfrak A}(s)$, the probabilistic representation \eqref{e: sol_probabilistic} gives
	\[
	\lim_{\epsilon\to0}u_\epsilon^T(\theta_\epsilon s,x)
	= g\bigl(\mathfrak m_{i(T)}(T)\bigr),
	\qquad x\in\mathbb R,
	\]
	where $i(T)$ is the well index specified in part (2).
	In particular, the limiting profile is constant in $x$.
\end{rem}

\begin{rem}
	\begin{enumerate}		
		\item Our results do not determine the behavior at certain switching times.
		For $s=0$, examples include $T=T_1(\mathfrak{A})$ when $\mathfrak{A}\in(D_1^{\min},D^{{\rm eq},(1)})$, and $T=t^{(1)}$ when $\mathfrak{A}>D^{{\rm eq},(1)}$;
		see Remark~\ref{rem: cri1}.
		
		\item The cases $\mathfrak{A}=D_1^{\min}$ and $\mathfrak{A}=D_2^{\min}$ are not covered by our method;
		see the discussion in Remark~\ref{rem: cri2}.
	\end{enumerate}
\end{rem}

\begin{rem}
	The arguments can also be adapted to certain potentials that are discontinuous in time.
	For instance, let $W:\mathbb{R}\to\mathbb{R}$ be a smooth potential satisfying the condition \eqref{eq: growth} and having exactly three critical points
	\[
	-1<0<1,
	\]
	where $\pm1$ are local minima and $0$ is a local maximum. Suppose,
	for example, that 
	\[
	H_{2}=W(0)-W(-1)>W(0)-W(1)=H_{1}.
	\]
	Define the time-dependent potential by 
	\[
	U(t,x)=\begin{cases}
		W(x), & 0\le t<1/2,\\
		W(-x), & 1/2\le t<1,
	\end{cases}
	\]
	and extend it periodically in time. Then $U$ is discontinuous in time at $t\in(1/2)\mathbb{Z}$. Nevertheless, the arguments apply separately on each interval on which the potential is fixed.
	
	In this example, the barrier heights of the two wells are interchanged at $t\in(1/2)\mathbb{Z}$:
	they are $(H_{2},H_{1})$ on $[0,1/2)+\mathbb{Z}$ and $(H_{1},H_{2})$ on $[1/2,1)+\mathbb{Z}$.
	Accordingly, we distinguish the three regimes 
	\[
	\mathfrak{A}\in(0,H_{1}),\qquad\mathfrak{A}\in(H_{1},H_{2}),\qquad\mathfrak{A}\in(H_{2},\infty).
	\]
\end{rem}

\subsection{ Multiple-well potential}\label{sec: Multiple}

This setting generalizes Section~\ref{sec_per} without requiring periodicity.

For each $t\in\mathbb{R}$, suppose that the critical points of $U(t,\cdot)$ consist of countably many local minima $\{\mathfrak{m}_n(t):n\in\mathbb{Z}\}$ and maxima $\{\sigma_n(t):n\in\mathbb{Z}\}$, ordered as
\[
\cdots<\sigma_{n-1}(t)<\mathfrak{m}_{n}(t)<\sigma_{n}(t)<\mathfrak{m}_{n+1}(t)<\cdots\quad;\quad n\in\mathbb{Z}.
\]
Assume that $\mathfrak{m}_n$ and $\sigma_n$ are continuous for each $n\in\mathbb{Z}$.
We call $(\sigma_{n-1}(t),\sigma_n(t))$, containing the unique minimum $\mathfrak{m}_n(t)$, the $n$-th \emph{well}.
Its right and left barrier heights are
\[
\begin{aligned}D^{\to}_{n}(t) & :=U\left(t,\sigma_{n}(t)\right)-U\left(t,\mathfrak{m}_{n}(t)\right),\\
	D^{\leftarrow}_{n}(t) & :=U\left(t,\sigma_{n-1}(t)\right)-U\left(t,\mathfrak{m}_{n}(t)\right).
\end{aligned}
\]
Since $U:\mathbb{R}\times\mathbb{R}\to\mathbb{R}$ and $\mathfrak{m}_n,\sigma_n:\mathbb{R}\to\mathbb{R}$, $n\in\mathbb{Z}$, are continuous, these barrier heights are continuous. In the multiple-well setting, we impose the following assumption.
\begin{assumption} \label{hyp2}Let $T_{0}=\varrho_0=0$, and let $(T_{n})_{n\ge1}$,
	$(\varrho_{n})_{n\ge1}$ be sequences of positive numbers such that
	for every $n\ge1$, 
	\begin{enumerate}
		\item $T_{n-1}+\varrho_{n-1}<T_{n}-\varrho_{n}<T_{n}+\varrho_{n}<T_{n+1}-\varrho_{n+1}$. 
		\item $D^{\leftarrow}_{n}(t)>\mathfrak{A}$ for $t\in[T_{n-1}-\varrho_{n-1},T_{n}+\varrho_{n}]$. 
		\item $D^{\to}_{n}(t)>\mathfrak{A}$ for $t\in[T_{n-1}-\varrho_{n-1},T_{n})$,
		$D^{\to}_{n}(T_{n})=\mathfrak{A}$, and $D^{\to}_{n}(t)<\mathfrak{A}$
		for $t\in(T_{n},T_{n}+\varrho_{n}]$. 
	\end{enumerate}
\end{assumption} 
\begin{rem}
	In the spatially periodic setting of Section~\ref{sec_per},
	\begin{itemize}
		\item For all $k\in\mathbb{Z}$ and $t\in\mathbb{R}$, 
		\[
		\begin{aligned} & \mathfrak{m}_{2k+1}(t)=\mathfrak{m}_{1}+k,\quad\mathfrak{m}_{2k+2}(t)=\mathfrak{m}_{2}+k,\\
			& \sigma_{2k}(t)=k,\quad\sigma_{2k+1}(t)=\sigma_{1}+k.
		\end{aligned}
		\]
		\item For all $k\in\mathbb{Z}$ and $t,x\in\mathbb{R}$, 
		\[
		U(t,x+k)=U(t,x).
		\]
		\item $T_0=0$ and, for all $k\in\mathbb{N}$, 
		\[
		\begin{aligned}T_{k} & =\begin{cases}
				m & k=2m,\\
				T_{1}+m & k=2m+1,
			\end{cases}\\
			\varrho_{k} & =\varrho_{1}.
		\end{aligned}
		\]
	\end{itemize}
	Thus, Section~\ref{sec_per} is a special case of this setting.
\end{rem}

The following theorem is our second main result. It describes the PDE limit in the multiple-well setting and generalizes Theorem~\ref{t: PDE_period}.
\begin{thm}
	\label{t: PDE2} Fix $k\in\mathbb{N}$ and  $T\in(T_{k-1},T_{k})$. For every $n\in\llbracket 1, k\rrbracket$, $s\in[T_{n-1},T_n)\cap(-\infty,T)$, $x\in(\sigma_{n-1}(s),\sigma_{n}(s))$, and $(s_\epsilon)_{\epsilon>0}$ such that $s_\epsilon\to s$ as $\epsilon\to0$,
	the solution $u^{T}_{\epsilon}$ to \eqref{e: PDE-main} satisfies
	\[
	\lim_{\epsilon\to0}u^{T}_{\epsilon}(\theta_\epsilon s_\epsilon,x)=g(\mathfrak{m}_{k}(T)).
	\]
\end{thm}

\subsection{Metastability of time-inhomogeneous diffusion processes}

\label{sec: diffusion}
In this subsection, we present metastability results for the diffusion process.

\subsubsection{Model reduction}

\label{subsec: Metastability}

We first establish a model reduction for the diffusion process.
Unlike the Markov chain model reduction obtained in \cite{LLS1,LLS2}, the limiting chain in the present setting is deterministic. 
Let $S$ denote the set of indices of the local minima:
\[
S:=\begin{cases}
	\{1,2\} & \text{in the double-well setting},\\
	\mathbb{Z} & \text{in the multiple-well setting}.
\end{cases}
\]
For $i\in S$ and $r>0$, we define the time-dependent \emph{metastable
	valleys} by 
\[
\mathcal{E}^{r}_{i}(t):=\left[\mathfrak{m}_{i}(t)-r,\mathfrak{m}_{i}(t)+r\right].
\]

Recall from \eqref{e: tau} the definition of $\tau_{\mathfrak{A}}(s)$.
The following theorem shows that, at any finite collection of times away from the switching
times, the diffusion is observed in specified metastable valleys with probability tending to
one as $\epsilon\to0$.
\begin{thm}
	\label{t: main_reduction1}
	Suppose that $U$ satisfies the assumptions of Section~\ref{sec: Double}, and that $\mathfrak A\notin\{D_1^{\min},D_2^{\min}\}$.
	Fix $s\in\mathbb R$, $r>0$, and let $s_\epsilon\to s$ as $\epsilon\to0$.
	In each assertion below, let the observation times $t_1^-,\ldots,t_m^-,t_1^+,\ldots,t_n^+>s$ be chosen from the specified intervals, and let $t_j^{-,\epsilon}\to t_j^-$ and $t_i^{+,\epsilon}\to t_i^+$ as $\epsilon\to0$.
	\begin{enumerate}
		\item \textbf{Before $\tau_{\mathfrak A}(s)$.}
		If $x<\sigma(s)$ and $D_1(s)>\mathfrak A$, then, for any
		$t_1^-,\ldots,t_m^-\in(s,\tau_{\mathfrak A}(s))$,
		\[
		\lim_{\epsilon\to0}\mathbb P\left[
		\bigcap_{j=1}^{m}
		\left\{\bm x_\epsilon^{s_\epsilon,x}\bigl(\theta_\epsilon(t_j^{-,\epsilon}-s_\epsilon)\bigr)
		\in\mathcal E_1^r(t_j^-)\right\}\right]=1.
		\]
		If $x>\sigma(s)$ and $D_2(s)>\mathfrak A$, then, for any
		$t_1^+,\ldots,t_n^+\in(s,\tau_{\mathfrak A}(s))$,
		\[
		\lim_{\epsilon\to0}\mathbb P\left[
		\bigcap_{i=1}^{n}
		\left\{\bm x_\epsilon^{s_\epsilon,x}\bigl(\theta_\epsilon(t_i^{+,\epsilon}-s_\epsilon)\bigr)
		\in\mathcal E_2^r(t_i^+)\right\}\right]=1.
		\]
		In particular, if $\mathfrak A<D_1^{\min}$, then
		$\tau_{\mathfrak A}(s)=\infty$, and these conclusions hold at every
		finite collection of observation times greater than $s$.
		
		\item \textbf{After $\tau_{\mathfrak A}(s)$.}
		The following conclusions hold for every $x\in\mathbb R$.
		\begin{enumerate}
			\item If $D_1^{\min}<\mathfrak A<D_2^{\min}$, then, for any
			$t_1^+,\ldots,t_n^+>\tau_{\mathfrak A}(s)$,
			\[
			\lim_{\epsilon\to0}\mathbb P\left[
			\bigcap_{i=1}^{n}
			\left\{\bm x_\epsilon^{s_\epsilon,x}\bigl(\theta_\epsilon(t_i^{+,\epsilon}-s_\epsilon)\bigr)
			\in\mathcal E_2^r(t_i^+)\right\}\right]=1.
			\]
			\item Suppose that $\mathfrak A>D_2^{\min}$. Choose all observation
			times greater than $\tau_{\mathfrak A}(s)$ and satisfying the
			following conditions:
			\begin{enumerate}
				\item If $D_2^{\min}<\mathfrak A<D^{{\rm eq},(1)}$,
				\[
				\begin{aligned}
					t_j^--[t_j^-]&\in[0,T_1(\mathfrak A))\cup(T_2(\mathfrak A),1),
					&&j\in\{1,\ldots,m\},\\
					t_i^+-[t_i^+]&\in(T_1(\mathfrak A),T_2(\mathfrak A)),
					&&i\in\{1,\ldots,n\}.
				\end{aligned}
				\]
				\item If $D^{{\rm eq},(1)}\leq\mathfrak A<D^{{\rm eq},(2)}$,
				\[
				\begin{aligned}
					t_j^--[t_j^-]&\in[0,t^{(1)})\cup(T_2(\mathfrak A),1),
					&&j\in\{1,\ldots,m\},\\
					t_i^+-[t_i^+]&\in(t^{(1)},T_2(\mathfrak A)),
					&&i\in\{1,\ldots,n\}.
				\end{aligned}
				\]
				\item If $D^{{\rm eq},(2)}\leq\mathfrak A$,
				\[
				\begin{aligned}
					t_j^--[t_j^-]&\in[0,t^{(1)})\cup(t^{(2)},1),
					&&j\in\{1,\ldots,m\},\\
					t_i^+-[t_i^+]&\in(t^{(1)},t^{(2)}),
					&&i\in\{1,\ldots,n\}.
				\end{aligned}
				\]
			\end{enumerate}
			Then
			\[
			\lim_{\epsilon\to0}\mathbb P\left[
			\bigcap_{j=1}^{m}
			\left\{\bm x_\epsilon^{s_\epsilon,x}\bigl(\theta_\epsilon(t_j^{-,\epsilon}-s_\epsilon)\bigr)
			\in\mathcal E_1^r(t_j^-)\right\}
			\cap
			\bigcap_{i=1}^{n}
			\left\{\bm x_\epsilon^{s_\epsilon,x}\bigl(\theta_\epsilon(t_i^{+,\epsilon}-s_\epsilon)\bigr)
			\in\mathcal E_2^r(t_i^+)\right\}\right]=1.
			\]
		\end{enumerate}
	\end{enumerate}
	The conclusions in (1) and (2) also hold jointly for any finite collection of admissible observation times.
\end{thm}

\begin{rem}
	At each admissible rescaled time $t>\tau_{\mathfrak{A}}(s)$, the local minimum near which the diffusion concentrates does not depend on the initial position $x\in\mathbb{R}$.
	See Remark~\ref{rem_tau}.
\end{rem}

We are now ready to prove Theorem~\ref{t: PDE1}.
\begin{proof}[Proof of Theorem~\ref{t: PDE1}]
	Fix an admissible terminal time $T\in\mathbb{R}$, initial time $s<T$, and initial position
	$x\in\mathbb{R}$, and let $i\in\{1,2\}$ be the index of minimum corresponding to $T,s,x$.
	By Theorem~\ref{t: main_reduction1}, for every $r>0$,
	\[
	\lim_{\epsilon\to0}\mathbb{P}\left[\bm{x}_{\epsilon}^{s_\epsilon,x}(\theta_\epsilon (T-s_\epsilon))\in\mathcal{E}_i^r(T)\right]=1.
	\]
	By \eqref{e: sol_probabilistic},
	\begin{equation}
		\begin{aligned}
			\left|u^{T}_{\epsilon}(\theta_\epsilon s_\epsilon,x)-g(\mathfrak{m}_{i}(T))\right|
			&\le \sup_{y\in\mathcal{E}^{r}_{i}(T)}\left|g(y)-g(\mathfrak{m}_{i}(T))\right|\\
			&\quad+2\|g\|_{\infty}\mathbb{P}\left[\bm{x}^{s_\epsilon,x}_{\epsilon}(\theta_{\epsilon}(T-s_\epsilon))\notin\mathcal{E}^{r}_{i}(T)\right].
		\end{aligned}
	\end{equation}
	Letting first $\epsilon\to0$ and then $r\to0$, we obtain the assertion by continuity of $g$.
\end{proof}

The following theorem gives the analogous model reduction result under the assumptions
of Section~\ref{sec: Multiple}.
\begin{thm}
	\label{t: main_reduction2}Suppose that $U:\mathbb{R}\times\mathbb{R}\to\mathbb{R}$
	and $\mathfrak{A}>0$ satisfy the assumptions of Section~\ref{sec: Multiple}.
	Fix $r>0$, $n\in\mathbb{N}$, $k\in\llbracket n,\infty\rrbracket$, $s\in[T_{n-1},T_n)$, $s_\epsilon \to s$, and $x\in(\sigma_{n-1}(s),\sigma_{n}(s))$.
	For each $i\in\llbracket n,k\rrbracket$, fix $N_i\in\mathbb{N}$,
	observation times $t^i_j\in(s\vee T_{i-1},T_i)$, and sequences $t^{i,\epsilon}_{j}\to t^{i}_{j}$ as $\epsilon\to0$, $j\in\llbracket1,N_i\rrbracket$. Then, 
	\[
	\lim_{\epsilon\to0}\mathbb{P}\left[\bigcap^{k}_{i=n}\bigcap^{N_{i}}_{j=1}\left\{ \bm{x}^{s_\epsilon,x}_{\epsilon}(\theta_{\epsilon}(t^{i,\epsilon}_{j}-s_\epsilon))\in\mathcal{E}^{r}_{i}(t^{i}_{j})\right\} \right]=1.
	\]
\end{thm}

\begin{proof}[Proof of Theorem~\ref{t: PDE2}]
	Apply Theorem~\ref{t: main_reduction2} and the same argument as in the proof of Theorem~\ref{t: PDE1}.
\end{proof}

\subsubsection{Transition times}\label{sec_trans}

We next investigate the transition times between metastable wells.
The following results complement the model reduction theorems by distinguishing between regimes in which the process remains trapped in a well and those in which it rapidly exits.
We first consider the double-well setting and then present the corresponding result for the multiple-well setting.

By the Markov property, for every $s\ge0$ and $x\in\mathbb{R}$,
conditional on $\bm{x}^{x}_{\epsilon}(\theta_{\epsilon}s)=y$, the
shifted process $\{\bm{x}^{x}_{\epsilon}(t+\theta_{\epsilon}s)\}_{t\ge0}$
has the same law as $\{\bm{x}^{s,y}_{\epsilon}(t)\}_{t\ge0}$.

For $i\in S$, define the set of indices of neighboring valleys by 
\[
\mathcal{N}(i):=\begin{cases}
	\{2\} & S=\{1,2\}\ \text{and}\ i=1,\\
	\{1\} & S=\{1,2\}\ \text{and}\ i=2,\\
	\{i-1,i+1\} & S=\mathbb{Z}.
\end{cases}
\]
In the double-well setting, for each $s\in\mathbb{R}$, we set
\[
\sigma_{0}(s)=-\infty,\quad\sigma_{1}(s)=\sigma(s),\quad\sigma_{2}(s)=\infty.
\]

Fix $i\in S$, $s\in\mathbb{R}$, $x\in(\sigma_{i-1}(s),\sigma_i(s))$, and $r>0$.
Take $r$ sufficiently small that the valleys below lie strictly inside their respective wells on the time interval considered, and hence are disjoint (see Theorems~\ref{t: transition1}--\ref{t: transition3}).
Set 
\[
\mathfrak{j}^{s,x,r}_{0}:=i
\]
and 
\[
{\bf T}^{s,x,r}_{0}=0.
\]
For $k\ge1$, if ${\bf T}^{s,x,r}_{k-1}=\infty$, set ${\bf T}^{s,x,r}_{k}=\infty$.
Otherwise, define 
\[
{\bf T}^{s,x,r}_{k}:=\inf\left\{ t>{\bf T}^{s,x,r}_{k-1}:\bm{x}^{s,x}_{\epsilon}(t)\in\bigcup_{j\in\mathcal{N}(\mathfrak{j}_{k-1}^{s,x,r})}\mathcal{E}^{r}_{j}\left(s+\frac{t}{\theta_{\epsilon}}\right)\right\} .
\]
On the event $\{{\bf T}^{s,x,r}_{k}<\infty\}$, let $\mathfrak{j}^{s,x,r}_{k}$
be the smallest index $j\in\mathcal{N}(\mathfrak{j}^{s,x,r}_{k-1})$ such
that 
\[
\bm{x}^{s,x}_{\epsilon}\left({\bf T}^{s,x,r}_{k}\right)\in\mathcal{E}^{r}_{j}\left(s+{\bf T}^{s,x,r}_{k}/\theta_{\epsilon}\right).
\]
When the relevant valleys are disjoint, such an index $j$ is unique.
On $\{{\bf T}_k^{s,x,r}=\infty\}$, set $\mathfrak{j}^{s,x,r}_{k}=\mathfrak{j}^{s,x,r}_{k-1}$. The dependence of these quantities on $\epsilon$ is omitted in the notation.

In Theorems~\ref{t: transition1} and~\ref{t: transition3}, we study the transition times of the diffusion started at time $s=0$.
For simplicity, we write
\[
\mathfrak{j}^{x,r}_{k}:=\mathfrak{j}^{0,x,r}_{k}
\quad\text{and}\quad
{\bf T}^{x,r}_{k}:={\bf T}^{0,x,r}_{k}.
\]
Thus, ${\bf T}^{x,r}_{k}$ is the $k$-th transition time.
When this time is finite, $\mathfrak{j}^{x,r}_{k}$ is the index of the well reached.

\smallskip{}
\noindent\textbf{Double-well setting}
\smallskip{}

Suppose that $U:\mathbb{R}\times\mathbb{R}\to\mathbb{R}$ satisfies
the assumptions of Section~\ref{sec: Double}, and suppose that $x<\sigma(0)$.
By Theorem~\ref{t: main_reduction1} with $s=0$,
if 
\[
\mathfrak{A}\in(D^{\min}_{1},D^{\min}_{2})\quad\text{and}\quad t\in(0,T_{1}(\mathfrak{A})),
\]
or if 
\[
\mathfrak{A}>D^{{\rm eq},(2)}=D_{1}(t^{(2)})\quad\text{and}\quad t\in(0,t^{(1)}),
\]
then the process $\bm{x}^{x}_{\epsilon}$ is asymptotically
found in the left well at the time $\theta_{\epsilon}t$. However,
these two cases are qualitatively different.
In the former regime, the probability of leaving before $\theta_\epsilon(T_1(\mathfrak{A})-\delta)$ tends to zero for every $\delta\in(0,T_1(\mathfrak{A}))$.
In the latter, the number of transitions diverges on intervals immediately before $t^{(1)}$, although the diffusion is observed in the left well at $\theta_\epsilon t$, $t\in(0,t^{(1)})$.

We now formulate these facts in terms of transition times.
Recall that, for $i\in\{1,2\}$ and $D_i^{\min}<\mathfrak{A}<D^{{\rm eq},(1)}$,
$T_i(\mathfrak{A})$ is the unique time in $(0,1)$ at which $D_i$ crosses the level $\mathfrak{A}$ from above
(see Figure~\ref{fig:A}).
In the regimes specified below, for each $k\in\mathbb{N}$, the rescaled transition time ${\bf T}^{x,r}_{k}/\theta_{\epsilon}$ converges in probability to a deterministic value in $[0,\infty]$ as $\epsilon\to0$.

\begin{thm}
	\label{t: transition1} Suppose that $U:\mathbb{R}\times\mathbb{R}\to\mathbb{R}$ satisfies the assumptions of Section~\ref{sec: Double}.
	Fix $r>0$
	sufficiently small that there exists $p>0$ such that for every
	$t\in\mathbb{R}$, 
	\[
	\mathcal{E}^{r}_{1}(t)\subset(-\infty,\sigma(t)-p)\quad\text{and}\quad\mathcal{E}^{r}_{2}(t)\subset(\sigma(t)+p,\infty).
	\]
	\begin{enumerate}
		\item $\mathfrak{A}\in(0,D^{\min}_{1})$: No transitions occur in the limit. 
		\begin{itemize}
			\item For every $x\ne\sigma(0)$, 
			\[
			{\bf T}^{x,r}_{1}/\theta_{\epsilon} \xrightarrow{\mathbb{P}} \infty.
			\]
		\end{itemize}
		\item $\mathfrak{A}\in(D^{\min}_{1},D^{\min}_{2})$: A one-way transition
		from the left well to the right well occurs when the process starts
		to the left of $\sigma(0)$. 
		\begin{itemize}
			\item If $x<\sigma(0)$,
			\[
			{\bf T}^{x,r}_{1}/\theta_{\epsilon} \xrightarrow{\mathbb{P}} T_{1}(\mathfrak{A}),
			\]
			and 
			\[
			{\bf T}^{x,r}_{2}/\theta_{\epsilon} \xrightarrow{\mathbb{P}} \infty.
			\]
			\item If $x>\sigma(0)$,
			\[
			{\bf T}^{x,r}_{1}/\theta_{\epsilon} \xrightarrow{\mathbb{P}} \infty.
			\]
		\end{itemize}
		\item $\mathfrak{A}\in(D^{\min}_{2},D_{2}(0))$: Transitions between the
		two wells occur at times $T_{1}(\mathfrak{A})$ and $T_{2}(\mathfrak{A})$
		in each period. 
		\begin{itemize}
			\item If $x<\sigma(0)$,
			\[
			\begin{aligned} & {\bf T}^{x,r}_{k}/\theta_{\epsilon} \xrightarrow{\mathbb{P}} T_{1}(\mathfrak{A})+\frac{k-1}{2} \quad\text{if}\ k\ge1\ \text{is odd},\\
				& {\bf T}^{x,r}_{k}/\theta_{\epsilon} \xrightarrow{\mathbb{P}} T_{2}(\mathfrak{A})+\frac{k-2}{2} \quad\text{if}\ k\ge2\ \text{is even}.
			\end{aligned}
			\]
			\item If $x>\sigma(0)$,
			\[
			\begin{aligned} & {\bf T}^{x,r}_{k}/\theta_{\epsilon} \xrightarrow{\mathbb{P}} T_{2}(\mathfrak{A})+\frac{k-1}{2} \quad\text{if}\ k\ge1\ \text{is odd},\\
				& {\bf T}^{x,r}_{k}/\theta_{\epsilon} \xrightarrow{\mathbb{P}} T_{1}(\mathfrak{A})+\frac{k}{2} \quad\text{if}\ k\ge2\ \text{is even}.
			\end{aligned}
			\]
		\end{itemize}
		\item $\mathfrak{A}\in(D_{2}(0),D^{{\rm eq},(1)})$: Periodic transitions
		occur, while a process starting in the right well first makes an instantaneous
		transition to the left well on the scale $\theta_{\epsilon}$. 
		\begin{itemize}
			\item If $x<\sigma(0)$,
			\[
			\begin{aligned} & {\bf T}^{x,r}_{k}/\theta_{\epsilon} \xrightarrow{\mathbb{P}} T_{1}(\mathfrak{A})+\frac{k-1}{2} \quad\text{if}\ k\ge1\ \text{is odd},\\
				& {\bf T}^{x,r}_{k}/\theta_{\epsilon} \xrightarrow{\mathbb{P}} T_{2}(\mathfrak{A})+\frac{k-2}{2} \quad\text{if}\ k\ge2\ \text{is even}.
			\end{aligned}
			\]
			\item If $x>\sigma(0)$,
			\[
			\begin{aligned} & {\bf T}^{x,r}_{1}/\theta_{\epsilon} \xrightarrow{\mathbb{P}} 0,\\
				& {\bf T}^{x,r}_{k}/\theta_{\epsilon} \xrightarrow{\mathbb{P}} T_{1}(\mathfrak{A})+\frac{k-2}{2}\quad\text{if}\ k\ge2\ \text{is even},\\
				& {\bf T}^{x,r}_{k}/\theta_{\epsilon} \xrightarrow{\mathbb{P}} T_{2}(\mathfrak{A})+\frac{k-3}{2} \quad\text{if}\ k\ge3\ \text{is odd}.
			\end{aligned}
			\]
		\end{itemize}
	\end{enumerate}
\end{thm}

\begin{rem}
	\begin{enumerate}
		\item The four barrier levels $D_1^{\min}$, $D_2^{\min}$, $D^{{\rm eq},(1)}$, and $D^{{\rm eq},(2)}$ determine the regimes in Theorem~\ref{t: main_reduction1}.
		In Theorem~\ref{t: transition1}, the initial barrier height $D_2(0)$ of the right well gives an additional threshold whenever $D_2(0)>D_2^{\min}$. If $D_2(0)=D_2^{\min}$, as in the symmetric case of Section~\ref{sec_sym}, the interval in part~(3) of that theorem is empty.
				
		\item The initial barrier height $D_1(0)$ of the left well exceeds $D^{{\rm eq},(1)}$ and thus lies above the range of $\mathfrak{A}$ covered by Theorem~\ref{t: transition1}.
		
		\item Suppose that $\mathfrak{A}=D_2(0)>D_2^{\min}$.
		If $x<\sigma(0)$, the conclusion of part~(4) for a process started in the left well still holds.
		If $x>\sigma(0)$, the right barrier height equals $\mathfrak{A}$ at time zero and exceeds it immediately thereafter.
		In this case, our method does not determine whether the process makes an initial transition to the left well shortly after it starts.
		See also Remark~\ref{rem: cri2}.
		
		\item Theorem~\ref{t: transition1} also applies to the symmetric
		potential of Section~\ref{sec_sym} when $\mathfrak{A}<D_{{\rm eq}}$
		and $\mathfrak{A}\ne D_{\min}$.
	\end{enumerate}
\end{rem}

In contrast, when $\mathfrak{A}>D^{{\rm eq},(1)}$, there exist time
intervals $I$ such that 
\[
\mathfrak{A}>\sup_{t\in I}\max\{D_{1}(t),D_{2}(t)\}.
\]
The next theorem shows that the number of transitions on such intervals diverges as $\epsilon\to0$. 
\begin{thm}
	\label{t: transition2} Suppose that $U:\mathbb{R}\times\mathbb{R}\to\mathbb{R}$
	satisfies the assumptions of Section~\ref{sec: Double}. Fix $r>0$
	sufficiently small that there exists $p>0$ such that for every
	$t\in\mathbb{R}$, 
	\[
	\mathcal{E}^{r}_{1}(t)\subset(-\infty,\sigma(t)-p)\quad\text{and}\quad\mathcal{E}^{r}_{2}(t)\subset(\sigma(t)+p,\infty).
	\]
	Let $\mathfrak{A}>D^{{\rm eq},(1)}$, and let $a<b$ be such that 
	\[
	\mathfrak{A}>\sup_{a\le t\le b}\max\{D_{1}(t),D_{2}(t)\}.
	\]
	Then, for all $s\in(a,b)$, $x\ne\sigma(s)$, and $k\in\mathbb{N}$,
	\[
	{\bf T}^{s,x,r}_{k}/\theta_{\epsilon} \xrightarrow{\mathbb{P}} 0.
	\]
\end{thm}

The same conclusion applies to the symmetric potential considered
in Section~\ref{sec_sym} for $\mathfrak{A}>D_{{\rm eq}}$. 
\begin{rem}
	By Theorem~\ref{t: main_reduction1}, when $\mathfrak{A}=D^{{\rm eq},(1)}$
	and the process starts in the left well, it remains near $\mathfrak{m}_{1}(t)$
	at each fixed $t\in(0,t^{(1)})$ and near $\mathfrak{m}_{2}(t)$ at each fixed $t\in(t^{(1)},t^{(2)})$.
	However, our method does not determine the asymptotic behavior of the number of transitions on $(t^{(1)}-\eta,t^{(1)}+\eta)$ for small $\eta>0$.
\end{rem}

\noindent\textbf{Multiple-well setting} \smallskip{}

In the multiple-well setting, the process moves only to the right in the limit, with its $k$-th transition asymptotically at $T_k$. 
\begin{thm}
	\label{t: transition3} Suppose that $U:\mathbb{R}\times\mathbb{R}\to\mathbb{R}$
	and $\mathfrak{A}>0$ satisfy the assumptions of Section~\ref{sec: Multiple}.
	Fix $k\in\mathbb{N}$ and $x\in(\sigma_{0}(0),\sigma_{1}(0))$. Choose
	$r>0$ sufficiently small that there exists $p>0$ such that for
	all $t\in[0,T_{k}+\varrho_{k}]$ and $n\in\llbracket0,k+1\rrbracket$, $\mathcal{E}^{r}_{n}(t)\subset(\sigma_{n-1}(t)+p,\sigma_{n}(t)-p)$.
	Then, 
	\[
	\lim_{\epsilon\to0}\mathbb{P}\left[\,\mathfrak{j}^{x,r}_{k}=k+1\right]=1 \quad \text{and} \qquad {\bf T}^{x,r}_{k}/\theta_{\epsilon} \xrightarrow{\mathbb{P}} T_{k}.
	\]
\end{thm}

\subsection*{Outline of the proofs}
In Section~\ref{sec: main}, we reduce the proofs of the main
metastability theorems to four auxiliary lemmas.
The key to proving these lemmas is to compare the time-inhomogeneous diffusions with suitable time-homogeneous ones.
In Section~\ref{sec: pre}, we construct the comparison diffusions and collect the necessary estimates for time-homogeneous processes.
Finally, in Section~\ref{sec: pf}, we use these estimates to
prove the four auxiliary lemmas.

\section{Proofs of the main theorems}

\label{sec: main}

We prove the metastability theorems using auxiliary lemmas proved in Section~\ref{sec: pf}.

For a time-dependent point $\alpha:\mathbb{R}\to\mathbb{R}$, define  the first time the process  \eqref{eq: SDE-main} hits the moving point $\alpha(\cdot)$ by
\begin{equation}
	{\bf H}_{\alpha(\cdot)}(\bm{x}^{s,x}_{\epsilon}):=\inf\left\{ t>0:\bm{x}^{s,x}_{\epsilon}(t)=\alpha(s+t/\theta_{\epsilon})\right\} .\label{e: hitting}
\end{equation}
Here, $\alpha$ may be constant.
For multiple continuous time-dependent points $\alpha_{1},\dots,\alpha_{n}:\mathbb{R}\to\mathbb{R}$,
define 
\[
{\bf H}_{\{\alpha_{1}(\cdot),\dots,\alpha_{n}(\cdot)\}}(\bm{x}^{s,x}_{\epsilon}):={\bf H}_{\alpha_{1}(\cdot)}(\bm{x}^{s,x}_{\epsilon})\wedge\cdots\wedge{\bf H}_{\alpha_{n}(\cdot)}(\bm{x}^{s,x}_{\epsilon}).
\]
In the double-well setting, if $x<\sigma(0)$, then ${\bf H}_{\mathfrak{m}_{2}(\cdot)-r}(\bm{x}^{x}_{\epsilon})={\bf T}^{x,r}_{1}$.

\subsection{Auxiliary lemmas}

The first lemma localizes the process between the relevant minima, provided it remains in the corresponding region. 
\begin{lem}
	\label{l_main1}Fix $s\in\mathbb{R}$, $t>s$, $r>0$, and a sequence $(t_{\epsilon})_{\epsilon>0}$
	satisfying $t_{\epsilon}\to t$ as $\epsilon\to0$. 
	\begin{itemize}
		\item Suppose that $U$ satisfies the assumptions of Section~\ref{sec: Double}. 
		\begin{enumerate}
			\item Fix a compact set $\mathcal{K}\subset(-\infty,\sigma(s))$, and let
			$p,\ell>0$ be such that 
			\[
			\mathcal{K}\subset(-\ell,\sigma(s)-p),
			\]
			and 
			\[
			-\ell<\mathfrak{m}_{1}(t)-r<\mathfrak{m}_{1}(t)+r<\sigma(t)-p.
			\]
			Then, there exists $\eta\in(0,t-s)$ such that 
			\[
			\lim_{\epsilon\to0}\sup_{|v|\le\eta}\sup_{x\in\mathcal{K}}\mathbb{P}\left[{\bf H}_{\{-\ell,\sigma(\cdot)-p\}}\left(\bm{x}^{s+v,x}_{\epsilon}\right)\ge\theta_{\epsilon}(t_{\epsilon}-s),\bm{x}^{s+v,x}_{\epsilon}(\theta_{\epsilon}(t_{\epsilon}-s))\notin\mathcal{E}^{r}_{1}(t)\right]=0.
			\]
			\item Fix a compact set $\mathcal{K}\subset(\sigma(s),\infty)$, and let
			$p,\ell>0$ be such that 
			\[
			\mathcal{K}\subset(\sigma(s)+p,\ell)
			\]
			and 
			\[
			\sigma(t)+p<\mathfrak{m}_{2}(t)-r<\mathfrak{m}_{2}(t)+r<\ell.
			\]
			Then, there exists $\eta\in(0,t-s)$ such that 
			\[
			\lim_{\epsilon\to0}\sup_{|v|\le\eta}\sup_{x\in\mathcal{K}}\mathbb{P}\left[{\bf H}_{\{\sigma(\cdot)+p,\ell\}}\left(\bm{x}^{s+v,x}_{\epsilon}\right)\ge\theta_{\epsilon}(t_{\epsilon}-s),\bm{x}^{s+v,x}_{\epsilon}(\theta_{\epsilon}(t_{\epsilon}-s))\notin\mathcal{E}^{r}_{2}(t)\right]=0.
			\]
			\item Fix a compact set $\mathcal{K}\subset\mathbb{R}$, and let $\ell>0$
			be such that 
			\[
			\mathcal{K}\subset(-\ell,\ell)
			\]
			and 
			\[
			-\ell<\mathfrak{m}_{1}(t)-r<\mathfrak{m}_{2}(t)+r<\ell.
			\]
			Then, there exists $\eta\in(0,t-s)$ such that 
			\[
			\lim_{\epsilon\to0}\sup_{|v|\le\eta}\sup_{x\in\mathcal{K}}\mathbb{P}\left[{\bf H}_{\{-\ell,\ell\}}\left(\bm{x}^{s+v,x}_{\epsilon}\right)\ge\theta_{\epsilon}(t_{\epsilon}-s),\bm{x}^{s+v,x}_{\epsilon}(\theta_{\epsilon}(t_{\epsilon}-s))\notin[\mathfrak{m}_{1}(t)-r,\mathfrak{m}_{2}(t)+r]\right]=0.
			\]
		\end{enumerate}
		\item Suppose that $U$ satisfies the assumptions of Section~\ref{sec: Multiple}.
		Fix $n,k\in\mathbb{Z}$ such that $n\le k$, and a compact set $\mathcal{K}\subset(\sigma_{n-1}(s),\sigma_{k}(s))$.
		Let $p>0$ be such that 
		\[
		\mathcal{K}\subset(\sigma_{n-1}(s)+p,\sigma_{k}(s)-p)
		\]
		and 
		\[
		\sigma_{n-1}(t)+p<\mathfrak{m}_{n}(t)-r<\mathfrak{m}_{k}(t)+r<\sigma_{k}(t)-p.
		\]
		Then, there exists $\eta\in(0,t-s)$ such that 
		\[
		\begin{aligned}
		& \lim_{\epsilon\to0}\sup_{|v|\le\eta}\sup_{x\in\mathcal{K}}\mathbb{P}\Big[{\bf H}_{\{\sigma_{n-1}(\cdot)+p,\sigma_{k}(\cdot)-p\}}\left(\bm{x}^{s+v,x}_{\epsilon}\right)\ge\theta_{\epsilon}(t_{\epsilon}-s),\\
		& \qquad\qquad\qquad\qquad \bm{x}^{s+v,x}_{\epsilon}(\theta_{\epsilon}(t_{\epsilon}-s))\notin[\mathfrak{m}_{n}(t)-r,\mathfrak{m}_{k}(t)+r]\Big]=0.
		\end{aligned}
		\]
		In particular, when $k=n$, 
		\[
		\lim_{\epsilon\to0}\sup_{|v|\le\eta}\sup_{x\in\mathcal{K}}\mathbb{P}\left[{\bf H}_{\{\sigma_{n-1}(\cdot)+p,\sigma_{n}(\cdot)-p\}}\left(\bm{x}^{s+v,x}_{\epsilon}\right)\ge\theta_{\epsilon}(t_{\epsilon}-s),\bm{x}^{s+v,x}_{\epsilon}(\theta_{\epsilon}(t_{\epsilon}-s))\notin\mathcal{E}^{r}_{n}(t)\right]=0.
		\]
	\end{itemize}
\end{lem}

The next lemma confines the process with high probability when the boundary barriers remain above $\mathfrak{A}$. 
\begin{lem}
	\label{l_main2}Fix $s\in\mathbb{R}$, $t>s$, and a sequence $(t_{\epsilon})_{\epsilon>0}$
	satisfying $t_{\epsilon}\to t$ as $\epsilon\to0$. 
	\begin{itemize}
		\item Suppose that $U$ satisfies the assumptions of Section~\ref{sec: Double}. 
		\begin{enumerate}
			\item Fix a compact set $\mathcal{K}\subset(-\infty,\sigma(s))$. If there
			exists $\gamma>0$ such that 
			\[
			\inf_{s-\gamma\le v\le t+\gamma}D_{1}(v)>\mathfrak{A},
			\]
			then there exist $p,\ell>0$ and $\eta\in(0,((t-s)\wedge\gamma)/2)$ such
			that
			\[
			\mathcal{K}\subset(-\ell,\sigma(s)-p)
			\]
			and
			\[
			\lim_{\epsilon\to0}\sup_{|v|\le\eta}\sup_{x\in\mathcal{K}}\mathbb{P}\left[{\bf H}_{\{-\ell,\sigma(\cdot)-p\}}(\bm{x}^{s+v,x}_{\epsilon})\le\theta_{\epsilon}(t_{\epsilon}-s)\right]=0.
			\]
			\item Fix a compact set $\mathcal{K}\subset(\sigma(s),\infty)$. If there
			exists $\gamma>0$ such that 
			\[
			\inf_{s-\gamma\le v\le t+\gamma}D_{2}(v)>\mathfrak{A},
			\]
			then there exist $p,\ell>0$ and $\eta\in(0,((t-s)\wedge\gamma)/2)$ such
			that
			\[
			\mathcal{K}\subset(\sigma(s)+p,\ell)
			\]
			and
			\[
			\lim_{\epsilon\to0}\sup_{|v|\le\eta}\sup_{x\in\mathcal{K}}\mathbb{P}\left[{\bf H}_{\{\sigma(\cdot)+p,\ell\}}(\bm{x}^{s+v,x}_{\epsilon})\le\theta_{\epsilon}(t_{\epsilon}-s)\right]=0.
			\]
			\item Fix a compact set $\mathcal{K}\subset\mathbb{R}$. Then, there exist
			$\ell>0$ and $\eta\in(0,(t-s)/2)$ such that 
			\[
			\mathcal{K}\subset(-\ell,\ell)
			\]
			and
			\[
			\lim_{\epsilon\to0}\sup_{|v|\le\eta}\sup_{x\in\mathcal{K}}\mathbb{P}\left[{\bf H}_{\{-\ell,\ell\}}(\bm{x}^{s+v,x}_{\epsilon})\le\theta_{\epsilon}(t_{\epsilon}-s)\right]=0.
			\]
		\end{enumerate}
		\item Suppose that $U$ satisfies the assumptions of Section~\ref{sec: Multiple}.
		Fix $n,k\in\mathbb{Z}$ such that $n\le k$, and a compact set $\mathcal{K}\subset(\sigma_{n-1}(s),\sigma_{k}(s))$.
		If there exists $\gamma>0$ such that 
		\[
		\inf_{s-\gamma\le v\le t+\gamma}D^{\leftarrow}_{n}(v)>\mathfrak{A}\quad\text{and}\quad\inf_{s-\gamma\le v\le t+\gamma}D^{\to}_{k}(v)>\mathfrak{A},
		\]
		then there exist $p>0$ and $\eta\in(0,((t-s)\wedge\gamma)/2)$ such that
		\[
		\mathcal{K}\subset(\sigma_{n-1}(s)+p,\sigma_k(s)-p)
		\]
		and
		\[
		\lim_{\epsilon\to0}\sup_{|v|\le\eta}\sup_{x\in\mathcal{K}}\mathbb{P}\left[{\bf H}_{\{\sigma_{n-1}(\cdot)+p,\sigma_{k}(\cdot)-p\}}(\bm{x}^{s+v,x}_{\epsilon})\le\theta_{\epsilon}(t_{\epsilon}-s)\right]=0.
		\]
		In particular, when $k=n$,
		\[
		\mathcal{K}\subset(\sigma_{n-1}(s)+p,\sigma_n(s)-p)
		\]
		and
		\[
		\lim_{\epsilon\to0}\sup_{|v|\le\eta}\sup_{x\in\mathcal{K}}\mathbb{P}\left[{\bf H}_{\{\sigma_{n-1}(\cdot)+p,\sigma_{n}(\cdot)-p\}}(\bm{x}^{s+v,x}_{\epsilon})\le\theta_{\epsilon}(t_{\epsilon}-s)\right]=0.
		\]
	\end{itemize}
\end{lem}

When $\mathfrak{A}$ exceeds the shallower barrier height, the next lemma gives concentration near the minimum of the deeper well. 
\begin{lem}
	\label{l_main3} Fix $s\in\mathbb{R}$, $t>s$, $r>0$. Let $(s_{\epsilon})_{\epsilon>0}$ and $(t_{\epsilon})_{\epsilon>0}$ be sequences satisfying $s_{\epsilon}\to s$ and $t_{\epsilon}\to t$ as $\epsilon\to0$. 
	\begin{itemize}
		\item Suppose that $U$ satisfies the assumptions of Section~\ref{sec: Double}.
		Fix a compact set $\mathcal{K}\subset\mathbb{R}$. 
		\begin{enumerate}
			\item If 
			\[
			U\left(t,\mathfrak{m}_{1}(t)\right)>U\left(t,\mathfrak{m}_{2}(t)\right)\quad\text{and}\quad D_{1}(t)<\mathfrak{A},
			\]
			then
			\[
			\lim_{\epsilon\to0}\inf_{x\in\mathcal{K}}\mathbb{P}\left[\bm{x}^{s_{\epsilon},x}_{\epsilon}(\theta_{\epsilon}(t_{\epsilon}-s_{\epsilon}))\in\mathcal{E}^{r}_{2}(t)\right]=1.
			\]
			\item If 
			\[
			U\left(t,\mathfrak{m}_{1}(t)\right)<U\left(t,\mathfrak{m}_{2}(t)\right)\quad\text{and}\quad D_{2}(t)<\mathfrak{A},
			\]
			then
			\[
			\lim_{\epsilon\to0}\inf_{x\in\mathcal{K}}\mathbb{P}\left[\bm{x}^{s_{\epsilon},x}_{\epsilon}(\theta_{\epsilon}(t_{\epsilon}-s_{\epsilon}))\in\mathcal{E}^{r}_{1}(t)\right]=1.
			\]
		\end{enumerate}
		\item Suppose that $U$ satisfies the assumptions of Section~\ref{sec: Multiple}.
		Fix $n\in\mathbb{Z}$ and a compact set $\mathcal{K}\subset(\sigma_{n-1}(s),\sigma_{n+1}(s))$.
		Suppose that there exists $\gamma>0$ such that 
		\[
		\inf_{s-\gamma\le v\le t+\gamma}D^{\leftarrow}_{n}(v)>\mathfrak{A}\quad\text{and}\quad\inf_{s-\gamma\le v\le t+\gamma}D^{\to}_{n+1}(v)>\mathfrak{A}.
		\]
		
		\begin{enumerate}
			\item If 
			\[
			U\left(t,\mathfrak{m}_{n}(t)\right)>U\left(t,\mathfrak{m}_{n+1}(t)\right)\quad\text{and}\quad D^{\to}_{n}(t)<\mathfrak{A},
			\]
			then 
			\[
			\lim_{\epsilon\to0}\inf_{x\in\mathcal{K}}\mathbb{P}\left[\bm{x}^{s_{\epsilon},x}_{\epsilon}(\theta_{\epsilon}(t_{\epsilon}-s_{\epsilon}))\in\mathcal{E}^{r}_{n+1}(t)\right]=1.
			\]
			\item If 
			\[
			U\left(t,\mathfrak{m}_{n}(t)\right)<U\left(t,\mathfrak{m}_{n+1}(t)\right)\quad\text{and}\quad D^{\leftarrow}_{n+1}(t)<\mathfrak{A},
			\]
			then 
			\[
			\lim_{\epsilon\to0}\inf_{x\in\mathcal{K}}\mathbb{P}\left[\bm{x}^{s_{\epsilon},x}_{\epsilon}(\theta_{\epsilon}(t_{\epsilon}-s_{\epsilon}))\in\mathcal{E}^{r}_{n}(t)\right]=1.
			\]
		\end{enumerate}
	\end{itemize}
\end{lem}

The final lemma gives instantaneous transitions when $\mathfrak{A}$ exceeds the barrier height of the initial well. We need it only in the double-well setting. 
\begin{lem}
	\label{l_main4} Suppose that $U$ satisfies the assumptions of Section~\ref{sec: Double}.
	Fix $s\in\mathbb{R}$ and $r>0$. 
	\begin{enumerate}
		\item Fix a compact set $\mathcal{K}\subset(-\infty,\sigma(s))$, and suppose that $\sigma(s)<\mathfrak{m}_2(s)-r$. If $\mathfrak{A}>D_{1}(s)$, then for every $\delta>0$,
		there exists $\eta\in(0,\delta)$ such that 
		\[
		\lim_{\epsilon\to0}\sup_{|v|\le\eta}\sup_{x\in\mathcal{K}}\mathbb{P}\left[{\bf H}_{\mathfrak{m}_{2}(\cdot)-r}(\bm{x}^{s+v,x}_{\epsilon})>\theta_{\epsilon}\delta\right]=0.
		\]
		\item Fix a compact set $\mathcal{K}\subset(\sigma(s),\infty)$, and suppose that $\mathfrak{m}_1(s)+r<\sigma(s)$. If $\mathfrak{A}>D_{2}(s)$, then for every $\delta>0$,
		there exists $\eta\in(0,\delta)$ such that 
		\[
		\lim_{\epsilon\to0}\sup_{|v|\le\eta}\sup_{x\in\mathcal{K}}\mathbb{P}\left[{\bf H}_{\mathfrak{m}_{1}(\cdot)+r}(\bm{x}^{s+v,x}_{\epsilon})>\theta_{\epsilon}\delta\right]=0.
		\]
	\end{enumerate}
\end{lem}

\subsection{Model reduction}

\begin{proof}[Proof of Theorem~\ref{t: main_reduction1}]
	It suffices to prove the assertions for a single observation time $t>s$ and sufficiently small $r>0$.
	Fix $s<t$ and sequences $s_\epsilon\to s$ and $t_\epsilon\to t$ as $\epsilon\to0$.
		
	\smallskip{}
	\noindent (1) $s<t<\tau_{\mathfrak{A}}(s)$
	\smallskip{}
	
	Let $x<\sigma(s)$ and $D_1(s)>\mathfrak{A}$.
	Since $t<\tau_{\mathfrak{A}}(s)$, Assumption~\ref{hyp1} and $\mathfrak{A}\ne D_{1}^{\min}$ imply $D_1>\mathfrak{A}$ on $[s,t]$.
	By continuity, there exists $\gamma>0$ such that $D_1(v)>\mathfrak{A}$ for $v\in[s-\gamma,t+\gamma]$. Then, by Lemma~\ref{l_main2}, with $v=s_\epsilon-s$ and $t_\epsilon+s-s_\epsilon$ in place of $t_\epsilon$, there exist $p,\ell>0$ such that
	\[
	\lim_{\epsilon\to0}\mathbb{P}\left[\mathbf{H}_{\{-\ell,\sigma(\cdot)-p\}}(\bm{x}_{\epsilon}^{s_\epsilon,x})\le\theta_\epsilon (t_\epsilon-s_\epsilon)\right]=0.
	\]
	Take $r>0$ sufficiently small that $\mathfrak{m}_{1}(t)+r<\sigma(t)$. By decreasing $p$ and increasing $\ell$ if necessary, we may assume that $-\ell<\mathfrak{m}_{1}(t)-r<\mathfrak{m}_{1}(t)+r<\sigma(t)-p$.
	Lemma~\ref{l_main1} then implies that
	\[
	\lim_{\epsilon\to0}\mathbb{P}\left[\mathbf{H}_{\{-\ell,\sigma(\cdot)-p\}}(\bm{x}_{\epsilon}^{s_\epsilon,x})\ge\theta_\epsilon (t_\epsilon-s_\epsilon),\bm{x}^{s_\epsilon,x}_{\epsilon}(\theta_{\epsilon}(t_\epsilon-s_\epsilon))\notin\mathcal{E}^{r}_{1}(t)\right]=0.
	\]
	Combining these two estimates gives
	\begin{equation}
		\lim_{\epsilon\to0}\mathbb{P}\left[\bm{x}^{s_\epsilon,x}_{\epsilon}(\theta_{\epsilon}(t_{\epsilon}-s_\epsilon))\in\mathcal{E}^{r}_{1}(t)\right]=1.\label{e_pf_tFDD-1}
	\end{equation}
	The case $x>\sigma(s)$ and $D_2(s)>\mathfrak{A}$ follows by interchanging the roles of the two wells.
	
	\smallskip{}
	\noindent (2) $\tau_{\mathfrak{A}}(s)<t$
	\smallskip{}
	
	Fix $x\in\mathbb R$.
	
	\smallskip{}
	\noindent (a) $D_1^{\min}<\mathfrak A<D_2^{\min}$
	\smallskip{}
	
	Since $t>\tau_{\mathfrak A}(s)$ and $D_2(v)>\mathfrak A$ for every
	$v\in\mathbb R$, there exists $a\in(s,t)$ such that
	$D_1(a)<\mathfrak A<D_2(a)$. Then, by Lemma~\ref{l_main3},
	for every $\rho>0$,
	\begin{equation}
		\lim_{\epsilon\to0}
		\mathbb P\left[
		\bm{x}^{s_\epsilon,x}_\epsilon
		\big(\theta_\epsilon(a-s_\epsilon)\big)
		\in\mathcal E_2^\rho(a)
		\right]=1.
		\label{e_pf_tFDD-2}
	\end{equation}
	Choose $\rho>0$ so that
	$\mathcal E_2^\rho(a)\subset(\sigma(a),\infty)$.
	By the Markov property at time $\theta_\epsilon(a-s_\epsilon)$
	and \eqref{e_pf_tFDD-2},
	\begin{equation}
		\begin{aligned}
			&\liminf_{\epsilon\to0}
			\mathbb P\left[
			\bm{x}^{s_\epsilon,x}_\epsilon
			\big(\theta_\epsilon(t_\epsilon-s_\epsilon)\big)
			\in\mathcal E_2^r(t)
			\right] \\
			&\qquad\ge
			\liminf_{\epsilon\to0}
			\inf_{y\in\mathcal E_2^\rho(a)}
			\mathbb P\left[
			\bm{x}^{a,y}_\epsilon
			\big(\theta_\epsilon(t_\epsilon-a)\big)
			\in\mathcal E_2^r(t)
			\right]=1,
		\end{aligned}
		\label{e_pf_tFDD-3}
	\end{equation}
	where the last equality follows from Lemmas~\ref{l_main1}
	and~\ref{l_main2}, as in part~(1), since $D_2>\mathfrak A$
	on a neighborhood of $[a,t]$.
	
	\smallskip{}
	\noindent (b)(i) $D_2^{\min}<\mathfrak A<D^{{\rm eq},(1)}$
	\smallskip{}
	
	Write $T_i=T_i(\mathfrak A)$. By periodicity, it suffices to
	consider $t\in(T_1,T_1+1)$ with $t\ne T_2$.
	
	First, let $t\in(T_1,T_2)$. We have $D_2(v)>\mathfrak A$ for
	every $v\in(T_1,T_2)$. If $s\le T_1$, choose $a\in(T_1,t)$
	sufficiently close to $T_1$ that $D_1(a)<\mathfrak A$.
	If $T_1<s<t$, the same inequality holds for some $a\in(s,t)$
	by the definition of $\tau_{\mathfrak A}(s)$, since
	$t>\tau_{\mathfrak A}(s)$ and $D_2>\mathfrak A$ on $(s,t)$.
	In both cases, $D_1(a)<\mathfrak A$ and $D_2>\mathfrak A$
	on $[a,t]$. Hence \eqref{e_pf_tFDD-2} and \eqref{e_pf_tFDD-3}
	give the assertion.
	
	Next, let $t\in(T_2,T_1+1)$. Since $D_1>\mathfrak A$ on
	$(T_2,T_1+1)$ and $D_2<\mathfrak A$ immediately after $T_2$,
	the same argument, with the two wells interchanged, gives
	\eqref{e_pf_tFDD-1}.
	
	\smallskip{}
	\noindent (b)(ii) $D^{{\rm eq},(1)}\le\mathfrak A<D^{{\rm eq},(2)}$
	\smallskip{}
	
	Write $T_2=T_2(\mathfrak A)$. Let
	$c\in[t^{(1)},t_2^{\max})$ be the unique time in this interval
	such that $D_2(c)=\mathfrak A$. As in~(b)(i), we consider one period.
	
	First, let $t\in(t^{(1)},c]$. Since
	$D_1(t)<D_2(t)\le\mathfrak A$, Lemma~\ref{l_main3} gives
	\[
	\lim_{\epsilon\to0}
	\mathbb P\left[
	\bm{x}^{s_\epsilon,x}_\epsilon
	\big(\theta_\epsilon(t_\epsilon-s_\epsilon)\big)
	\in\mathcal E_2^r(t)
	\right]=1.
	\]
	For $t\in(c,T_2)$, we have $D_2>\mathfrak A$ on $(c,T_2)$
	and $D_1<\mathfrak A$ immediately after $c$.
	Thus the argument of~(b)(i), with $T_1$ replaced by $c$,
	gives the same conclusion.
	
	Finally, let $t\in(T_2,t^{(1)}+1)$. Since
	$D_2(t)<\mathfrak A$ and $D_2(t)<D_1(t)$,
	Lemma~\ref{l_main3} gives \eqref{e_pf_tFDD-1}.
	
	\smallskip{}
	\noindent (b)(iii) Suppose that $\mathfrak A\ge D^{{\rm eq},(2)}$.
	For $t\in(t^{(1)},t^{(2)})$, Assumption~\ref{hyp1} gives
	$D_1(t)<\mathfrak A$ and $D_1(t)<D_2(t)$.
	Hence Lemma~\ref{l_main3} gives the assertion for the right well.
	For $t\in(t^{(2)},t^{(1)}+1)$, we have $D_2(t)<\mathfrak A$
	and $D_2(t)<D_1(t)$, so the same lemma gives
	\eqref{e_pf_tFDD-1}. By periodicity, this proves the assertion
	at every admissible observation time.
\end{proof}

\begin{proof}[Proof of Theorem~\ref{t: main_reduction2}]
	As in the proof of Theorem~\ref{t: main_reduction1}, it suffices
	to consider a single observation time $t>s$ and sufficiently small $r>0$.
	
	Fix $r>0$, $n\in\mathbb{N}$, $s\in[T_{n-1},T_n)$, $s_\epsilon\to s$, and $x\in(\sigma_{n-1}(s),\sigma_n(s))$. We may decrease $r$ when applying Lemma~\ref{l_main1}.
	For $t\in(s,T_n)$ and $t_\epsilon\to t$, Assumption~\ref{hyp2} and continuity imply that both $D_n^{\leftarrow}$ and $D_n^{\to}$ exceed $\mathfrak{A}$ on a neighborhood of $[s,t]$.
	As in part (1) of the preceding proof, Lemmas~\ref{l_main1} and \ref{l_main2} give
	\begin{equation}
		\lim_{\epsilon\to0}\mathbb{P}\left[\bm{x}^{s_\epsilon,x}_{\epsilon}(\theta_{\epsilon}(t_{\epsilon}-s_\epsilon))\in\mathcal{E}^{r}_{n}(t)\right]=1.\label{eq:pf_red2-1}
	\end{equation}
	
	Next, let $\varrho_{n}>0$ be given in Assumption~\ref{hyp2}. Choose $a\in(s\vee(T_n-\varrho_n),T_n)$ and a sufficiently small $\kappa>0$ such that
	\[
	\mathcal{E}^{\kappa}_{n}(a)\subset\left(\sigma_{n-1}(a),\sigma_{n}(a)\right).
	\]
	Since $s<a<T_n$, \eqref{eq:pf_red2-1}, applied at $a$ with radius $\kappa>0$, gives
	\begin{equation}
		\lim_{\epsilon\to0}\mathbb{P}\left[\bm{x}^{s_\epsilon,x}_{\epsilon}(\theta_{\epsilon}(a-s_\epsilon))\in\mathcal{E}^{\kappa}_{n}(a)\right]=1.\label{eq:pf_red2-2}
	\end{equation}
	For $t\in(T_n,T_n+\varrho_n)$ and $t_\epsilon\to t$, the Markov property and \eqref{eq:pf_red2-2} give
	\begin{equation}
		\liminf_{\epsilon\to0}\mathbb{P}\left[\bm{x}^{s_\epsilon,x}_{\epsilon}(\theta_{\epsilon}(t_{\epsilon}-s_\epsilon))\in\mathcal{E}^{r}_{n+1}(t)\right]
		\ge\liminf_{\epsilon\to0}\inf_{y\in\mathcal{E}^{\kappa}_{n}(a)}\mathbb{P}\left[\bm{x}^{a,y}_{\epsilon}(\theta_{\epsilon}(t_{\epsilon}-a))\in\mathcal{E}^{r}_{n+1}(t)\right].\label{eq:pf_red2-3}
	\end{equation}
	By Assumption~\ref{hyp2} and continuity, there exists $\gamma>0$ such that
	\[
	\inf_{a-\gamma\le v \le t+\gamma}D^{\leftarrow}_{n}(v)>\mathfrak{A}\quad\text{and}\quad\inf_{a-\gamma\le v \le t+\gamma}D^{\to}_{n+1}(v)>\mathfrak{A},
	\]
	and 
	\[
	D^{\to}_{n}(t)<\mathfrak{A}<D^{\leftarrow}_{n+1}(t).
	\]
	The latter inequality implies $U(t,\mathfrak{m}_n(t))>U(t,\mathfrak{m}_{n+1}(t))$, since the two barrier heights correspond to the same saddle $\sigma_n(t)$.
	Thus, Lemma~\ref{l_main3}, applied with starting time $a$, shows that the right-hand side of \eqref{eq:pf_red2-3} equals $1$ so that
	\begin{equation}
		\lim_{\epsilon\to0}\mathbb{P}\left[\bm{x}^{s_\epsilon,x}_{\epsilon}(\theta_{\epsilon}(t_{\epsilon}-s_\epsilon))\in\mathcal{E}^{r}_{n+1}(t)\right]=1.\label{eq:pf_red2-4}
	\end{equation}

	For $t\in[T_n+\varrho_n,T_{n+1})$, fix $b\in(T_n,T_n+\varrho_n)$ and a sufficiently small $\kappa>0$ so that $\mathcal{E}_{n+1}^\kappa(b)\subset(\sigma_{n}(b),\sigma_{n+1}(b))$.
	Both barrier heights $D_{n+1}^{\leftarrow}$ and $D_{n+1}^{\to}$ of the ($n+1$)-th well exceed $\mathfrak{A}$ on a neighborhood of $[b,t]$.
	Applying the Markov property at $\theta_\epsilon (b-s_\epsilon)$ and Lemmas~\ref{l_main1} and \ref{l_main2}, as in \eqref{e_pf_tFDD-3}, extends \eqref{eq:pf_red2-4} to this interval.
	
	Repeating these arguments at $T_{n+1}$, $T_{n+2}$, $\dots$ proves the one-time assertion on every time interval $(T_{k},T_{k+1})$ with $k\ge n$.
\end{proof}

\subsection{Transition times}
\begin{proof}[Proof of Theorem~\ref{t: transition1}]
	Fix $r,q>0$ such that, for every $t\in\mathbb{R}$, 
	\[
	\mathcal{E}^{r}_{1}(t)\subset(-\infty,\sigma(t)-q)\quad\text{and}\quad\mathcal{E}^{r}_{2}(t)\subset(\sigma(t)+q,\infty).
	\]
	
	\smallskip{}
	\noindent\textbf{(1)} $\mathfrak{A}\in(0,D^{\min}_{1})$
	\smallskip{}
	
	Fix $M>0$ and $x<\sigma(0)$. Since $D_1(s)>\mathfrak{A}$ for all $s$, Lemma~\ref{l_main2}-(1) gives $p,\ell>0$ with $x\in(-\ell,\sigma(0)-p)$ such that
	\[
	\lim_{\epsilon\to0}\mathbb{P}\left[{\bf H}_{\{-\ell,\sigma(\cdot)-p\}}(\bm{x}^{x}_{\epsilon})<\theta_{\epsilon}M\right]=0.
	\]
	Reaching the right valley requires first hitting $\sigma(\cdot)-p$, so $\mathbb{P}[{\bf T}_1^{x,r}/\theta_\epsilon<M]\to0$.
	The case $x>\sigma(0)$ is symmetric.
	
	\smallskip{}
	\noindent\textbf{(2)} $\mathfrak{A}\in(D^{\min}_{1},D^{\min}_{2})$
	\smallskip{}
	
	Fix $\delta,M>0$ and $x<\sigma(0)$. The argument of part (1), applied up to $T_1(\mathfrak{A})-\delta$, gives
	\begin{equation}
		\lim_{\epsilon\to0}\mathbb{P}\left[\frac{{\bf T}^{x,r}_{1}}{\theta_{\epsilon}}<T_{1}(\mathfrak{A})-\delta\right]=0.\label{eq: pf_trans1-1}
	\end{equation}
	For $a\in(0,\delta)$, Theorem~\ref{t: main_reduction1}-(2) yields
	\[
	\lim_{\epsilon\to0}\mathbb{P}\left[\bm{x}^{x}_{\epsilon}(\theta_{\epsilon}(T_1(\mathfrak{A})+a))\in\mathcal{E}_2^r(T_1(\mathfrak{A})+a)\right]=1.
	\]
	On this event, ${\bf T}_1^{x,r}/\theta_\epsilon\le T_1(\mathfrak{A})+a<T_1(\mathfrak{A})+\delta$.
	Together with \eqref{eq: pf_trans1-1}, this proves
	\begin{equation}
		\lim_{\epsilon\to0}\mathbb{P}\left[\left|\frac{{\bf T}^{x,r}_{1}}{\theta_{\epsilon}}-T_{1}(\mathfrak{A})\right|>\delta\right]=0.\label{eq: pf_trans1-2}
	\end{equation}
	
	We next consider the second transition time ${\bf T}^{x,r}_{2}$.
	Choose $\gamma\in(0,T_{1}(\mathfrak{A})\wedge\delta)$ sufficiently small that
	\[
	\mathcal{K}:=\left[\inf_{|v|\le\gamma}\mathfrak{m}_{2}(T_{1}(\mathfrak{A})+v)-r,\sup_{|v|\le\gamma}\mathfrak{m}_{2}(T_{1}(\mathfrak{A})+v)+r\right]\subset(\sigma(T_{1}(\mathfrak{A})),\infty).
	\]
	Since $D_2(s)>\mathfrak{A}$ for all $s\in\mathbb{R}$, Lemma~\ref{l_main2}-(2), with starting time $T_1(\mathfrak{A})$, gives $p,\ell>0$ and $\eta\in(0,M\wedge\gamma)$ such that
	\begin{equation}
		\lim_{\epsilon\to0}\sup_{|v|\le\eta}\sup_{y\in\mathcal{K}}\mathbb{P}\left[\frac{{\bf H}_{\{\sigma(\cdot)+p,\ell\}}\left(\bm{x}^{T_{1}(\mathfrak{A})+v,y}_{\epsilon}\right)}{\theta_{\epsilon}}\le M\right]=0.\label{eq: pf_trans1-3}
	\end{equation}
	
	After decreasing $p$ and $\eta$, and increasing $\ell$ if necessary, we may also assume that
	\[
	\mathcal{K} \subset \left(\sup_{|v|\le\eta}\sigma(T_1(\mathfrak{A})+v)+p,\ell\right).
	\]
	By \eqref{eq: pf_trans1-2}, with probability tending to one, $\mathbf{T}_1^{x,r}\in[\theta_\epsilon(T_1(\mathfrak{A})-\eta),\theta_\epsilon(T_1(\mathfrak{A})+\eta)]$ and $\bm{x}_\epsilon^{x}(\mathbf{T}_1^{x,r})\in\mathcal{K}$.
	Since returning to the left valley requires crossing $\sigma(\cdot)+p$, the strong Markov property and \eqref{eq: pf_trans1-3} give
	\begin{equation}		
		\limsup_{\epsilon\to0}\mathbb{P}\left[\frac{{\bf T}^{x,r}_{2}}{\theta_{\epsilon}}\le M\right]
		\quad\le\limsup_{\epsilon\to0}\sup_{|v|\le\eta}\sup_{y\in\mathcal{K}}\mathbb{P}\left[\frac{{\bf H}_{\{\sigma(\cdot)+p,\ell\}}(\bm{x}^{T_1(\mathfrak{A})+v,y}_\epsilon)}{\theta_\epsilon}\le M\right]=0.
		\label{eq: pf_trans1-4}
	\end{equation}
	
	For $x>\sigma(0)$, apply the argument of part (1) in the right well.
	
	\smallskip{}
	\noindent\textbf{(3)} $\mathfrak{A}\in(D^{\min}_{2},D_{2}(0))$
	\smallskip{}
	
	Fix $\delta>0$ and $x<\sigma(0)$. The argument in (2) proves \eqref{eq: pf_trans1-2} in this regime as well.
	Fix $k\in\mathbb{N}$ and assume inductively that, for all $\alpha>0$,
	\begin{equation}
		\begin{cases}
			\lim_{\epsilon\to0}\mathbb{P}\left[\left|\frac{{\bf T}^{x,r}_{k}}{\theta_{\epsilon}}-\left(T_{1}(\mathfrak{A})+\frac{k-1}{2}\right)\right|>\alpha\right]=0 & \text{if\ }k\ \text{is odd},\\
			\lim_{\epsilon\to0}\mathbb{P}\left[\left|\frac{{\bf T}^{x,r}_{k}}{\theta_{\epsilon}}-\left(T_{2}(\mathfrak{A})+\frac{k-2}{2}\right)\right|>\alpha\right]=0 & \text{if\ }k\ \text{is even}.
		\end{cases}\label{eq: pf_trans1-5}
	\end{equation}
	We treat odd $k$; the even case follows by interchanging the two wells and using $T_1(\mathfrak{A})+1$ as the next threshold. We claim that 
	\begin{equation}
		\lim_{\epsilon\to0}\mathbb{P}\left[\left|\frac{{\bf T}^{x,r}_{k+1}}{\theta_{\epsilon}}-\left(T_{2}(\mathfrak{A})+\frac{k-1}{2}\right)\right|>\delta\right]=0.\label{eq: pf_trans1-6}
	\end{equation}
	Let $\beta\in(0,\delta)$ be small enough so that 
	\[
	T_{1}(\mathfrak{A})+\beta<T_{2}(\mathfrak{A})-\beta<T_{2}(\mathfrak{A})+\beta<T_{1}(\mathfrak{A})+1-\beta.
	\]
	Let $m\in\mathbb{N}$ be such that $k=2m-1$, and for $j\in\llbracket1,k+1\rrbracket$,
	let 
	\[
	t_{j}=\begin{cases}
		T_{1}(\mathfrak{A})+\frac{j-1}{2}+\beta & \text{if\ }j\ge1\ \text{is odd},\\
		T_{2}(\mathfrak{A})+\frac{j-2}{2}+\beta & \text{if\ }j\ge2\ \text{is even}.
	\end{cases}
	\]
	By Theorem~\ref{t: main_reduction1}-(2)(b)(i), 
	\[
	\lim_{\epsilon\to0}\mathbb{P}\left[\bigcap^{m}_{i=1}\left\{ \bm{x}^{x}_{\epsilon}(\theta_{\epsilon}t_{2i-1})\in\mathcal{E}^{r}_{2}(t_{2i-1})\right\} \cap\bigcap^{m}_{j=1}\left\{ \bm{x}^{x}_{\epsilon}(\theta_{\epsilon}t_{2j})\in\mathcal{E}^{r}_{1}(t_{2j})\right\} \right]=1.
	\]
	On this event, at least $2m=k+1$ transitions have occurred by $\theta_\epsilon t_{2m}$.
	Since $\beta<\delta$, this implies
	\begin{equation}
		\lim_{\epsilon\to0}\mathbb{P}\left[\frac{{\bf T}^{x,r}_{k+1}}{\theta_{\epsilon}}>T_{2}(\mathfrak{A})+\frac{k-1}{2}+\delta\right]=0.\label{eq: pf_trans1-7}
	\end{equation}
	
	For the lower bound, by monotonicity in $\delta$, it suffices to consider $0<\delta<T_2(\mathfrak{A})-T_1(\mathfrak{A})$.
	Choose $\gamma\in(0,\delta/2)$ sufficiently small that
	\[
	\gamma<T_{2}(\mathfrak{A})-T_{1}(\mathfrak{A})-\delta,
	\]
	\[
	\mathcal{K}:=\left[\inf_{|v|\le\gamma}\mathfrak{m}_{2}(T_1(\mathfrak{A})+v)-r,\sup_{|v|\le\gamma}\mathfrak{m}_{2}(T_1(\mathfrak{A})+v)+r\right]\subset\left(\sigma(T_{1}(\mathfrak{A})),\infty\right),
	\]
	and 
	\[
	\inf_{T_{1}(\mathfrak{A})-\gamma\le v\le T_{2}(\mathfrak{A})-\delta/2+\gamma}D_{2}(v)>\mathfrak{A}.
	\]
	By Lemma~\ref{l_main2}-(2), there exist $\eta\in(0,(T_{2}(\mathfrak{A})-T_{1}(\mathfrak{A})-\delta/2)\wedge\gamma)$
	and $p,\ell>0$ such that 
	\[
	\mathcal{K}\subset(\sigma(T_{1}(\mathfrak{A}))+p,\ell),
	\]
	and 
	\begin{equation}
		\lim_{\epsilon\to0}\sup_{|v|\le\eta}\sup_{y\in\mathcal{K}}\mathbb{P}\left[\frac{{\bf H}_{\{\sigma(\cdot)+p,\ell\}}\left(\bm{x}^{T_{1}(\mathfrak{A})+v,y}_{\epsilon}\right)}{\theta_{\epsilon}}\le T_{2}(\mathfrak{A})-T_{1}(\mathfrak{A})-\frac{\delta}{2}\right]=0.\label{eq: pf_trans1-8}
	\end{equation}
	Here, we may choose $\eta>0$ small enough so that 
	\[
	\mathcal{K}\subset\left(\sup_{|v|\le\eta}\sigma(T_{1}(\mathfrak{A})+v)+p,\ell\right).
	\]
	
	By \eqref{eq: pf_trans1-5}, with probability tending to one,
	\[
	\mathbf{T}_k^{x,r}\in[\theta_\epsilon(T_1(\mathfrak{A})+(k-1)/2-\eta),\theta_\epsilon(T_1(\mathfrak{A})+(k-1)/2+\eta)].
	\]
	The strong Markov property, $\eta<\delta/2$, and the same crossing argument as in \eqref{eq: pf_trans1-4} therefore give
	\begin{align*}
		&\limsup_{\epsilon\to0}\mathbb{P}\left[\frac{{\bf T}_{k+1}^{x,r}}{\theta_\epsilon}<T_2(\mathfrak{A})+\frac{k-1}{2}-\delta\right]\\
		&\quad\le\limsup_{\epsilon\to0}\sup_{|v|\le\eta}\sup_{y\in\mathcal{K}}\mathbb{P}\left[\frac{{\bf H}_{\{\sigma(\cdot)+p,\ell\}}(\bm{x}^{T_1(\mathfrak{A})+(k-1)/2+v,y}_\epsilon)}{\theta_\epsilon}\le T_2(\mathfrak{A})-T_1(\mathfrak{A})-\frac{\delta}{2}\right].
	\end{align*}
	Since $(k-1)/2\in\mathbb{Z}$, by time periodicity and \eqref{eq: pf_trans1-8}, the last limit is equal to
	\[
	\limsup_{\epsilon\to0}\sup_{|v|\le\eta}\sup_{y\in\mathcal{K}}\mathbb{P}\left[\frac{{\bf H}_{\{\sigma(\cdot)+p,\ell\}}(\bm{x}^{T_1(\mathfrak{A})+v,y}_\epsilon)}{\theta_\epsilon}\le T_2(\mathfrak{A})-T_1(\mathfrak{A})-\frac{\delta}{2}\right]=0.
	\]
	Together with \eqref{eq: pf_trans1-7}, this proves \eqref{eq: pf_trans1-6} and completes the induction for $x<\sigma(0)$.
	
	If $x>\sigma(0)$, the first transition is at $T_2(\mathfrak{A})$; repeat the same argument with the two wells interchanged and the next threshold $T_1(\mathfrak{A})+1$.
	
	\smallskip{}
	\noindent\textbf{(4)} $\mathfrak{A}\in(D_{2}(0),D^{{\rm eq},(1)})$
	\smallskip{}
	
	Fix $\delta>0$ and $x>\sigma(0)$. Choose $a\in(0,T_1(\mathfrak{A})\wedge\delta)$ small enough that $D_2(a)<\mathfrak{A}<D_1(a)$.
	By Lemma~\ref{l_main3}, $\bm{x}_\epsilon^{x}(\theta_\epsilon a)\in\mathcal{E}_1^r(a)$ with probability tending to one, and hence $\mathbb{P}[{\bf T}_1^{x,r}/\theta_\epsilon>\delta]\to0$.
	Apply the strong Markov argument of (2) at $\mathbf{T}_1^{x,r}$.
	Since the left barrier height exceeds $\mathfrak{A}$ up to $T_1(\mathfrak{A})-\alpha$ for each $0<\alpha<T_1(\mathfrak{A})$, another transition before that time has vanishing probability.
	The induction in (3) then applies with the indices shifted by one.
	
	For $x<\sigma(0)$, since there is no instantaneous jump, the argument of part (3) applies directly.
\end{proof}

\begin{proof}[Proof of Theorem~\ref{t: transition2}]
	Fix $r,p>0$ such that for every $t\in\mathbb{R}$, 
	\[
	\mathcal{E}^{r}_{1}(t)\subset(-\infty,\sigma(t)-p)\quad\text{and}\quad\mathcal{E}^{r}_{2}(t)\subset(\sigma(t)+p,\infty).
	\]
	Fix $a<b$ such that 
	\[
	\mathfrak{A}>\sup_{a\le t\le b}\max\{D_{1}(t),D_{2}(t)\},
	\]
	and fix $s\in(a,b)$ and $x\ne\sigma(s)$. By Lemma~\ref{l_main4}, for every $\alpha>0$, 
	\[
	\lim_{\epsilon\to0}\mathbb{P}\left[\frac{{\bf T}^{s,x,r}_{1}}{\theta_{\epsilon}}>\alpha\right]=0.
	\]
	Fix $k\in\mathbb{N}$ and assume inductively that, for any $\alpha>0$,
	\begin{equation}
		\lim_{\epsilon\to0}\mathbb{P}\left[\frac{{\bf T}^{s,x,r}_{k}}{\theta_{\epsilon}}>\alpha\right]=0.\label{eq: pf_trans2-1}
	\end{equation}
	Fix $\delta>0$.
	We treat $x<\sigma(s)$ and odd $k$; the other cases follow by interchanging the wells.
	Choose $\gamma>0$ sufficiently small that
	\[
	\mathcal{K}:=\left[\inf_{|v|\le\gamma}\mathfrak{m}_{2}(s+v)-r,\sup_{|v|\le\gamma}\mathfrak{m}_{2}(s+v)+r\right] \subset (\sigma(s),\infty).
	\]
	By Lemma~\ref{l_main4}-(2), there exists $\eta>0$ such that 
	\begin{equation}
		\lim_{\epsilon\to0}\sup_{|v|\le\eta}\sup_{y\in\mathcal{K}}\mathbb{P}\left[\frac{{\bf H}_{\mathfrak{m}_{1}(\cdot)+r}(\bm{x}^{s+v,y}_{\epsilon})}{\theta_{\epsilon}}>\frac{\delta}{2}\right]=0.\label{eq: pf_trans2-2}
	\end{equation}
	Decreasing $\eta$ if necessary, we may take $\eta<\gamma\wedge(b-s)\wedge(\delta/2)$.
	At the $k$-th transition, the process enters the right valley through $\mathfrak{m}_2(s+{\bf T}_k^{s,x,r}/\theta_\epsilon)-r$.
	If ${\bf T}_k^{s,x,r}/\theta_\epsilon\le\eta$, then $\mathfrak{m}_2(s+{\bf T}_k^{s,x,r}/\theta_\epsilon)-r\in\mathcal{K}$ and the remaining time before $\theta_\epsilon\delta$ is at least $\theta_\epsilon(\delta-\eta)\ge\theta_\epsilon\delta/2$.
	Then, the strong Markov property gives
	\begin{equation}
		\begin{aligned}
			\mathbb{P}\left[\frac{{\bf T}_{k+1}^{s,x,r}}{\theta_\epsilon}>\delta\right]
			&\le\mathbb{P}\left[\frac{{\bf T}_k^{s,x,r}}{\theta_\epsilon}>\eta\right]\\
			&\quad+\sup_{0\le v\le\eta}\sup_{y\in\mathcal{K}}\mathbb{P}\left[\frac{{\bf H}_{\mathfrak{m}_1(\cdot)+r}(\bm{x}^{s+v,y}_\epsilon)}{\theta_\epsilon}>\frac{\delta}{2}\right].
		\end{aligned}\label{eq: pf_trans2-3}
	\end{equation}
	Both terms tend to zero by \eqref{eq: pf_trans2-1} and \eqref{eq: pf_trans2-2}, completing the induction.
\end{proof}

\begin{proof}[Proof of Theorem~\ref{t: transition3}]
	Fix $k\in\mathbb{N}$, $x\in(\sigma_0(0),\sigma_1(0))$, and $r,q>0$ such that, for every $t\in[0,T_{k}+\varrho_{k}]$ and $n\in\llbracket0,k+1\rrbracket$, 
	\[
	\mathcal{E}^{r}_{n}(t)\subset(\sigma_{n-1}(t)+q,\sigma_{n}(t)-q).
	\]
	For brevity, write $\mathfrak{j}_i=\mathfrak{j}_i^{x,r}$.
	We prove by induction on $i\in\llbracket0,k\rrbracket$ that, for every $\alpha>0$,
	\begin{equation}
		\lim_{\epsilon\to0}\mathbb{P}\left[\mathfrak{j}_{i}=i+1,\,\left|\frac{{\bf T}^{x,r}_{i}}{\theta_{\epsilon}}-T_{i}\right|\le\alpha\right]=1.\label{eq:pf_trans3-induction}
	\end{equation}
	Since $\mathfrak{j}_{0}=1$, ${\bf T}^{x,r}_{0}=0$, and $T_{0}=0$, \eqref{eq:pf_trans3-induction} holds for $i=0$.
	
	Fix $m<k$ and suppose that \eqref{eq:pf_trans3-induction} holds for $i\in\llbracket0,m\rrbracket$.
	Fix $\delta>0$. We first prove
	\begin{equation}
		\lim_{\epsilon\to0}\mathbb{P}\left[\left|\frac{{\bf T}^{x,r}_{m+1}}{\theta_{\epsilon}}-T_{m+1}\right|>\delta\right]=0.\label{eq: pf_trans3-time}
	\end{equation}
	For the lower bound, it suffices to consider $0<\delta<T_{m+1}-T_m$.
	If $m\ge1$, choose $\gamma>0$ sufficiently small that
	\[
	\mathcal{K}:=\left[\inf_{|v|\le\gamma}\mathfrak{m}_{m+1}(T_{m}+v)-r,\sup_{|v|\le\gamma}\mathfrak{m}_{m+1}(T_{m}+v)+r\right]\subset(\sigma_{m}(T_{m}),\sigma_{m+1}(T_{m})).
	\]
	If $m=0$, instead set $\mathcal{K}=\{x\}$ and choose $\gamma>0$ sufficiently small that
	\[
	\mathcal{K}\subset\left(\sup_{|v|\le\gamma}\sigma_0(v),\inf_{|v|\le\gamma}\sigma_1(v)\right).
	\]
	By Assumption~\ref{hyp2},
	\[
	D_{m+1}^{\leftarrow}(v),D_{m+1}^{\rightarrow}(v) > \mathfrak{A} \quad \text{for} \ v\in[T_m-\varrho_m,T_{m+1}).
	\]
	Lemma~\ref{l_main2}, with starting time $T_m$, yields $p_1>0$ and
	\[
	0<\eta<\left(T_{m+1}-T_{m}-\frac{\delta}{2}\right)\wedge\gamma\wedge\frac{\delta}{2}
	\]
	such that
	\begin{equation}
		\lim_{\epsilon\to0}\sup_{|v|\le\eta}\sup_{y\in\mathcal{K}}\mathbb{P}\left[{\bf H}_{\{\sigma_{m}(\cdot)+p_{1},\sigma_{m+1}(\cdot)-p_{1}\}}(\bm{x}^{T_{m}+v,y}_{\epsilon})\le\theta_{\epsilon}\left(T_{m+1}-T_{m}-\frac{\delta}{2}\right)\right]=0.\label{eq: pf_trans3-1}
	\end{equation}
	We may decrease $p_1$ and $\eta$ so that $p_1\le q$ and
	\[
	\mathcal{K}\subset\left(\sup_{|v|\le\eta}\sigma_{m}(T_{m}+v)+p_{1},\inf_{|v|\le\eta}\sigma_{m+1}(T_{m}+v)-p_{1}\right).
	\]
	On the event in \eqref{eq:pf_trans3-induction} with $i=m$ and $\alpha=\eta$, $\bm{x}_\epsilon^x({\bf T}_m^{x,r})\in\mathcal{K}$.
	A neighboring valley can be reached only after exiting $(\sigma_m(\cdot)+p_1,\sigma_{m+1}(\cdot)-p_1)$.
	Since $\eta<\delta/2$, the strong Markov property and \eqref{eq: pf_trans3-1} give
	\begin{equation}
		\begin{aligned} & \limsup_{\epsilon\to0}\mathbb{P}\left[\frac{{\bf T}^{x,r}_{m+1}}{\theta_{\epsilon}}<T_{m+1}-\delta\right]\\
			& \ \le\limsup_{\epsilon\to0}\sup_{|v|\le\eta}\sup_{y\in\mathcal{K}}\mathbb{P}\left[\frac{{\bf H}_{\{\sigma_{m}(\cdot)+p_{1},\sigma_{m+1}(\cdot)-p_{1}\}}(\bm{x}^{T_{m}+v,y}_{\epsilon})}{\theta_{\epsilon}}<T_{m+1}-T_{m}-\frac{\delta}{2}\right]=0.
		\end{aligned}
		\label{eq: pf_trans3-lower}
	\end{equation}
	
	For the upper bound, choose $\beta\in(0,\delta)$ sufficiently small that
	\[
	\beta<\varrho_k \quad \text{and} \quad \beta<T_{j+1}-T_{j} \quad \text{for} \ j\in\llbracket1,m+1\rrbracket,
	\]
	and set $t_j=T_j+\beta$ for $j\in\llbracket1,m+1\rrbracket$.
	By Theorem~\ref{t: main_reduction2}, 
	\[
	\lim_{\epsilon\to0}\mathbb{P}\left[\bigcap^{m+1}_{j=1}\left\{ \bm{x}^{x}_{\epsilon}(\theta_{\epsilon}t_{j})\in\mathcal{E}^{r}_{j+1}(t_{j})\right\} \right]=1.
	\]
	On this event, at least $m+1$ transitions have occurred by $\theta_\epsilon t_{m+1}$. Since $\beta<\delta$,
	\begin{equation}
		\lim_{\epsilon\to0}\mathbb{P}\left[\frac{{\bf T}^{x,r}_{m+1}}{\theta_{\epsilon}}>T_{m+1}+\delta\right]=0.
		\label{eq: pf_trans3-upper}
	\end{equation}
	Together with \eqref{eq: pf_trans3-lower}, this proves \eqref{eq: pf_trans3-time}.
	
	It remains to prove that 
	\begin{equation}
		\lim_{\epsilon\to0}\mathbb{P}\left[\mathfrak{j}_{m+1}=m+2\right]=1.\label{eq: pf_trans3-right}
	\end{equation}
	Choose $\zeta>0$ sufficiently small that 
	\[
	\zeta<\frac{\varrho_{m+1}}{4},\qquad T_{m}<T_{m+1}-\zeta, \qquad T_{m+1}+\zeta<T_{m+2},
	\]
	and set 
	\[
	a:=T_{m+1}-\zeta,\qquad b:=T_{m+1}+\zeta.
	\]
	By Theorem~\ref{t: main_reduction2}, 
	\[
	\lim_{\epsilon\to0}\mathbb{P}\left[\bm{x}^{x}_{\epsilon}(\theta_{\epsilon}a)\in\mathcal{E}^{r}_{m+1}(a),\,\bm{x}^{x}_{\epsilon}(\theta_{\epsilon}b)\in\mathcal{E}^{r}_{m+2}(b)\right]=1.
	\]
	
	By Assumption~\ref{hyp2}, after decreasing $\zeta$ if necessary,
	\[
	\inf_{a-\zeta\le v\le b+\zeta}D^{\leftarrow}_{m+1}(v)>\mathfrak{A},\quad \text{and}\quad \inf_{a-\zeta\le v\le b+\zeta}D^{\to}_{m+2}(v)>\mathfrak{A}.
	\]
	Hence, Lemma~\ref{l_main2}, applied to the two-well region $(\sigma_{m}(\cdot),\sigma_{m+2}(\cdot))$,
	yields $p_{2}>0$ such that 
	\begin{equation}
		\lim_{\epsilon\to0}\sup_{y\in\mathcal{E}^{r}_{m+1}(a)}\mathbb{P}\left[{\bf H}_{\{\sigma_{m}(\cdot)+p_{2},\,\sigma_{m+2}(\cdot)-p_{2}\}}\left(\bm{x}^{a,y}_{\epsilon}\right)\le2\theta_{\epsilon}\zeta\right]=0.\label{eq: pf_trans3-2}
	\end{equation}
	We may take $p_{2}\le q$.
	By \eqref{eq: pf_trans3-lower} with $\delta=\zeta/2$ and the induction hypothesis, $\mathfrak{j}_m=m+1$ and ${\bf T}_m^{x,r}<\theta_\epsilon a<{\bf T}_{m+1}^{x,r}$ with probability tending to one.
	By the Markov property at $\theta_\epsilon a$ and \eqref{eq: pf_trans3-2}, the process stays in $(\sigma_m(\cdot)+p_2,\sigma_{m+2}(\cdot)-p_2)$ during $[\theta_\epsilon a,\theta_\epsilon b]$ with probability tending to one.
	On the intersection of these events, the $(m+1)$-st transition occurs between these times, since the process starts in $\mathcal{E}_{m+1}^r(a)$ and ends in $\mathcal{E}_{m+2}^r(b)$.
	It cannot reach the left neighboring valley without crossing $\sigma_m(\cdot)+p_2$.
	Hence $\mathfrak{j}_{m+1}=m+2$, proving \eqref{eq: pf_trans3-right}.
	
	Finally, \eqref{eq: pf_trans3-time} and \eqref{eq: pf_trans3-right} prove \eqref{eq:pf_trans3-induction} for $i=m+1$, completing the induction.
\end{proof}

\section{Preliminaries}

\label{sec: pre}

The main approach is based on the comparison method developed in \cite{HerIm}.
We adapt it in two steps.
\begin{itemize}
	\item On a sufficiently short time interval $I=[a,b]$, we construct time-homogeneous
	comparison processes satisfying 
	\[
	\bm{y}^{{\rm L},x}_{\epsilon}\le\bm{x}^{s,x}_{\epsilon}\le\bm{y}^{{\rm R},x}_{\epsilon}
	\]
	up to the exit time from the corresponding spatial interval. 
	\item Since $\bm{y}^{{\rm L},x}_{\epsilon}$ and $\bm{y}^{{\rm R},x}_{\epsilon}$
	are time-homogeneous, known results on exit-time estimates (cf. Proposition~\ref{p_FW}),
	ODE approximations (cf. Proposition~\ref{p_ODE}), and convergence
	of marginal distributions (cf. Proposition~\ref{p_fdd}) can be applied. 
\end{itemize}
Lemma~\ref{l_LR} constructs the comparison processes, and Section~\ref{subsec: time-homo} collects the relevant results for time-homogeneous processes.

\subsection{Time-inhomogeneous processes}

We adapt the results of \cite{HerIm} to our setting.
For $\mathcal{A}\subset\mathbb{R}$ and $I\subset\mathbb{R}$, we
say that a critical point $\mathfrak{c}(\cdot)$ \emph{stays} in $\mathcal{A}$
on $I$ if 
\[
\mathfrak{c}(s)\in\mathcal{A}\quad\text{for all}\ s\in I.
\]

\begin{defn}
	Let $I\subset\mathbb{R}$ be a bounded interval, let $\mathcal{K}\subset\mathbb{R}$
	be a nonempty compact set, and let $\delta_{1},\delta_{2}>0$. \smallskip{}
	\begin{itemize}
		\item We say that $\mathcal{K}$ satisfies $\mathfrak{FC}(I,\delta_{1})$
		if the following conditions hold: \smallskip{}
		
		\begin{enumerate}
			\item For each $t\in I$, the function $U(t,\cdot)$ has only finitely many
			critical points in $[\inf\mathcal{K},\sup\mathcal{K}]$. \smallskip{}
			\item If a critical point $\mathfrak{c}(\cdot)$ satisfies $\mathfrak{c}(s)\in[\inf\mathcal{K},\sup\mathcal{K}]$
			for some $s\in I$, then $\mathfrak{c}(\cdot)$ stays in $(\inf\mathcal{K}+\delta_{1},\sup\mathcal{K}-\delta_{1})$
			on $I$. \smallskip{}
		\end{enumerate}
		\item Condition $\mathfrak{C}(I,\mathcal{K},\delta_{1},\delta_{2})$ consists of the following four requirements: \smallskip{}
		
		\begin{enumerate}
			\item $\mathcal{K}$ satisfies $\mathfrak{FC}(I,\delta_{1})$. \smallskip{}
			\item $\sup_{s,t\in I}\sup_{x\in[\inf\mathcal{K},\sup\mathcal{K}]}|\partial_{x}U(s,x)-\partial_{x}U(t,x)|\le\delta_{2}$.
			\smallskip{}
			\item For all critical points $\mathfrak{c}(\cdot)$ staying in $[\inf\mathcal{K},\sup\mathcal{K}]$,
			$\sup_{s,t\in I}|\mathfrak{c}(s)-\mathfrak{c}(t)|\le\delta_{2}$.
			\smallskip{}
			\item For all critical points $\mathfrak{c}_{1}(\cdot)$ and $\mathfrak{c}_{2}(\cdot)$
			staying in $[\inf\mathcal{K},\sup\mathcal{K}]$ such that $\mathfrak{c}_{1}<\mathfrak{c}_{2}$,
			$\sup_{s\in I}\mathfrak{c}_{1}(s)<\inf_{s\in I}\mathfrak{c}_{2}(s)$.\smallskip{}
		\end{enumerate}
	\end{itemize}
\end{defn}

The next lemma gives comparison processes as in \cite[displays (13) and (23)]{HerIm}; a proof in our setting appears in Appendix~\ref{app_LR}.
\begin{lem}
	\label{l_LR}Fix $\delta>0$, a compact interval $I=[a,b]$, and a
	compact set $\mathcal{K}\subset\mathbb{R}$ satisfying $\mathfrak{C}(I,\mathcal{K},\delta,\delta/3)$.
	Set $p:=\inf\mathcal{K}$ and $q:=\sup\mathcal{K}$,
	and let $\mathfrak{c}_{1}(\cdot)<\cdots<\mathfrak{c}_{n}(\cdot)$ be
	the critical points of $U$ staying in $[p,q]$ on $I$. Suppose
	that $\mathfrak{c}_{1}(\cdot)$ and $\mathfrak{c}_{n}(\cdot)$ are
	local minima.
	Then, there exist smooth functions $U^{{\rm R}},U^{{\rm L}}:\mathbb{R}\to\mathbb{R}$
	satisfying the following properties. 
	\begin{enumerate}
		\item For $j\in\{{\rm R},{\rm L}\}$, the function $U^{j}$ has exactly
		$n$ critical points 
		\[
		\mathfrak{c}^{j}_{1}<\cdots<\mathfrak{c}^{j}_{n}
		\]
		such that for every $i\in\llbracket1,n\rrbracket$ and $s\in I$, 
		\begin{equation}
			\begin{aligned} & \mathfrak{c}^{j}_{i}\ \text{is nondegenerate},\\
				& \mathfrak{c}^{j}_{i}\in(\mathfrak{c}_{i}(s)-\delta/2,\mathfrak{c}_{i}(s)+\delta/2)\subset(\inf_{v\in I}\mathfrak{c}_{i}(v)-\delta,\sup_{v\in I}\mathfrak{c}_{i}(v)+\delta),\\
				& \mathfrak{c}^{j}_{i}\ \text{is a local minimum}\ \text{if}\ \mathfrak{c}_{i}(\cdot)\ \text{is a local minimum},\\
				& \mathfrak{c}^{j}_{i}\ \text{is a local maximum}\ \text{if}\ \mathfrak{c}_{i}(\cdot)\ \text{is a local maximum}.
			\end{aligned}
			\label{e_LR-cri}
		\end{equation}
		In particular, $\mathfrak{c}^{j}_{1},\dots,\mathfrak{c}^{j}_{n}\in[p,q]$. 
		\item For $j\in\{{\rm R},{\rm L}\}$, the function $U^j$ satisfies the growth condition (cf. \cite[display (2.1)]{LLS1}):
		\begin{equation}
			\label{eq: growth2}
			\begin{aligned}
				& \lim_{R\to\infty}\inf_{|x|\ge R}\frac{U^j(x)}{|x|}=\infty, \quad \lim_{|x|\to\infty}\frac{x}{|x|}(U^j)'(x)=\infty,\\
				& \lim_{|x|\to \infty} \left\{|(U^j)'(x)|-2(U^j)''(x)\right\}=\infty.
			\end{aligned}
		\end{equation}
		\item For every $y\in[p,q]$, 
		\[
		-\left(U^{{\rm L}}\right)'(y)\le\inf_{v\in I}\{-\partial_{x}U(v,y)\}\le\sup_{v\in I}\{-\partial_{x}U(v,y)\}\le-\left(U^{{\rm R}}\right)'(y).
		\]
		\item For every $j\in\{{\rm R},{\rm L}\}$, $y\in[p,q]$, $i\in\llbracket1,n\rrbracket$, and $s \in I$,
		\begin{equation}
			\left|\left[U^{j}(y)-U^{j}(\mathfrak{c}^{j}_{i})\right]-\left[U(s,y)-U(s,\mathfrak{c}_{i}(s))\right]\right|\le C\delta,\label{e_LR-depth}
		\end{equation}
		where 
		\[
		C=C(I,\mathcal{K}):=\sup_{z\in[p,q]}\sup_{v\in I}\left|\partial_{x}U(v,z)\right|+2(q-p).
		\]
	\end{enumerate}
	In particular, let $\bm{y}^{{\rm R},x}_{\epsilon}(\cdot)$ and $\bm{y}^{{\rm L},x}_{\epsilon}(\cdot)$,
	$x\in\mathbb{R}$, be the diffusion processes defined by 
	\begin{equation}
		\begin{aligned}{\rm d}\bm{y}^{{\rm R},x}_{\epsilon}(t) & =-\left(U^{{\rm R}}\right)'(\bm{y}^{{\rm R},x}_{\epsilon}(t))\,{\rm d}t+\sqrt{2\epsilon}{\rm d}B_{t},\\
			{\rm d}\bm{y}^{{\rm L},x}_{\epsilon}(t) & =-\left(U^{{\rm L}}\right)'(\bm{y}^{{\rm L},x}_{\epsilon}(t))\,{\rm d}t+\sqrt{2\epsilon}{\rm d}B_{t},\\
			\bm{y}^{{\rm R},x}_{\epsilon}(0) & =\bm{y}^{{\rm L},x}_{\epsilon}(0)=x.
		\end{aligned}
		\label{e_LR-y_def}
	\end{equation}
	Then, for every $x\in[p,q]$, $s\in I$, and $t\in[0,\theta_{\epsilon}(b-s)\wedge{\bf H}_{\{p,q\}}(\bm{x}^{s,x}_{\epsilon})]$,
	we have 
	\begin{equation}
		\bm{y}^{{\rm L},x}_{\epsilon}(t)\le\bm{x}^{s,x}_{\epsilon}(t)\le\bm{y}^{{\rm R},x}_{\epsilon}(t).\label{eq:LR-y}
	\end{equation}
\end{lem}

\begin{rem}
	For $t\in I$, the inequality
	\[
	\left(U^{{\rm R}}\right)'(x)\le \partial_{x}U(t,x)\le \left(U^{{\rm L}}\right)'(x)\ \text{for}\ x\in[p,q]
	\]
	implies
	\begin{equation}
		\begin{aligned} & \mathfrak{c}^{{\rm L}}_{i}\le\mathfrak{c}_{i}(t)\le\mathfrak{c}^{{\rm R}}_{i}\quad\text{if}\ \mathfrak{c}_{i}(t)\ \text{is a local minimum},\\
			& \mathfrak{c}^{{\rm R}}_{i}\le\mathfrak{c}_{i}(t)\le\mathfrak{c}^{{\rm L}}_{i}\quad\text{if}\ \mathfrak{c}_{i}(t)\ \text{is a local maximum}.
		\end{aligned}
		\label{eq:LR-minmax}
	\end{equation}
\end{rem}

\subsection{Time-homogeneous processes}

\label{subsec: time-homo}

We collect the time-homogeneous estimates used for the comparison processes of Lemma~\ref{l_LR}.

Let $Q:\mathbb{R}\to\mathbb{R}$ be a smooth Morse potential. Then,
\begin{equation}
	\text{any critical point of}\ Q\ \text{is either a local minimum or a local maximum.}\label{e_cri}
\end{equation}
Suppose that $Q$ satisfies the growth condition \eqref{eq: growth2}.
Let $\bm{y}^{x}_{\epsilon}(\cdot)$, $x\in\mathbb{R}$, be the diffusion
process defined by 
\[
\begin{cases}
	{\rm d}\bm{y}^{x}_{\epsilon}(t)=-Q'(\bm{y}^{x}_{\epsilon}(t))\,{\rm d}t+\sqrt{2\epsilon}{\rm d}B_{t},\\
	\bm{y}^{x}_{\epsilon}(0)=x.
\end{cases}
\]

The next result gives confinement on the time-scale $\theta_\epsilon$ when both boundary barriers exceed $\mathfrak{A}$. 
\begin{prop}
	\label{p_FW} Let $p<q$. Suppose that the leftmost and rightmost
	critical points of $Q$ in $[p,q]$, denoted by $\mathfrak{m}_{1}$
	and $\mathfrak{m}_{2}$, respectively, are both local minima. Suppose
	that 
	\[
	Q(p)-Q(\mathfrak{m}_{1})>\mathfrak{A}\quad\text{and}\quad Q(q)-Q(\mathfrak{m}_{2})>\mathfrak{A}.
	\]
	Then, for all $\rho_{1},\rho_{2},T>0$ such that $p+\rho_1\le q-\rho_2$, 
	\[
	\lim_{\epsilon\to0}\sup_{p+\rho_{1}\le x\le q-\rho_{2}}\mathbb{P}\left[{\bf H}_{\{p,q\}}(\bm{y}^{x}_{\epsilon})\le\theta_{\epsilon}T\right]=0.
	\]
\end{prop}

\begin{proof}
	Fix $\rho_1,\rho_2,T>0$ and choose $\delta>0$ so that both barrier heights $Q(p)-Q(\mathfrak{m}_1)$ and $Q(q)-Q(\mathfrak{m}_2)$ exceed $\mathfrak{A}+\delta$.
	Since $\theta_\epsilon T\prec e^{(\mathfrak{A}+\delta)/\epsilon}$, \cite[Proposition~4.2]{LLS1} gives
	\[
	\lim_{\epsilon\to0}\mathbb{P}\left[{\bf H}_p(\bm{y}^{p+\rho_1}_\epsilon)\le\theta_\epsilon T\right]=\lim_{\epsilon\to0}\mathbb{P}\left[{\bf H}_q(\bm{y}^{q-\rho_2}_\epsilon)\le\theta_\epsilon T\right]=0.
	\]
	By the comparison principle,
	\[
	\mathbb{P}[{\bf H}_{\{p,q\}}(\bm{y}^x_\epsilon)\le\theta_\epsilon T]\le\mathbb{P}\left[{\bf H}_p(\bm{y}^{p+\rho_1}_\epsilon)\le\theta_\epsilon T\right]+\mathbb{P}\left[{\bf H}_q(\bm{y}^{q-\rho_2}_\epsilon)\le\theta_\epsilon T\right]
	\]
	uniformly over $x\in[p+\rho_1,q-\rho_2]$. This proves the assertion.
\end{proof}

The next result localizes the process near the region between the extreme minima after an $O(1)$ time. 
\begin{prop}
	\label{p_ODE}Let $p<q$. Suppose that the leftmost and rightmost
	critical points of $Q$ in $[p,q]$, denoted by $\mathfrak{m}_{1}$
	and $\mathfrak{m}_{2}$, respectively, are both local minima. Then,
	for every $r>0$, there exists $T=T(r,p,q)>0$ such that for every
	$t\ge T$, 
	\[
	\lim_{\epsilon\to0}\inf_{p\le x\le q}\mathbb{P}\left[\mathfrak{m}_{1}-r\le\bm{y}^{x}_{\epsilon}(t)\le\mathfrak{m}_{2}+r\right]=1.
	\]
\end{prop}

\begin{proof}
	Let $\phi_x$ solve $\dot\phi_x=-Q'(\phi_x)$ with $\phi_x(0)=x$.
	By Theorem~1.2 in \cite[Chapter 2]{FW}, for all $t,\delta>0$, 
	\begin{equation}
		\lim_{\epsilon\to0}\sup_{p\le x\le q}\mathbb{P}\left[\max_{0\le s\le t}|\bm{y}^{x}_{\epsilon}(s)-\phi_{x}(s)|>\delta\right]=0.\label{e_pf_ODE}
	\end{equation}
	
	Since the extreme critical points in $[p,q]$ are minima, $\phi_p(t)\to\mathfrak{m}_1$ and $\phi_q(t)\to\mathfrak{m}_2$ as $t\to\infty$.
	The deterministic flow preserves order, so for some $T>0$,
	\[
	\mathfrak{m}_1-r/2\le\phi_p(t)\le\phi_x(t)\le\phi_q(t)\le\mathfrak{m}_2+r/2
	\quad\text{for all }x\in[p,q],\ t\ge T.
	\]
	For each fixed $t\ge T$, being outside $[\mathfrak{m}_1-r,\mathfrak{m}_2+r]$ at $t$ requires $|\bm{y}^x_\epsilon(t)-\phi_x(t)|>r/2$.
	Then, the assertion follows from \eqref{e_pf_ODE} with $\delta=r/2$.
\end{proof}

The final result follows from the finite-dimensional convergence in \cite{LLS1,LLS2}. 
\begin{prop}
	\label{p_fdd} Suppose that there exist exactly three
	critical points $\mathfrak{m}_{1}<\sigma<\mathfrak{m}_{2}$,
	where $\mathfrak{m}_{1}$ and $\mathfrak{m}_{2}$ are local minima,
	and $\sigma$ is a local maximum.
	If 
	\[
	Q(\mathfrak{m}_{1})>Q(\mathfrak{m}_{2})\quad\text{and}\quad Q(\sigma)-Q(\mathfrak{m}_{1})<\mathfrak{A},
	\]
	then, for every $p<q$, $t,r>0$, and sequence $(t_{\epsilon})_{\epsilon>0}$
	with $t_{\epsilon}\to t$, 
	\[
	\lim_{\epsilon\to0}\inf_{p\le x\le q}\mathbb{P}\left[\mathfrak{m}_{2}-r\le\bm{y}^{x}_{\epsilon}(\theta_{\epsilon}t_{\epsilon})\le\mathfrak{m}_{2}+r\right]=1.
	\]
	On the other hand, if 
	\[
	Q(\mathfrak{m}_{1})<Q(\mathfrak{m}_{2})\quad\text{and}\quad Q(\sigma)-Q(\mathfrak{m}_{2})<\mathfrak{A},
	\]
	then, for every $p<q$, $t,r>0$, and sequence $(t_{\epsilon})_{\epsilon>0}$
	with $t_{\epsilon}\to t$, 
	\[
	\lim_{\epsilon\to0}\inf_{p\le x\le q}\mathbb{P}\left[\mathfrak{m}_{1}-r\le\bm{y}^{x}_{\epsilon}(\theta_{\epsilon}t_{\epsilon})\le\mathfrak{m}_{1}+r\right]=1.
	\]
\end{prop}

\begin{proof}
	We prove only the first assertion; the second is symmetric.
	Set $H:=Q(\sigma)-Q(\mathfrak{m}_{1})$.
	Then, $H<\mathfrak{A}$ so that
	\[
	e^{H/\epsilon} \prec \theta_{\epsilon}t_{\epsilon}.
	\]
	Since $Q(\mathfrak{m}_{1})>Q(\mathfrak{m}_{2})$, by \cite[Lemma 12.10]{LLS2}\footnote{In the notation of \cite{LLS2}, we have $\mathfrak{q}=1$,
		$\theta_\epsilon^{(\mathfrak{q})}=e^{H/\epsilon}$,
		$\theta_\epsilon^{(\mathfrak{q}+1)}=\infty$, and
		$\varrho_\epsilon=\theta_\epsilon t_\epsilon$.
		Choose $R_0>0$ sufficiently large that $[p,q]\cup\{y\}\subset\Lambda:=\{x\in\mathbb{R}:Q(x)\le R_0\}$,
		and choose $r_0>0$ sufficiently small that $\mathcal{E}^{(\mathfrak{q}+1)} \subset[\mathfrak{m}_2-r,\mathfrak{m}_2+r]$.
		Then, Lemma 12.10 applies since $e^{H/\epsilon}\prec\varrho_\epsilon$.},
	for all $y\in\{p,q\}$,
	\[
	\lim_{\epsilon\to0}\mathbb{P}\left[\bm{y}_\epsilon^y(\theta_{\epsilon}t_{\epsilon})\in[\mathfrak{m}_2-r,\mathfrak{m}_2+r]\right]=1.
	\]
	Then, the comparison principle gives $\bm{y}^p_\epsilon\le\bm{y}^x_\epsilon\le\bm{y}^q_\epsilon$ for every $x\in[p,q]$, so the convergence is uniform on $[p,q]$.
\end{proof}

\section{Comparison with time-homogeneous processes}

\label{sec: pf}

In this section, we prove Lemmas~\ref{l_main1}--\ref{l_main4} using the comparison processes of Lemma~\ref{l_LR}.
\begin{rem}
	We prove Lemmas~\ref{l_main1}--\ref{l_main3} under the assumptions of Section~\ref{sec: Multiple}.
	Section~\ref{subsec: pf_double} explains the modifications needed in the double-well setting.
\end{rem}

\subsection{Proof of Lemma~\ref{l_main1}}

To prove Lemma~\ref{l_main1}, we use the rapid approach of the comparison processes to the region between their extreme minima (Proposition~\ref{p_ODE}).
\begin{proof}[Proof of Lemma~\ref{l_main1}]
	Suppose that $U$ satisfies the assumptions of Section~\ref{sec: Multiple}.
	Fix $s\in\mathbb{R}$, $t>s$, $r>0$, $n,k\in\mathbb{Z}$ with $n\le k$,
	a compact set $\mathcal{K}\subset(\sigma_{n-1}(s),\sigma_{k}(s))$,
	and a sequence $(t_{\epsilon})_{\epsilon>0}$ satisfying $t_{\epsilon}\to t$.
	Let $p>0$ be such that 
	\[
	\mathcal{K}\subset(\sigma_{n-1}(s)+p,\sigma_{k}(s)-p)
	\]
	and 
	\[
	\sigma_{n-1}(t)+p<\mathfrak{m}_{n}(t)-r<\mathfrak{m}_{k}(t)+r<\sigma_{k}(t)-p.
	\]
	Since $\sigma_{i}(\cdot)$ and $\mathfrak{m}_{i}(\cdot)$ are continuous,
	there exists $\eta\in(0,t-s)$ such that 
	\[
	\mathcal{K}\subset(\sup_{-\eta\le v\le\eta}\sigma_{n-1}(s+v)+p,\inf_{-\eta\le v\le\eta}\sigma_{k}(s+v)-p)
	\]
	and 
	\[
	\begin{aligned}
		&\sup_{-\eta\le v\le\eta}\sigma_{n-1}(t+v)+p<\inf_{-\eta\le v\le\eta}\mathfrak{m}_{n}(t+v)-r\\
		&\qquad < \sup_{-\eta\le v\le\eta}\mathfrak{m}_{k}(t+v)+r<\inf_{-\eta\le v\le\eta}\sigma_{k}(t+v)-p.
	\end{aligned}
	\]
	Choose 
	\begin{equation}
		\delta\in\left(0,\frac{r\wedge p}{4}\right).\label{e_main1-1}
	\end{equation}
	By decreasing $\eta>0$ if necessary, we may assume that
	\begin{equation}
		\begin{aligned}
		& \sigma_{n-1}(t)+3p/4<\inf_{-2\eta\le v\le2\eta}\sigma_{n-1}(t+v)+p\\
		& \qquad <\sup_{-2\eta\le v\le2\eta}\sigma_{k}(t+v)-p<\sigma_{k}(t)-3p/4,\label{e_main1-2}
		\end{aligned}
	\end{equation}
	and 
	\begin{equation}
		\begin{aligned}\sigma_{n-1}(t-2\eta) & <\sigma_{n-1}(t)+p/2<\mathfrak{m}_{n}(t-2\eta)\\
			& \qquad\le\mathfrak{m}_{k}(t-2\eta)<\sigma_{k}(t)-p/2<\sigma_{k}(t-2\eta)
		\end{aligned}
		\label{e_main1-3}
	\end{equation}
	and the condition $\mathfrak{C}([t-2\eta,t+2\eta],[\sigma_{n-1}(t)+p/2,\sigma_{k}(t)-p/2],\delta,\delta/3)$
	holds.
	
	Set
	\[
	\mathcal{J}:=\left[\sigma_{n-1}(t)+p/2,\,\sigma_k(t)-p/2\right].
	\]
	By \eqref{e_main1-3}, the critical points in the comparison interval $\mathcal{J}$ are $\mathfrak{m}_n,\sigma_n,\dots,\sigma_{k-1},\mathfrak{m}_k$.
	Let $U^{\rm L},U^{\rm R}$ and $\bm{y}^{\rm L,y}_\epsilon,\bm{y}^{\rm R,y}_\epsilon$ be the comparison potentials and processes given by Lemma~\ref{l_LR}.
	Their corresponding critical points are denoted by $\mathfrak{m}_n^j,\sigma_n^j,\ldots,\sigma_{k-1}^j,\mathfrak{m}_k^j$, for $j\in\{{\rm L},{\rm R}\}$.
	By \eqref{e_LR-cri}, $\mathfrak{m}^{j}_{n}$ and $\mathfrak{m}^{j}_{k}$ are the extreme critical points of $U^j$ in $\mathcal{J}$, and both are minima.
	Therefore, by Proposition~\ref{p_ODE}, there exists $T>0$ such that, for $j\in\{{\rm L},{\rm R}\}$,
	\begin{equation}
		\lim_{\epsilon\to0}\sup_{y\in\mathcal{J}}\mathbb{P}\left[\bm{y}^{j,y}_\epsilon(T)\notin[\mathfrak{m}_n^j-r/2,\mathfrak{m}_k^j+r/2]\right]=0.\label{e_main1-4}
	\end{equation}
	By \eqref{e_LR-cri} and \eqref{e_main1-1}, for every $i\in\llbracket n,k\rrbracket$,
	\begin{equation}
		\mathfrak{m}_{i}(t)-r<\mathfrak{m}^{{\rm L}}_{i}-\frac{r}{2}\quad \text{and}\quad \mathfrak{m}^{{\rm R}}_{i}+\frac{r}{2}<\mathfrak{m}_{i}(t)+r.\label{e_main1-5}
	\end{equation}
	By \eqref{eq:LR-y}, for $y\in\mathcal{J}$, $|v|\le\eta$, and sufficiently small $\epsilon$, the comparison
	\[
	\bm{y}^{{\rm L},y}_{\epsilon}(w)\le\bm{x}^{v+t_{\epsilon}-T/\theta_{\epsilon},y}_{\epsilon}(w)\le\bm{y}^{{\rm R},y}_{\epsilon}(w)
	\]
	holds for
	\[
	0 \le w \le \{\theta_{\epsilon}(2\eta-v+t-t_{\epsilon})+T\}\wedge{\bf H}_{\partial\mathcal{J}}(\bm{x}^{v+t_{\epsilon}-T/\theta_{\epsilon},y}_{\epsilon}).
	\]
	Combining this comparison with \eqref{e_main1-4} and \eqref{e_main1-5},
	we obtain 
	\begin{equation}
		\begin{aligned}
			& \lim_{\epsilon\to0}\sup_{|v|\le\eta}\sup_{\sigma_{n-1}(t)+3p/4\le y\le\sigma_{k}(t)-3p/4}\mathbb{P}\bigg[{\bf H}_{\partial\mathcal{J}}(\bm{x}^{v+t_{\epsilon}-T/\theta_{\epsilon},y}_{\epsilon})\ge T,\\
			&\qquad\qquad\qquad\qquad \bm{x}^{v+t_{\epsilon}-T/\theta_{\epsilon},y}_{\epsilon}(T)\notin[\mathfrak{m}_{n}(t)-r,\mathfrak{m}_{k}(t)+r]\bigg]=0.\label{e_main1-6}
		\end{aligned}
	\end{equation}
	
	Finally, since $t_{\epsilon}\to t$ and $T/\theta_{\epsilon}\to0$,
	for sufficiently small $\epsilon>0$, 
	\[
	v+t_{\epsilon}-T/\theta_{\epsilon}\in[t-2\eta,t+2\eta]\ \text{for all}\ v\in[-\eta,\eta].
	\]
	Hence, by \eqref{e_main1-2}, the event 
	\[
	\left\{ {\bf H}_{\{\sigma_{n-1}(\cdot)+p,\sigma_{k}(\cdot)-p\}}\left(\bm{x}^{s+v,x}_{\epsilon}\right)\ge\theta_{\epsilon}(t_{\epsilon}-s)\right\} 
	\]
	implies 
	\[
	\left\{ \sigma_{n-1}(t)+3p/4<\bm{x}^{s+v,x}_{\epsilon}(\theta_{\epsilon}(t_{\epsilon}-s)-T)<\sigma_{k}(t)-3p/4\right\},
	\]
	and
	\[
	\sigma_{n-1}(t)+p/2<\bm{x}^{s+v,x}_{\epsilon}(w)<\sigma_{k}(t)-p/2 \quad \text{for every} \quad w\in[\theta_\epsilon (t_\epsilon-s)-T,\theta_\epsilon (t_\epsilon-s)].
	\]
	The Markov property at the deterministic time $\theta_\epsilon (t_\epsilon-s)-T$ therefore gives
	\[
	\begin{aligned} & \sup_{|v|\le\eta}\sup_{x\in\mathcal{K}}\mathbb{P}\Big[{\bf H}_{\{\sigma_{n-1}(\cdot)+p,\sigma_{k}(\cdot)-p\}}\left(\bm{x}^{s+v,x}_{\epsilon}\right)\ge\theta_{\epsilon}(t_{\epsilon}-s),\\
		& \qquad\qquad\qquad\qquad \bm{x}^{s+v,x}_{\epsilon}(\theta_{\epsilon}(t_{\epsilon}-s))\notin[\mathfrak{m}_{n}(t)-r,\mathfrak{m}_{k}(t)+r]\Big]\\
		& \quad \le\sup_{|v|\le\eta}\sup_{\sigma_{n-1}(t)+3p/4\le y\le\sigma_{k}(t)-3p/4}\mathbb{P}\Big[{\bf H}_{\partial\mathcal{J}}(\bm{x}^{v+t_{\epsilon}-T/\theta_{\epsilon},y}_{\epsilon}) \ge T,\\
		& \qquad\qquad\qquad\qquad\qquad\qquad\qquad \bm{x}^{v+t_{\epsilon}-T/\theta_{\epsilon},y}_{\epsilon}(T)\notin[\mathfrak{m}_{n}(t)-r,\mathfrak{m}_{k}(t)+r]\Big].
	\end{aligned}
	\]
	By \eqref{e_main1-6}, the last quantity converges to zero as $\epsilon\to0$,
	and this completes the proof.
\end{proof}

\subsection{Proof of Lemma~\ref{l_main2}}

We first prove a local confinement estimate using Proposition~\ref{p_FW}.
\begin{lem}
	\label{l_51}Suppose that the function $U$ satisfies the assumptions
	of Section~\ref{sec: Multiple}. Fix $a\in\mathbb{R}$, $\mu>0$,
	and $n,k\in\mathbb{Z}$ with $n\le k$. Let $p,q,\delta,\rho,\eta>0$
	satisfy 
	\begin{equation}
		q<p,\quad p-q>\rho/3,\label{eq: l51-1}
	\end{equation}
	and 
	\begin{equation}
		p+\rho+\delta<\left(\mathfrak{m}_{n}(a)-\sigma_{n-1}(a)\right)\wedge\left(\sigma_{k}(a)-\mathfrak{m}_{k}(a)\right).\label{eq: l51-2}
	\end{equation}
	Set
	\[I:=[a-2\eta,a+\mu+2\eta] \quad \text{and} \quad \mathcal{K}:=[\sigma_{n-1}(a)+q,\sigma_{k}(a)-q].
	\]
	Suppose that condition $\mathfrak{C}(I,\mathcal{K},\delta,\delta/3)$ holds, and that 
	\begin{equation}
		\sup_{v \in I}\left\{ |\sigma_{n-1}(v)-\sigma_{n-1}(a)|\vee|\sigma_{k}(v)-\sigma_{k}(a)|\right\} \le\frac{\rho}{3}.\label{eq: l51-3}
	\end{equation}
	Assume also that 
	\begin{equation}
		\begin{aligned} & U\left(a,\sigma_{n-1}(a)+p+\rho\right)-U\left(a,\mathfrak{m}_{n}(a)\right)>\mathfrak{A}+2C\delta,\\
			& U\left(a,\sigma_{k}(a)-p-\rho\right)-U\left(a,\mathfrak{m}_{k}(a)\right)>\mathfrak{A}+2C\delta,
		\end{aligned}
		\label{e_l52-4}
	\end{equation}
	where 
	\[
	C=\sup_{z \in \mathcal{K}}\sup_{v\in I}\left|\partial_{x}U(v,z)\right|+2\left(\sigma_{k}(a)-\sigma_{n-1}(a)-2q\right).
	\]
	Then, 
	\[
	\lim_{\epsilon\to0}\sup_{|v|\le\eta}\sup_{\sigma_{n-1}(a)+p+\rho\le x\le\sigma_{k}(a)-p-\rho}\mathbb{P}\left[{\bf H}_{\{\sigma_{n-1}(\cdot)+p,\sigma_{k}(\cdot)-p\}}(\bm{x}^{a+v,x}_{\epsilon})\le\theta_{\epsilon}\mu\right]=0.
	\]
\end{lem}

\begin{proof}
	Let $U^{\rm L},U^{\rm R}$ and $\bm{y}^{\rm L,y}_\epsilon,\bm{y}^{\rm R,y}_\epsilon$ be given by Lemma~\ref{l_LR} with the condition $\mathfrak{C}(I,\mathcal{K},\delta,\delta/3)$.
	For $|v|\le\eta$, 
	\[
	[a+v,a+v+\mu]\subset[a-\eta,a+\mu+\eta]\subset I.
	\]
	Hence, Lemma~\ref{l_LR} yields 
	\begin{equation}
		\bm{y}^{{\rm L},x}_{\epsilon}(t)\le\bm{x}^{a+v,x}_{\epsilon}(t)\le\bm{y}^{{\rm R},x}_{\epsilon}(t)\label{eq: pf_l51-1}
	\end{equation}
	for all $x\in\mathcal{K}$ and $t\in[0,{\bf H}_{\{\sigma_{n-1}(a)+q,\sigma_{k}(a)-q\}}(\bm{x}^{a+v,x}_{\epsilon})\wedge\theta_{\epsilon}\mu]$.
	
	Define 
	\[
	\mathfrak{l}:=\sigma_{n-1}(a)+p+\frac{\rho}{2},\quad\mathfrak{r}:=\sigma_{k}(a)-p-\frac{\rho}{2}.
	\]
	By \eqref{eq: l51-1} and \eqref{eq: l51-3}, for every $w\in I$,
	\begin{equation}
		\sigma_{n-1}(a)+q<\sigma_{n-1}(w)+p<\mathfrak{l},\qquad
		\mathfrak{r}<\sigma_k(w)-p<\sigma_k(a)-q.\label{eq: pf_l51-2}
	\end{equation}
	
	For $|v|\le\eta$ and $x\in[\mathfrak{l}+\rho/2,\mathfrak{r}-\rho/2]$, let
	\[
	\tau_{v,x}:={\bf H}_{\{\sigma_{n-1}(\cdot)+p,\sigma_{k}(\cdot)-p\}}(\bm{x}^{a+v,x}_{\epsilon}).
	\]
	By \eqref{eq: pf_l51-2}, $[\sigma_{n-1}(w)+p,\sigma_{k}(w)-p]\subset\mathcal{K}$ for all $w\in I$ so that
	\[
	\tau_{v,x}\wedge\theta_{\epsilon}\mu \le {\bf H}_{\{\sigma_{n-1}(a)+q,\sigma_{k}(a)-q\}}(\bm{x}^{a+v,x}_{\epsilon})\wedge\theta_{\epsilon}\mu.
	\]
	Hence, the comparison \eqref{eq: pf_l51-1} remains valid up to $\tau_{v,x}\wedge\theta_\epsilon\mu$.
	If the process exits through the left boundary by time $\theta_\epsilon\mu$, continuity forces $\bm{y}^{\rm L,x}_\epsilon$ to hit $\mathfrak{l}$ first; the analogous statement holds on the right.
	Consequently,
	\begin{equation}
		\mathbb{P}\left[{\bf H}_{\{\sigma_{n-1}(\cdot)+p,\sigma_{k}(\cdot)-p\}}\left(\bm{x}^{a+v,x}_{\epsilon}\right)\le\theta_{\epsilon}\mu\right]\le\mathbb{P}\left[{\bf H}_{\mathfrak{l}}(\bm{y}^{{\rm L},x}_{\epsilon})\le\theta_{\epsilon}\mu\right]+\mathbb{P}\left[{\bf H}_{\mathfrak{r}}(\bm{y}^{{\rm R},x}_{\epsilon})\le\theta_{\epsilon}\mu\right].\label{eq: pf_l51-3}
	\end{equation}
	
	Fix $j\in\{{\rm L},{\rm R}\}$. By \eqref{eq: l51-2} and \eqref{e_LR-cri}, the extreme critical points $\mathfrak{m}_n^j,\mathfrak{m}_k^j$ are minima lying in $(\mathfrak{l},\mathfrak{r})$.
	The monotonicity of $U(a,\cdot)$ between each boundary and its adjacent minimum, together with \eqref{e_l52-4}, gives
	\begin{equation}
		U(a,\mathfrak{l})-U(a,\mathfrak{m}_n(a))>\mathfrak{A}+2C\delta,\qquad
		U(a,\mathfrak{r})-U(a,\mathfrak{m}_k(a))>\mathfrak{A}+2C\delta.\label{eq: pf_l51-4}
	\end{equation}
	By \eqref{e_LR-depth}, both corresponding barrier heights of $U^j$ exceed $\mathfrak{A}$.
	Proposition~\ref{p_FW}, with $\rho_1=\rho_2=\rho/2$, therefore shows that the two probabilities on the right-hand side of \eqref{eq: pf_l51-3} tend to zero uniformly over $x\in[\mathfrak{l}+\rho/2,\mathfrak{r}-\rho/2]$.
	Since that bound is independent of $v$, the assertion follows.
\end{proof}

The next lemma allows us to partition a given time interval into subintervals on each of which Lemma~\ref{l_LR} applies.
\begin{lem}
	\label{l_52}Suppose that the function $U$ satisfies the assumptions
	of Section~\ref{sec: Multiple}. Fix $s\in\mathbb{R}$, $t>s$, and
	$n,k\in\mathbb{Z}$ with $n\le k$. Let $q,\delta>0$ be such that
	\[
	q+\delta<\inf_{s\le v\le t}\left\{ (\mathfrak{m}_{n}(v)-\sigma_{n-1}(v))\wedge(\sigma_{k}(v)-\mathfrak{m}_{k}(v))\right\} ,
	\]
	and fix $\rho>0$. Then, there exist $m\in\mathbb{N}$ and $\eta\in(0,t-s)$
	such that, for every $j\in\llbracket1,m\rrbracket$, condition $\mathfrak{C}(I_{j},\mathcal{K}_{j},\delta,\delta/3)$
	holds and 
	\begin{equation}
	\label{l_52-1}
	\sup_{v\in I_{j}}\left\{ \left|\sigma_{n-1}(v)-\sigma_{n-1}\left(s+\frac{(j-1)}{m}(t-s)\right)\right|\vee\left|\sigma_{k}(v)-\sigma_{k}\left(s+\frac{(j-1)}{m}(t-s)\right)\right|\right\} \le\frac{\rho}{3},
	\end{equation}
	where 
	\[
	I_{j}:=\left[s+\frac{(j-1)}{m}(t-s)-2\eta,s+\frac{j}{m}(t-s)+2\eta\right]
	\]
	and 
	\[
	\mathcal{K}_{j}:=\left[\sigma_{n-1}\left(s+\frac{(j-1)}{m}(t-s)\right)+q,\sigma_{k}\left(s+\frac{(j-1)}{m}(t-s)\right)-q\right].
	\]
\end{lem}

\begin{proof}
	Set 
	\[
	G:=\inf_{s\le v\le t}\left\{ \bigl(\mathfrak{m}_{n}(v)-\sigma_{n-1}(v)\bigr)\wedge\bigl(\sigma_{k}(v)-\mathfrak{m}_{k}(v)\bigr)\right\} .
	\]
	Since $q+\delta<G$, choose $\kappa>0$ with $q+\delta+4\kappa<G$.
	By continuity, there exists $\alpha>0$ such that 
	\begin{equation}
		\mathfrak{m}_{n}(v)-\sigma_{n-1}(v)>q+\delta+3\kappa,\qquad\sigma_{k}(v)-\mathfrak{m}_{k}(v)>q+\delta+3\kappa\label{eq: pf_l52-1}
	\end{equation}
	for all $v\in[s-\alpha,t+\alpha]$.
	
	The finitely many critical points
	\[
	\sigma_{n-1},\mathfrak{m}_{n},\sigma_{n},\ldots,\sigma_{k-1},\mathfrak{m}_{k},\sigma_{k}
	\]
	are continuous and strictly ordered. Hence there exists $\gamma>0$ such that the distance between any two consecutive
	critical points is at least $\gamma$
	throughout $[s-\alpha,t+\alpha]$.
	
	Choose 
	\begin{equation}
		a\in\left(0,\kappa\wedge q\wedge\frac{\delta}{3}\wedge\frac{\rho}{3}\wedge\frac{\gamma}{3}\right).\label{eq: pf_l52-2}
	\end{equation}
	By the uniform continuity of the finitely many critical points, there
	exists $h_{1}>0$ such that 
	\begin{equation}
		|u-v|<h_{1}\ \text{and}\ u,v\in[s-\alpha,t+\alpha]\quad\Longrightarrow\quad|\mathfrak{c}(u)-\mathfrak{c}(v)|<a\label{eq: pf_l52-3}
	\end{equation}
	for every relevant critical point $\mathfrak{c}(\cdot)$.
	
	Let $\mathcal{J}\subset\mathbb{R}$ be a compact interval containing 
	\[
	[\sigma_{n-1}(v)+q,\sigma_{k}(v)-q]
	\]
	for all $v\in[s,t]$. Since $\partial_{x}U$ is uniformly continuous
	on $[s-\alpha,t+\alpha]\times\mathcal{J}$, there exists $h_{2}>0$ such that, for all $u,v\in[s-\alpha,t+\alpha]$,
	\begin{equation}
		|u-v|<h_{2}\quad\Longrightarrow\quad\sup_{x\in\mathcal{J}}|\partial_{x}U(u,x)-\partial_{x}U(v,x)|<\frac{\delta}{3}.\label{eq: pf_l52-4}
	\end{equation}
	Set $h=h_1\wedge h_2$, choose $m\in\mathbb{N}$ with $(t-s)/m<h/2$, and let $\zeta_j=j(t-s)/m$ for $j\in\llbracket0,m\rrbracket$.
	Choose $0<\eta<(t-s)\wedge(\alpha/2)\wedge(h/8)$. Then
	\begin{equation}
		I_j=[s+\zeta_{j-1}-2\eta,s+\zeta_j+2\eta]\subset[s-\alpha,t+\alpha],
		\qquad |I_j|<h.\label{eq: pf_l52-5}
	\end{equation}
	
	We verify $\mathfrak{FC}(I_j,\delta)$.
	By \eqref{eq: pf_l52-3} and $a<q$, the boundary critical points $\sigma_{n-1}(v),\sigma_k(v)$ remain outside $\mathcal{K}_j$ for $v\in I_j$.
	By \eqref{eq: pf_l52-1}, \eqref{eq: pf_l52-3}, and $a<\kappa$,
	\[
	\inf\mathcal{K}_j+\delta<\mathfrak{m}_n(v)\le\mathfrak{m}_k(v)<\sup\mathcal{K}_j-\delta
	\quad\text{for all }v\in I_j.
	\]
	Thus the critical points in $\mathcal{K}_j$ are precisely $\mathfrak{m}_n,\sigma_n,\ldots,\sigma_{k-1},\mathfrak{m}_k$, and $\mathfrak{FC}(I_j,\delta)$ holds.
	
	For consecutive critical points $\mathfrak{c}_1<\mathfrak{c}_2$ in this collection, \eqref{eq: pf_l52-3} gives
	\[
	\inf_{v\in I_j}\mathfrak{c}_2(v)-\sup_{v\in I_j}\mathfrak{c}_1(v)\ge\gamma-2a>0.
	\]
	This verifies $\mathfrak{C}(I_j,\mathcal{K}_j,\delta,\delta/3)$-(4).
	The remaining oscillation bounds follow from \eqref{eq: pf_l52-3}--\eqref{eq: pf_l52-5} and $a<\delta/3$.
	Finally, \eqref{eq: pf_l52-3} applied to $\sigma_{n-1},\sigma_k$, together with $a<\rho/3$, gives \eqref{l_52-1}.
\end{proof}

We are now ready to prove Lemma~\ref{l_main2}.
\begin{proof}[Proof of Lemma~\ref{l_main2}]
	Suppose that the function $U$ satisfies the assumptions of Section~\ref{sec: Multiple}.
	Fix $s\in\mathbb{R}$, $t>s$, $n,k\in\mathbb{Z}$ with $n\le k$,
	a compact set $\mathcal{K}\subset(\sigma_{n-1}(s),\sigma_{k}(s))$,
	and a sequence $(t_{\epsilon})_{\epsilon>0}$ satisfying $t_{\epsilon}\to t$.
	Let $\gamma>0$ be such that 
	\[
	\inf_{s-\gamma\le v\le t+\gamma}D^{\leftarrow}_{n}(v)>\mathfrak{A}\quad\text{and}\quad\inf_{s-\gamma\le v\le t+\gamma}D^{\to}_{k}(v)>\mathfrak{A},
	\]
	and set $I:=[s-\gamma,t+\gamma]$.
	
	Choose $c>0$ such that 
	\[
	\inf_{v\in I}D^{\leftarrow}_{n}(v) >\mathfrak{A}+2c \quad \text{and} \quad \inf_{v\in I}D^{\to}_{k}(v) >\mathfrak{A}+2c.
	\]
	By continuity, we can choose $d>0$ sufficiently small that 
	\begin{equation}
		\begin{aligned} & d <\frac{1}{4}\inf_{v\in I}\left\{ (\mathfrak{m}_{n}(v)-\sigma_{n-1}(v))\wedge(\sigma_{k}(v)-\mathfrak{m}_{k}(v))\right\} ,\\
			& \inf_{v\in I}\left\{ U\left(v,\sigma_{n-1}(v)+d\right)-U\left(v,\mathfrak{m}_{n}(v)\right)\right\} >\mathfrak{A}+c,\\
			& \inf_{v\in I}\left\{ U\left(v,\sigma_{k}(v)-d\right)-U\left(v,\mathfrak{m}_{k}(v)\right)\right\} >\mathfrak{A}+c,
		\end{aligned}
		\label{eq:pf_l_main2-d}
	\end{equation}
	and 
	\[
	\sigma_{n-1}(s)+d<\inf\mathcal{K}\le\sup\mathcal{K}<\sigma_{k}(s)-d.
	\]
	Set 
	\begin{equation}
		q:=\frac{d}{8},\quad p:=\frac{d}{4},\label{eq: pf_l_main2-pq}
	\end{equation}
	and choose 
	\begin{equation}
		0<\rho<\frac{d}{8}.\label{eq: pf_l_main2-rho}
	\end{equation}
	Choose a compact interval $\mathcal{J}\subset\mathbb R$
	such that
	\[
	[\sigma_{n-1}(v)+q,\sigma_k(v)-q]\subset \mathcal{J} \qquad\text{for every }v\in I.
	\]
	Define 
	\[
	C:=\sup_{v \in I}\sup_{z\in \mathcal{J}}\left|\partial_{x}U(v,z)\right|+2(\sup\mathcal{J}-\inf\mathcal{J}) ,
	\]
	and choose 
	\begin{equation}
		0<\delta<\frac{d}{8}\wedge\frac{c}{2C}.\label{eq:pf_l_main2-delta}
	\end{equation}
	By \eqref{eq:pf_l_main2-d}, 
	\[
	q+\delta<\frac{d}{4}<\inf_{s\le v\le t+\gamma/2}\left\{ (\mathfrak{m}_{n}(v)-\sigma_{n-1}(v))\wedge(\sigma_{k}(v)-\mathfrak{m}_{k}(v))\right\} .
	\]
	Hence, by Lemma~\ref{l_52}, there exist $m\in\mathbb{N}$ and $\eta>0$
	such that, for every $j\in\llbracket1,m\rrbracket$, the condition 
	\[
	\mathfrak{C}(I_{j},[\sigma_{n-1}(s+\zeta_{j-1})+q,\sigma_{k}(s+\zeta_{j-1})-q],\delta,\delta/3)
	\]
	holds and 
	\[
	\sup_{v\in I_{j}}\left\{ |\sigma_{n-1}(v)-\sigma_{n-1}(s+\zeta_{j-1})|\vee|\sigma_{k}(v)-\sigma_{k}(s+\zeta_{j-1})|\right\} \le\frac{\rho}{3},
	\]
	where 
	\[
	\zeta_{j}=\frac{j(t-s+\gamma/2)}{m},\quad I_{j}=[s+\zeta_{j-1}-2\eta,s+\zeta_{j}+2\eta].
	\]
	After decreasing $\eta$ if necessary, we may assume that all $I_j$ lie in $I$ and that
	\[
	0<\eta<\frac{(t-s)\wedge\gamma}{2}.
	\]
	Choose 
	\[
	\frac{d}{2}=x_{0}>x_{1}>\cdots>x_{m}=p.
	\]
	By \eqref{eq: pf_l_main2-pq} and \eqref{eq: pf_l_main2-rho}, for
	every $j\in\llbracket0,m\rrbracket$, 
	\[
	x_{j}-q\ge p-q=\frac{d}{8}>\frac{\rho}{3} \quad\text{and}\quad x_{j}+\rho+\delta<d.
	\]
	By \eqref{eq:pf_l_main2-d}, we can choose $r>0$ such that 
	\begin{equation}
		\sigma_{n-1}(v)+d<\mathfrak{m}_{n}(v)-2r<\mathfrak{m}_{k}(v)+2r<\sigma_{k}(v)-d
		\label{eq: pf_l_main2-r}
	\end{equation}
	for every $v\in[s,t+\gamma/2]$.
	
	For $y\ge0$ and $v,x\in\mathbb{R}$, define 
	\[
	\xi_{y}\left(\bm{x}^{v,x}_{\epsilon}\right):={\bf H}_{\{\sigma_{n-1}(\cdot)+y,\sigma_{k}(\cdot)-y\}}\left(\bm{x}^{v,x}_{\epsilon}\right).
	\]
	After decreasing $\eta$ if necessary, we may assume that
	\[
	\mathcal{K} \subset (\sigma_{n-1}(s+v)+x_0,\sigma_k(s+v)-x_0) \quad \text{for every} \ |v|\le\eta.
	\] 
	The intervals $(\sigma_{n-1}(\cdot)+x_j,\sigma_k(\cdot)-x_j)$ increase with $j$, so $\xi_{x_0}\le\cdots\le\xi_{x_m}$.
	Consequently, for all $v\in[-\eta,\eta]$, 
	\begin{align*}
		\left\{ \xi_{p}\left(\bm{x}^{s+v,x}_{\epsilon}\right)\le\theta_{\epsilon}\zeta_{m}\right\}  & \subset\left\{ \xi_{x_{m}}\left(\bm{x}^{s+v,x}_{\epsilon}\right)\le\theta_{\epsilon}\zeta_{m},\xi_{x_{m-1}}\left(\bm{x}^{s+v,x}_{\epsilon}\right)\ge\theta_{\epsilon}\zeta_{m-1}\right\} \\
		& \ \ \cup\left\{ \xi_{x_{m-1}}\left(\bm{x}^{s+v,x}_{\epsilon}\right)\le\theta_{\epsilon}\zeta_{m-1}\right\} ,
	\end{align*}
	and, if $m\ge2$,
	\begin{align*}
		\left\{ \xi_{x_{m-1}}\left(\bm{x}^{s+v,x}_{\epsilon}\right)\le\theta_{\epsilon}\zeta_{m-1}\right\}  & \subset\left\{ \xi_{x_{m-1}}\left(\bm{x}^{s+v,x}_{\epsilon}\right)\le\theta_{\epsilon}\zeta_{m-1},\xi_{x_{m-2}}\left(\bm{x}^{s+v,x}_{\epsilon}\right)\ge\theta_{\epsilon}\zeta_{m-2}\right\} \\
		& \ \ \cup\left\{ \xi_{x_{m-2}}\left(\bm{x}^{s+v,x}_{\epsilon}\right)\le\theta_{\epsilon}\zeta_{m-2}\right\} .
	\end{align*}
	Iterating these inclusions gives
	\[
	\left\{ \xi_{p}\left(\bm{x}^{s+v,x}_{\epsilon}\right)\le\theta_{\epsilon}\zeta_{m}\right\} \subset\bigcup^{m}_{j=1}\left\{ \xi_{x_{j}}\left(\bm{x}^{s+v,x}_{\epsilon}\right)\le\theta_{\epsilon}\zeta_{j},\xi_{x_{j-1}}\left(\bm{x}^{s+v,x}_{\epsilon}\right)\ge\theta_{\epsilon}\zeta_{j-1}\right\} ,
	\]
	so that 
	\begin{equation}
		\mathbb{P}\left[\xi_{p}\left(\bm{x}^{s+v,x}_{\epsilon}\right)\le\theta_{\epsilon}\zeta_{m}\right]\le\sum^{m}_{j=1}\mathbb{P}\left[\xi_{x_{j}}\left(\bm{x}^{s+v,x}_{\epsilon}\right)\le\theta_{\epsilon}\zeta_{j},\xi_{x_{j-1}}\left(\bm{x}^{s+v,x}_{\epsilon}\right)\ge\theta_{\epsilon}\zeta_{j-1}\right].\label{eq: pf_l_main2-1}
	\end{equation}
	
	Set $\mu=(t-s+\gamma/2)/m$, $\mathcal{K}_1=\mathcal{K}$, and
	\[
	\mathcal{K}_j:=[\mathfrak{m}_n(s+\zeta_{j-1})-r,\mathfrak{m}_k(s+\zeta_{j-1})+r],\qquad 2\le j\le m.
	\]
	For $j\ge2$, applying Lemma~\ref{l_main1} at time $s+\zeta_{j-1}$ with $p=x_{j-1}$ and decreasing $\eta>0$ if necessary, we obtain
	\[
	\lim_{\epsilon\to0}\sup_{|v|\le\eta}\sup_{x\in\mathcal{K}}\mathbb{P}\left[\xi_{x_{j-1}}\left(\bm{x}^{s+v,x}_{\epsilon}\right)\ge\theta_{\epsilon}\zeta_{j-1},\bm{x}^{s+v,x}_{\epsilon}(\theta_{\epsilon}\zeta_{j-1})\notin\mathcal{K}_{j}\right]=0.
	\]
	On survival up to $\theta_\epsilon\zeta_{j-1}$, the process lies in $\mathcal{K}_j$ except on an event of vanishing probability, uniformly in $|v|\le\eta$ and $x\in\mathcal{K}$.
	Since $m$ is finite, a common smaller $\eta$ suffices.
	The Markov property then gives, for $j\in\llbracket1,m\rrbracket$,
	\begin{equation}
		\begin{aligned} & \limsup_{\epsilon\to0}\sup_{|v|\le\eta}\sup_{x\in\mathcal{K}}\mathbb{P}\left[\xi_{x_{j}}\left(\bm{x}^{s+v,x}_{\epsilon}\right)\le\theta_{\epsilon}\zeta_{j},\xi_{x_{j-1}}\left(\bm{x}^{s+v,x}_{\epsilon}\right)\ge\theta_{\epsilon}\zeta_{j-1}\right]\\
			& \le\limsup_{\epsilon\to0}\sup_{|v|\le\eta}\sup_{y\in\mathcal{K}_{j}}\mathbb{P}\left[\xi_{x_{j}}\left(\bm{x}^{s+v+\zeta_{j-1},y}_{\epsilon}\right)\le\theta_{\epsilon}\mu\right].
		\end{aligned}
		\label{eq: pf_l_main2-2}
	\end{equation}
	By \eqref{eq: pf_l_main2-1}, it remains to show that the right-hand side vanishes for each $j\in\llbracket1,m\rrbracket$.
	
	Fix $j\in\llbracket1,m\rrbracket$. The conditions \eqref{eq: l51-1} and \eqref{eq: l51-2} hold with $p=x_j$, since $x_j-q>\rho/3$ and $x_j+\rho+\delta<d$.
	Set
	\[
	\mathcal{B}_j=[\sigma_{n-1}(s+\zeta_{j-1})+q,\sigma_k(s+\zeta_{j-1})-q]
	\]
	and
	\[
	C_j:=
	\sup_{v\in I_j}\sup_{z\in\mathcal B_j}
	|\partial_x U(v,z)|
	+2\bigl(\sigma_k(s+\zeta_{j-1})-\sigma_{n-1}(s+\zeta_{j-1})-2q\bigr).
	\]	
	Since $I_j\subset I$ and $\mathcal{B}_j\subset\mathcal{J}$, we have $C_j\le C$, and \eqref{eq:pf_l_main2-delta} gives $2C_j\delta<c$.
	By \eqref{eq:pf_l_main2-d}, since $x_j+\rho+\delta<d$, monotonicity between the boundary saddles and their adjacent minima implies
	\[
	\begin{aligned}
		&U(s+\zeta_{j-1},\sigma_{n-1}(s+\zeta_{j-1})+x_j+\rho)-U(s+\zeta_{j-1},\mathfrak{m}_n(s+\zeta_{j-1}))>\mathfrak{A}+c,\\
		&U(s+\zeta_{j-1},\sigma_k(s+\zeta_{j-1})-x_j-\rho)-U(s+\zeta_{j-1},\mathfrak{m}_k(s+\zeta_{j-1}))>\mathfrak{A}+c.
	\end{aligned}
	\]
	Thus \eqref{e_l52-4} also holds, and Lemma~\ref{l_51} yields
	\begin{equation}
		\lim_{\epsilon\to0}\sup_{|v|\le\eta}\sup_{\sigma_{n-1}(s+\zeta_{j-1})+x_{j}+\rho\le y\le\sigma_{k}(s+\zeta_{j-1})-x_{j}-\rho}\mathbb{P}\left[\xi_{x_{j}}\left(\bm{x}^{s+v+\zeta_{j-1},y}_{\epsilon}\right)\le\theta_{\epsilon}\mu\right]=0.\label{eq: pf_l_main2-3}
	\end{equation}
	By the choices of $d,x_j,\rho$ and \eqref{eq: pf_l_main2-r}, $\mathcal{K}_j$ is contained in the interval in \eqref{eq: pf_l_main2-3}.
	Hence every right-hand side in \eqref{eq: pf_l_main2-2} vanishes.
	Since $m$ is finite, this proves
	\[
	\lim_{\epsilon\to0}\sup_{|v|\le\eta}\sup_{x\in\mathcal{K}}\mathbb{P}\left[\xi_{p}(\bm{x}^{s+v,x}_{\epsilon})\le\theta_{\epsilon}(t-s+\gamma/2)\right]=0,
	\]
	which completes the proof since $t_\epsilon \to t$.
\end{proof}

\subsection{Proof of Lemma~\ref{l_main3}}

The proof of Lemma~\ref{l_main3} is based on Proposition~\ref{p_fdd}. 
\begin{proof}[Proof of Lemma~\ref{l_main3}]
	Suppose that the function $U$ satisfies the assumptions of Section~\ref{sec: Multiple}.
	Fix $s\in\mathbb{R}$, $t>s$, $r>0$, $n\in\mathbb{Z}$, a compact set
	$\mathcal{K}\subset(\sigma_{n-1}(s),\sigma_{n+1}(s))$, and sequences
	$(s_{\epsilon})_{\epsilon>0}$ and $(t_{\epsilon})_{\epsilon>0}$ satisfying $s_{\epsilon}\to s$ and $t_{\epsilon}\to t$ as $\epsilon\to0$.
	Let $\gamma>0$ be such that
	\[
	\inf_{s-\gamma\le v\le t+\gamma}D^{\leftarrow}_{n}(v)>\mathfrak{A}\quad\text{and}\quad\inf_{s-\gamma\le v\le t+\gamma}D^{\to}_{n+1}(v)>\mathfrak{A}.
	\]
	By symmetry, it suffices to prove the first assertion.
	
	Applying Lemma~\ref{l_main2} with $v=s_\epsilon-s$ and terminal sequence $t_\epsilon-s_\epsilon+s\to t$, we obtain $p>0$ such that 
	\begin{equation}
		\lim_{\epsilon\to0}\sup_{x\in\mathcal{K}}\mathbb{P}\left[{\bf H}_{\{\sigma_{n-1}(\cdot)+p,\sigma_{n+1}(\cdot)-p\}}\left(\bm{x}^{s_\epsilon,x}_{\epsilon}\right)\le\theta_{\epsilon}(t_{\epsilon}-s_\epsilon)\right]=0.\label{eq:pf_l_main3-1}
	\end{equation}
	By decreasing $p$ if necessary, we may also assume that 
	\[
	\begin{aligned} & \inf_{s-\gamma\le v\le t+\gamma}\left\{ U\left(v,\sigma_{n-1}(v)+p\right)-U\left(v,\mathfrak{m}_{n}(v)\right)\right\} >\mathfrak{A},\\
		& \inf_{s-\gamma\le v\le t+\gamma}\left\{ U\left(v,\sigma_{n+1}(v)-p\right)-U\left(v,\mathfrak{m}_{n+1}(v)\right)\right\} >\mathfrak{A}.
	\end{aligned}
	\]
	
	We now consider a short time interval around $t$.
	After decreasing $\gamma$ so that $0<\gamma<t-s$, we may assume that 
	\begin{equation}
		\sup_{|v|\le\gamma}\{|\sigma_{n-1}(t+v)-\sigma_{n-1}(t-\gamma)|\vee|\sigma_{n+1}(t+v)-\sigma_{n+1}(t-\gamma)|\}<\frac{p}{4}.\label{eq: l_main3-boundary}
	\end{equation}
	Set 
	\[
	\mathcal{J}:=\left[\sigma_{n-1}(t-\gamma)+\frac{p}{2},\sigma_{n+1}(t-\gamma)-\frac{p}{2}\right]
	\]
	and 
	\[
	C:=\sup_{|v|\le\gamma}\sup_{z\in\mathcal{J}}|\partial_{x}U(t+v,z)|+2(\sup\mathcal{J} - \inf\mathcal{J}).
	\]
	
	Choose $\delta\in(0,(p\wedge r)/4)$ sufficiently small and decrease $\gamma$ if necessary so that
	\begin{equation}
		\begin{aligned} & \left[\inf_{|v|\le\gamma}\mathfrak{m}_{n}(t+v)-\delta,\sup_{|v|\le\gamma}\mathfrak{m}_{n}(t+v)+\delta\right]\subset\mathcal{E}^{r/2}_{n}(t),\\
			& \left[\inf_{|v|\le\gamma}\mathfrak{m}_{n+1}(t+v)-\delta,\sup_{|v|\le\gamma}\mathfrak{m}_{n+1}(t+v)+\delta\right]\subset\mathcal{E}^{r/2}_{n+1}(t),
		\end{aligned}
		\label{eq:pf_l_main3-2}
	\end{equation}
	and 
	\begin{equation}
		\begin{aligned} & U(t-\gamma,\sigma_{n-1}(t-\gamma)+p)-U(t-\gamma,\mathfrak{m}_{n}(t-\gamma))>\mathfrak{A}+2C\delta,\\
			& U(t-\gamma,\sigma_{n+1}(t-\gamma)-p)-U(t-\gamma,\mathfrak{m}_{n+1}(t-\gamma))>\mathfrak{A}+2C\delta.
		\end{aligned}
		\label{eq:pf_l_main3-3}
	\end{equation}
	Since $D_n^{\to}(t)<\mathfrak{A}$ and $U(t,\mathfrak{m}_n(t))>U(t,\mathfrak{m}_{n+1}(t))$, we may further assume that
	\begin{equation}
		U(t-\gamma,\sigma_{n}(t-\gamma))-U(t-\gamma,\mathfrak{m}_{n}(t-\gamma))+2C\delta<\mathfrak{A},\label{eq:pf_l_main3-4}
	\end{equation}
	and 
	\begin{equation}
		U(t-\gamma,\mathfrak{m}_{n}(t-\gamma))>U(t-\gamma,\mathfrak{m}_{n+1}(t-\gamma))+2C\delta.\label{eq:pf_l_main3-5}
	\end{equation}
	Finally, we may assume that the condition $\mathfrak{C}([t-\gamma,t+\gamma],\mathcal{J},\delta,\delta/3)$
	holds.
	
	Let $U^{{\rm L}},U^{{\rm R}}:\mathbb{R}\to\mathbb{R}$ and $\bm{y}^{{\rm L},y}_{\epsilon}(\cdot)$, $\bm{y}^{{\rm R},y}_{\epsilon}(\cdot)$,
	$y\in\mathbb{R}$,  be the comparison potentials and processes given by Lemma~\ref{l_LR}.
	Then
	\begin{equation}
		\bm{y}^{{\rm L},x}_{\epsilon}(w)\le\bm{x}^{t-\gamma,x}_{\epsilon}(w)\le\bm{y}^{{\rm R},x}_{\epsilon}(w)\label{eq: l_main3-comparison}
	\end{equation}
	for all $x\in\mathcal{J}$ and $w\in[0,2\theta_{\epsilon}\gamma\wedge{\bf H}_{\partial\mathcal{J}}(\bm{x}^{t-\gamma,x}_{\epsilon})]$.
	
	We next apply Proposition~\ref{p_fdd} to the two auxiliary processes.
	By Lemma~\ref{l_LR}, the only critical points of $U^{j}$, $j\in\{{\rm L},{\rm R}\}$, are 
	\[
	\mathfrak{m}^{j}_{n}<\sigma^{j}_{n}<\mathfrak{m}^{j}_{n+1},
	\]
	where $\mathfrak{m}^{j}_{n}$ and $\mathfrak{m}^{j}_{n+1}$ are local
	minima and $\sigma^{j}_{n}$ is a local maximum. By \eqref{eq:pf_l_main3-3}--\eqref{eq:pf_l_main3-5},
	the estimate \eqref{e_LR-depth} implies
	\[
	\begin{aligned} & U^{j}(\sigma_{n-1}(t-\gamma)+p/2)-U^{j}(\mathfrak{m}^{j}_{n})>\mathfrak{A},\\
		& U^{j}(\sigma_{n+1}(t-\gamma)-p/2)-U^{j}(\mathfrak{m}^{j}_{n+1})>\mathfrak{A},
	\end{aligned}
	\]
	\[
	U^{j}(\sigma^{j}_{n})-U^{j}(\mathfrak{m}^{j}_{n})<\mathfrak{A},
	\]
	and 
	\[
	U^{j}(\mathfrak{m}^{j}_{n})>U^{j}(\mathfrak{m}^{j}_{n+1}).
	\]
	Since $\gamma+t_\epsilon-t\to\gamma>0$, Proposition~\ref{p_fdd} yields 
	\[
	\lim_{\epsilon\to0}\inf_{x\in\mathcal{J}}\mathbb{P}\left[\bm{y}^{j,x}_{\epsilon}\left(\theta_{\epsilon}(\gamma+t_\epsilon-t)\right)\in[\mathfrak{m}^j_{n+1}-r/2,\mathfrak{m}^{j}_{n+1}+r/2]\right]=1.
	\]
	By \eqref{eq:pf_l_main3-2} and \eqref{e_LR-cri}, $[\mathfrak{m}_{n+1}^j-r/2,\mathfrak{m}_{n+1}^j+r/2]\subset\mathcal{E}_{n+1}^r(t)$.
	Consequently, for $j\in\{{\rm L},{\rm R}\}$,
	\begin{equation}
		\lim_{\epsilon\to0}\inf_{y\in\mathcal{J}}\mathbb{P}\left[\bm{y}^{j,y}_\epsilon\left(\theta_\epsilon(\gamma+t_\epsilon-t)\right)\in\mathcal{E}_{n+1}^r(t)\right]=1.\label{eq:pf_l_main3-6}
	\end{equation}
	
	For sufficiently small $\epsilon$, $s_\epsilon<t-\gamma<t_\epsilon<t+\gamma$.
	 On the event $\{{\bf H}_{\{\sigma_{n-1}(\cdot)+p,\sigma_{n+1}(\cdot)-p\}}\left(\bm{x}^{s_\epsilon,x}_{\epsilon}\right)>\theta_{\epsilon}(t_{\epsilon}-s_\epsilon)\}$,
	we have 
	\[
	\sigma_{n-1}(t-\gamma)+p\le\bm{x}^{s_\epsilon,x}_{\epsilon}\left(\theta_{\epsilon}(t-\gamma-s_\epsilon)\right)\le\sigma_{n+1}(t-\gamma)-p
	\]
	so that	$\bm{x}^{s_\epsilon,x}_{\epsilon}\left(\theta_{\epsilon}(t-\gamma-s_\epsilon)\right)\in\mathcal{J}$.
	Moreover, by \eqref{eq: l_main3-boundary}, for $v\in[t-\gamma,t+\gamma]$,
	\[
	\sigma_{n-1}(t-\gamma)+\frac{p}{2}<\sigma_{n-1}(v)+p<\sigma_{n+1}(v)-p<\sigma_{n+1}(t-\gamma)-\frac{p}{2}.
	\]
	Thus, on the same event, the shifted process starting at time $t-\gamma$
	remains inside the fixed interval $\mathcal{J}$ until time $\theta_{\epsilon}(\gamma+t_{\epsilon}-t)$.
	Consequently, the comparison \eqref{eq: l_main3-comparison} is valid
	throughout this time interval. Applying the Markov property at time
	$\theta_{\epsilon}(t-\gamma-s_\epsilon)$ and using \eqref{eq: l_main3-comparison},
	\[
	\begin{aligned} \sup_{x\in\mathcal{K}}\mathbb{P}\left[\bm{x}^{s_\epsilon,x}_{\epsilon}(\theta_{\epsilon}(t_{\epsilon}-s_\epsilon))\notin\mathcal{E}^{r}_{n+1}(t)\right]
		& \le\sup_{x\in\mathcal{K}}\mathbb{P}\left[{\bf H}_{\{\sigma_{n-1}(\cdot)+p,\sigma_{n+1}(\cdot)-p\}}\left(\bm{x}^{s_\epsilon,x}_{\epsilon}\right)\le\theta_{\epsilon}(t_{\epsilon}-s_\epsilon)\right]\\
		& \quad+\sup_{y\in\mathcal{J}}\mathbb{P}\left[\bm{y}^{{\rm L},y}_{\epsilon}\left(\theta_{\epsilon}[\gamma+t_{\epsilon}-t]\right)\notin\mathcal{E}^{r}_{n+1}(t)\right]\\
		& \quad+\sup_{y\in\mathcal{J}}\mathbb{P}\left[\bm{y}^{{\rm R},y}_{\epsilon}\left(\theta_{\epsilon}[\gamma+t_{\epsilon}-t]\right)\notin\mathcal{E}^{r}_{n+1}(t)\right].
	\end{aligned}
	\]
	The first term converges to $0$ by \eqref{eq:pf_l_main3-1}, while
	the last two terms converge to $0$ by \eqref{eq:pf_l_main3-6}.
	This proves the first assertion.
	The second assertion follows by symmetry.
\end{proof}

\subsection{Proofs in the double-well setting}
\label{subsec: pf_double}

The proofs of Lemmas~\ref{l_main1}--\ref{l_main3} in the double-well setting
use the same comparison arguments with auxiliary boundaries
\[
\widehat{\sigma}_0(t):=-L,\qquad
\widehat{\sigma}_1(t):=\sigma(t),\qquad
\widehat{\sigma}_2(t):=L.
\]
By time periodicity and the growth condition \eqref{eq: growth}, we may choose
$L>0$ sufficiently large that $\mathcal{K}\subset(-L,L)$ and
\[
\begin{aligned}
	\inf_{v\in\mathbb R}
	\{U(v,-L)-U(v,\mathfrak m_1(v))\}
	&>\mathfrak A+1,\\
	\inf_{v\in\mathbb R}
	\{U(v,L)-U(v,\mathfrak m_2(v))\}
	&>\mathfrak A+1.
\end{aligned}
\]
The exterior boundaries $\widehat{\sigma}_0(\cdot)$ and $\widehat{\sigma}_2(\cdot)$ need not be critical points: the proofs use only their continuity, monotonicity of the potential between each
exterior boundary and the adjacent minimum, and the barrier
inequalities, all of which hold here.

For Lemmas~\ref{l_main1} and \ref{l_main2}, use
$(n,k)=(1,1)$, $(2,2)$, and $(1,2)$ for their three assertions, respectively.
In Lemma~\ref{l_main1}, choose $L-p\ge\ell$: confinement to the given interval implies confinement to the larger one.
In Lemma~\ref{l_main2}, set $\ell=L-p$.
For Lemma~\ref{l_main3}, apply the two-well argument used in the multiple-well setting.

\subsection{Proof of Lemma~\ref{l_main4}}

\label{sec: t2}

\begin{proof}[Proof of Lemma~\ref{l_main4}]
	Suppose that $U$ satisfies the assumptions of Section~\ref{sec: Double}.
	By symmetry, we prove only the first assertion.
	
	Fix $s\in\mathbb{R}$, $\alpha,r>0$, and a compact set $\mathcal{K}\subset(-\infty,\sigma(s))$,
	and suppose that $\mathfrak{A}>D_{1}(s)$. We assume that $r>0$ is
	sufficiently small that 
	\begin{equation}
		\sigma(s)<\mathfrak{m}_{2}(s)-r.\label{eq: pf_l_main4}
	\end{equation}
	Choose a point $\mathfrak{p}$ such that 
	\begin{equation}
		\sigma(s)<\mathfrak{m}_{2}(s)-r<\mathfrak{p}<\mathfrak{m}_{2}(s).\label{eq: pf_l_main4-1}
	\end{equation}
	By compactness of $\mathcal{K}$ and continuity of $\sigma$, $\mathfrak{m}_2$, and $D_1$, choose small $\gamma,\eta\in(0,\alpha)$ such that, for $v\in[s-\eta,s+\eta+\gamma]$,
	\[
	\sup\mathcal{K}<\mathfrak{m}_{2}(v)-r<\mathfrak{p}<\mathfrak{m}_{2}(v) \quad \text{and} \quad D_{1}(v)<\mathfrak{A}.
	\]
	
	By Lemma~\ref{l_main2}-(3), after decreasing $\eta>0$ if necessary,
	there exists $\ell>0$ such that 
	\begin{equation}
		\lim_{\epsilon\to0}\sup_{|v|\le\eta}\sup_{x\in\mathcal{K}}\mathbb{P}\left[{\bf H}_{\{-\ell,\ell\}}(\bm{x}^{s+v,x}_{\epsilon})\le\theta_{\epsilon}\gamma\right]=0.\label{eq: pf_l_main4-3}
	\end{equation}
	By increasing $\ell$ if necessary, we may assume $\mathcal{K}\subset(-\ell,\ell)$ and $-\ell<\mathfrak{m}_1(v) < \sigma(v) < \mathfrak{m}_2(v)<\ell$ for all $v\in[s-\eta,s+\eta+\gamma]$. Choose $\delta>0$ sufficiently small, and decrease $\eta,\gamma>0$ if necessary, so
	that Condition $\mathfrak{C}([s-\eta,s+\eta+\gamma],[-\ell,\ell],\delta,\delta/3)$
	holds. Let $U^{{\rm L}}:\mathbb{R}\to\mathbb{R}$ and $\bm{y}^{{\rm L},y}_{\epsilon}(\cdot)$
	be the lower comparison potential and the associated time-homogeneous
	process given by Lemma~\ref{l_LR}. Then, for every $v\in[-\eta,\eta]$
	and $x\in[-\ell,\ell]$, 
	\begin{equation}
		\bm{y}^{{\rm L},x}_{\epsilon}(w)\le\bm{x}^{s+v,x}_{\epsilon}(w)\ \text{for all}\ w\in\left[0,\theta_{\epsilon}\gamma\wedge{\bf H}_{\{-\ell,\ell\}}(\bm{x}^{s+v,x}_{\epsilon})\right].\label{eq: pf_l_main4-comparison}
	\end{equation}
	
	Denote the three critical points of $U^{{\rm L}}$ by $\mathfrak{m}^{{\rm L}}_{1}<\sigma^{{\rm L}}<\mathfrak{m}^{{\rm L}}_{2}$.
	By \eqref{e_LR-depth} at $y=\sigma^{\rm L}$ and time $s$,
	\[
	U^{{\rm L}}(\sigma^{{\rm L}})-U^{{\rm L}}(\mathfrak{m}^{{\rm L}}_{1}) \le D_1(s) +C\delta + \left|U(s,\sigma^{\rm L})-U(s,\sigma(s))\right|.
	\]
	By \eqref{e_LR-cri}, $|\sigma^{\rm L}-\sigma(s)|<\delta/2$ and $|\mathfrak{m}_2^{\rm L}-\mathfrak{m}_2(s)|<\delta/2$.
	Since $D_1(s)<\mathfrak{A}$ and $\sigma(s)<\mathfrak{p}<\mathfrak{m}_2(s)$, continuity allows us to choose $\delta>0$ sufficiently small, and then decrease $\eta$ and $\gamma$ if necessary, so
	that
	\[
	U^{{\rm L}}(\sigma^{{\rm L}})-U^{{\rm L}}(\mathfrak{m}^{{\rm L}}_{1})<\mathfrak{A} \quad \text{and} \quad \sigma^{{\rm L}}<\mathfrak{p}<\mathfrak{m}^{{\rm L}}_{2}.
	\]
	
	We next show that 
	\begin{equation}
		\lim_{\epsilon\to0}\inf_{x\in\mathcal{K}}\mathbb{P}\left[{\bf H}_{\mathfrak{p}}(\bm{y}^{{\rm L},x}_{\epsilon})\le\theta_{\epsilon}\gamma\right]=1.\label{eq: pf_l_main4-4}
	\end{equation}
	Choose $A_{0}>\ell$ sufficiently large that 
	\begin{equation}
		U^{{\rm L}}(-A_{0})-U^{{\rm L}}(\mathfrak{m}^{{\rm L}}_{1})>\mathfrak{A}+1.\label{eq: pf_l_main4-5}
	\end{equation}
	We can construct a Morse function $F:\mathbb{R}\to\mathbb{R}$ with the following properties:
	\begin{itemize}
		\item $F(z)=U^{{\rm L}}(z)$ for $z\in[-A_{0},\mathfrak{p}]$. 
		\item Its only critical points are $\mathfrak{m}^{{\rm L}}_{1}<\sigma^{{\rm L}}<\tilde{\mathfrak{m}}$,
		where $\tilde{\mathfrak{m}}>\mathfrak{p}\vee\mathfrak{m}_2(s)$  is a nondegenerate
		local minimum and $F(\tilde{\mathfrak{m}})<F(\mathfrak{m}^{{\rm L}}_{1})$.
		\item For some $R>0$ and constants $C_-$, $C_+$,
		\[
		\begin{aligned}
			& F(x) = x^2 + C_- \quad ; \quad x<-R,\\
			& F(x) = x^2 + C_+ \quad ; \quad x>R.
		\end{aligned}
		\]
		In particular, $F$ satisfies the growth condition \eqref{eq: growth2}.
	\end{itemize}
	Choose $A_{1}>\tilde{\mathfrak{m}}$ sufficiently large that 
	\begin{equation}
		F(A_{1})-F(\tilde{\mathfrak{m}})>\mathfrak{A}+1.\label{eq: pf_l_main4-6}
	\end{equation}
	
	Let $\tilde{\bm{y}}^{x}_{\epsilon}(\cdot)$ be the diffusion process
	defined by 
	\[
	\begin{aligned}{\rm d}\tilde{\bm{y}}^{x}_{\epsilon}(t) & =-F'(\tilde{\bm{y}}^{x}_{\epsilon}(t)){\rm d}t+\sqrt{2\epsilon}{\rm d}B_{t},\\
		\tilde{\bm{y}}^{x}_{\epsilon}(0) & =x.
	\end{aligned}
	\]
	By \eqref{eq: pf_l_main4-5} and \eqref{eq: pf_l_main4-6}, Proposition~\ref{p_FW}
	gives 
	\begin{equation}
		\lim_{\epsilon\to0}\sup_{x\in\mathcal{K}}\mathbb{P}\left[{\bf H}_{\{-A_{0},A_{1}\}}(\tilde{\bm{y}}^{x}_{\epsilon})\le\theta_{\epsilon}\gamma\right]=0.\label{eq: pf_l_main4-7}
	\end{equation}
	Moreover, since $F=U^{{\rm L}}$ on $[-A_{0},\mathfrak{p}]$ and $\sigma^{{\rm L}}<\mathfrak{p}$,
	we have 
	\[
	F(\sigma^{{\rm L}})-F(\mathfrak{m}^{{\rm L}}_{1})=U^{{\rm L}}(\sigma^{{\rm L}})-U^{{\rm L}}(\mathfrak{m}^{{\rm L}}_{1})<\mathfrak{A}.
	\]
	Since $F(\mathfrak{m}^{{\rm L}}_{1})>F(\tilde{\mathfrak{m}})$,
	Proposition~\ref{p_fdd} applies. Choose $\rho>0$ sufficiently small
	that $\mathfrak{p}<\tilde{\mathfrak{m}}-\rho$. Then, 
	\[
	\lim_{\epsilon\to0}\inf_{x\in\mathcal{K}}\mathbb{P}\left[\tilde{\mathfrak{m}}-\rho\le\tilde{\bm{y}}^{x}_{\epsilon}(\theta_{\epsilon}\gamma)\le\tilde{\mathfrak{m}}+\rho\right]=1.
	\]
	Since $x<\mathfrak{p}$ for every $x\in\mathcal{K}$, continuity of
	the sample paths implies 
	\begin{equation}
		\lim_{\epsilon\to0}\inf_{x\in\mathcal{K}}\mathbb{P}\left[{\bf H}_{\mathfrak{p}}(\tilde{\bm{y}}^{x}_{\epsilon})\le\theta_{\epsilon}\gamma\right]=1.\label{eq: pf_l_main4-8}
	\end{equation}
	
	Coupled by the same Brownian motion, $\tilde{\bm{y}}^x_\epsilon$ and $\bm{y}^{{\rm L},x}_\epsilon$ coincide until hitting $-A_0$ or $\mathfrak{p}$, since $F=U^{\rm L}$ on $[-A_0,\mathfrak{p}]$.
	The probability that $\tilde{\bm{y}}^x_\epsilon$ hits $-A_0$ before $\theta_\epsilon\gamma$ vanishes by \eqref{eq: pf_l_main4-7}; hence \eqref{eq: pf_l_main4-8} proves \eqref{eq: pf_l_main4-4}.
	
	By \eqref{eq: pf_l_main4-comparison}, the original process reaches $\mathfrak{p}$ no later than the lower comparison process unless it first exits $(-\ell,\ell)$.
	Combining \eqref{eq: pf_l_main4-3} and \eqref{eq: pf_l_main4-4} therefore gives
	\begin{equation}
		\lim_{\epsilon\to0}\inf_{|v|\le\eta}\inf_{x\in\mathcal{K}}\mathbb{P}\left[{\bf H}_{\mathfrak{p}}(\bm{x}^{s+v,x}_{\epsilon})\le\theta_{\epsilon}\gamma\right]=1.\label{eq: pf_l_main4-9}
	\end{equation}
	
	By the choices of $\eta$ and $\gamma$ following \eqref{eq: pf_l_main4-1},
	for $v\in[-\eta,\eta]$ and $0\le a\le\gamma$, we have $s+v+a\in[s-\eta,s+\eta+\gamma]$ so that
	\[
	\mathfrak{m}_2(s+v+a)-r<\mathfrak{p}\quad\text{for}\ a\in[0,\gamma].
	\]
	Moreover, 
	\[
	x<\mathfrak{m}_{2}(s+v)-r\quad\text{for every}\ x\in\mathcal{K}.
	\]
	Therefore, if $\bm{x}^{s+v,x}_{\epsilon}$
	reaches $\mathfrak{p}$ by time $\theta_{\epsilon}\gamma$, it must
	first hit the moving point
	\[
	w \mapsto \mathfrak{m}_{2}(s+v+w/\theta_\epsilon)-r.
	\] Hence,
	\[
	{\bf H}_{\mathfrak{m}_{2}(\cdot)-r}(\bm{x}^{s+v,x}_{\epsilon})\le{\bf H}_{\mathfrak{p}}(\bm{x}^{s+v,x}_{\epsilon})
	\]
	whenever ${\bf H}_{\mathfrak{p}}(\bm{x}^{s+v,x}_{\epsilon}) \le \theta_{\epsilon}\gamma$. It follows
	from \eqref{eq: pf_l_main4-9} that 
	\[
	\lim_{\epsilon\to0}\sup_{|v|\le\eta}\sup_{x\in\mathcal{K}}\mathbb{P}\left[{\bf H}_{\mathfrak{m}_{2}(\cdot)-r}(\bm{x}^{s+v,x}_{\epsilon})>\theta_{\epsilon}\gamma\right]=0.
	\]
	Since $\gamma<\alpha$, this proves the first assertion. The second assertion follows by symmetry.
\end{proof}

\appendix
\section{Proof of Lemma~\ref{l_LR}}
\label{app_LR}

We construct $U^{{\rm R}}$ through its drift $b^{{\rm R}}=-(U^{{\rm R}})'$; the construction of $U^{{\rm L}}$ is analogous. For
$x\in[p,q]$, define 
\[
\begin{aligned}f(x) & :=\sup_{v\in I}\{-\partial_{x}U(v,x)\}=-\inf_{v\in I}\partial_{x}U(v,x),\\
	h(x) & :=\inf_{v\in I}\{-\partial_{x}U(v,x)\}=-\sup_{v\in I}\partial_{x}U(v,x).
\end{aligned}
\]
Note that for $y,z\in[p,q]$, 
\[
\begin{aligned}f(y)-f(z) & =\sup_{v\in I}\{-\partial_{x}U(v,y)\}-\sup_{v\in I}\{-\partial_{x}U(v,z)\}\\
	& \le\sup_{v\in I}\{-\partial_{x}U(v,y)+\partial_{x}U(v,z)\}\\
	& \le\sup_{v\in I}|-\partial_{x}U(v,y)+\partial_{x}U(v,z)|.
\end{aligned}
\]
By interchanging the roles of $y$ and $z$, 
\[
|f(y)-f(z)|\le\sup_{v\in I}|-\partial_{x}U(v,y)+\partial_{x}U(v,z)|.
\]
Since $\partial_{x}U:[a,b]\times[p,q]\to\mathbb{R}$ is uniformly
continuous, $f$ is continuous as well.
The same argument proves continuity of  $h$.

By condition $\mathfrak{C}(I,\mathcal{K},\delta,\delta/3)$-(2), 
\[
0\le f(x)-h(x)\le\frac{\delta}{3},
\]
so that 
\[
h(x)+\frac{\delta}{2}-f(x)\ge\frac{\delta}{6}.
\]
Let 
\[
\alpha_{i}:=\inf_{v\in I}\mathfrak{c}_{i}(v),\quad\beta_{i}:=\sup_{v\in I}\mathfrak{c}_{i}(v),
\]
and 
\[
\alpha_{0}=\beta_{0}:=p,\quad\alpha_{n+1}=\beta_{n+1}:=q.
\]
For all $i\in\llbracket1,n\rrbracket$, $y\in(\beta_{i},\alpha_{i+1})$, and
$s\in I$, 
\[
\begin{cases}
	\mathfrak{c}_{i}(s)<y<\mathfrak{c}_{i+1}(s) & \text{if}\ i<n,\\
	\mathfrak{c}_{n}(s)<y<q & \text{if}\ i=n.
\end{cases}
\]
By condition $\mathfrak{C}(I,\mathcal{K},\delta,\delta/3)$-(4), 
\[
\alpha_{1}\le\beta_{1}<\alpha_{2}\le\beta_{2}<\cdots<\alpha_{n}\le\beta_{n},
\]
and by $\mathfrak{FC}(I,\delta)$, 
\[
p<\alpha_{1}\quad\text{and}\quad\beta_{n}<q.
\]
Also, by condition $\mathfrak{C}(I,\mathcal{K},\delta,\delta/3)$-(3), for every $s\in I$,
\[
\alpha_{i},\beta_{i}\in[\mathfrak{c}_{i}(s)-\delta/3,\mathfrak{c}_{i}(s)+\delta/3]\quad;\quad i\in\llbracket1,n\rrbracket.
\]

Suppose that $\mathfrak{c}_{i}(\cdot)$ is a local minimum. Since
\[
\begin{cases}
	\mathfrak{c}_{i}(v)\le\beta_{i}<\alpha_{i+1}\le\mathfrak{c}_{i+1}(v)\qquad\text{for every}\ v\in I, & i<n,\\
	\mathfrak{c}_{n}(v)\le\beta_{n}<\alpha_{n+1}=q\qquad\text{for every}\ v\in I, & i=n,
\end{cases}
\]
and there is no critical point between $\mathfrak{c}_{i}(\cdot)$
and $\mathfrak{c}_{i+1}(\cdot)$ or between $\mathfrak{c}_{n}(\cdot)$
and $q$, 
\[
-\partial_{x}U(v,\beta_{i})\le0\qquad\text{for every}\ v\in I.
\]
On the other hand, since $I$ is compact and $\mathfrak{c}_{i}(\cdot)$
is continuous, there exists $v_{i}\in I$ such that 
\[
\mathfrak{c}_{i}(v_{i})=\beta_{i}.
\]
Therefore, 
\[
-\partial_{x}U(v_{i},\beta_{i})=0.
\]
It follows that 
\[
f(\beta_{i})=\sup_{v\in I}\{-\partial_{x}U(v,\beta_{i})\}=0.
\]
By the same reasoning as above, if $\mathfrak{c}_{i}(\cdot)$ is a
local maximum, 
\[
f(\alpha_{i})=0.
\]

We now determine the sign of $f$ on all relevant intervals. Fix $i\in\llbracket1,n\rrbracket$
and suppose first that $\mathfrak{c}_{i}(\cdot)$ is a local minimum.
Fix $y\in(\alpha_{i-1},\beta_{i})$. If $i=1$, since $I$ is compact
and $\mathfrak{c}_{1}(\cdot)$ is continuous, there exists $v_{y}\in I$
such that $\mathfrak{c}_{1}(v_{y})=\beta_{1}$. Thus, 
\[
p<y<\mathfrak{c}_{1}(v_{y}).
\]
Suppose now that $i>1$. If $y<\alpha_{i}$, choose $v_{y}\in I$
such that $\mathfrak{c}_{i-1}(v_{y})=\alpha_{i-1}$. Then, 
\[
\mathfrak{c}_{i-1}(v_{y})=\alpha_{i-1}<y<\alpha_{i}\le\mathfrak{c}_{i}(v_{y}).
\]
If $y\ge\alpha_{i}$, choose $v_{y}\in I$ such that $\mathfrak{c}_{i}(v_{y})=\beta_{i}$.
Then, 
\[
\mathfrak{c}_{i-1}(v_{y})\le\beta_{i-1}<\alpha_{i}\le y<\beta_{i}=\mathfrak{c}_{i}(v_{y}).
\]
Since $\mathfrak{c}_{i}(\cdot)$ is a local minimum and there is no
critical point either between $p$ and $\mathfrak{c}_{1}(\cdot)$
or between $\mathfrak{c}_{i-1}(\cdot)$ and $\mathfrak{c}_{i}(\cdot)$,
we have 
\[
-\partial_{x}U(v_{y},y)>0.
\]
Therefore, 
\[
f(y)=\sup_{v\in I}\{-\partial_{x}U(v,y)\}\ge-\partial_{x}U(v_{y},y)>0.
\]

Next, fix $y\in(\beta_{i},\alpha_{i+1})$. Then, 
\[
\begin{cases}
	\mathfrak{c}_{i}(v)< y <\mathfrak{c}_{i+1}(v)\qquad\text{for every}\ v\in I, & i<n,\\
	\mathfrak{c}_{n}(v)< y <q\qquad\text{for every}\ v\in I, & i=n.
\end{cases}
\]
Since $\mathfrak{c}_{i}(\cdot)$ is a local minimum and there is no
critical point either between $\mathfrak{c}_{i}(\cdot)$ and $\mathfrak{c}_{i+1}(\cdot)$
or between $\mathfrak{c}_{n}(\cdot)$ and $q$, we have 
\[
-\partial_{x}U(v,y)<0\quad\text{for every}\ v\in I.
\]
Since $I$ is compact and $-\partial_{x}U$ is continuous in time,
there exists $v_{y}\in I$ such that 
\[
-\partial_{x}U(v_{y},y)=\sup_{v\in I}\{-\partial_{x}U(v,y)\}
\]
so that 
\[
f(y)=\sup_{v\in I}\{-\partial_{x}U(v,y)\}<0.
\]

\begin{figure}
	\centering \begin{tikzpicture}[x=0.9cm,y=1.4cm,>=stealth]
		
		% key points
		\def\p{0.6}
		\def\aone{1.4}
		\def\bone{2.2}
		\def\atwo{3.6}
		\def\btwo{4.3}
		\def\athree{5.8}
		\def\bthree{6.6}
		\def\afour{8.0}
		\def\bfour{8.8}
		\def\afive{10.4}
		\def\bfive{11.1}
		\def\q{13.5}
		
		% shaded swept intervals [alpha_i,beta_i]
		\fill[gray!15] (\aone,-0.85) rectangle (\bone,1.65);
		\fill[gray!15] (\atwo,-0.85) rectangle (\btwo,1.65);
		\fill[gray!15] (\athree,-0.85) rectangle (\bthree,1.65);
		\fill[gray!15] (\afour,-0.85) rectangle (\bfour,1.65);
		\fill[gray!15] (\afive,-0.85) rectangle (\bfive,1.65);
		
		% x-axis only
		\draw[->] (0,0) -- (14.4,0) node[right] {$x$};
		\draw[dashed,gray] (0,0) -- (14.1,0);
		
		% labels below axis
		\node[below] at (\p,0) {$\beta_0$};
		
		\node[below] at (\aone,0) {$\alpha_1$};
		\node[below] at (\bone,0) {$\beta_1$};
		
		\node[below] at (\atwo,0) {$\alpha_2$};
		\node[below] at (\btwo,0) {$\beta_2$};
		
		\node[below] at (\athree,0) {$\alpha_3$};
		\node[below] at (\bthree,0) {$\beta_3$};
		
		\node[below] at (\afour,0) {$\alpha_4$};
		\node[below] at (\bfour,0) {$\beta_4$};
		
		\node[below] at (\afive,0) {$\alpha_5$};
		\node[below] at (\bfive,0) {$\beta_5$};
		
		\node[below] at (\q,0) {$\alpha_6$};
		
		% labels for min / max strips
		\node at ({(\aone+\bone)/2},1.45) {\small min};
		\node at ({(\atwo+\btwo)/2},1.45) {\small max};
		\node at ({(\athree+\bthree)/2},1.45) {\small min};
		\node at ({(\afour+\bfour)/2},1.45) {\small max};
		\node at ({(\afive+\bfive)/2},1.45) {\small min};
		
		% lower boundary f
		% zeros at beta_1, alpha_2, beta_3, alpha_4, beta_5
		\draw[very thick,blue]
		plot[smooth] coordinates{
			(\p,0.42)
			(\aone,0.20)
			(\bone,0.00)
			(2.9,-0.45)
			(\atwo,0.00)
			(\btwo,0.20)
			(5.0,0.42)
			(\athree,0.20)
			(\bthree,0.00)
			(7.2,-0.45)
			(\afour,0.00)
			(\bfour,0.20)
			(9.7,0.42)
			(\afive,0.20)
			(\bfive,0.00)
			(\q,-0.42)
		};
		\node[blue,above left] at (1.0,0.40) {$f$};
		
		% upper boundary h + delta/2
		\draw[very thick,red]
		plot[smooth] coordinates{
			(\p,1.08)
			(\aone,0.75)
			(\bone,0.92)
			(2.9,0.18)
			(\atwo,0.62)
			(\btwo,0.82)
			(5.0,0.95)
			(\athree,0.70)
			(\bthree,0.92)
			(7.2,0.18)
			(\afour,0.62)
			(\bfour,0.82)
			(9.7,0.95)
			(\afive,0.70)
			(\bfive,0.92)
			(\q,0.18)
		};
		\node[red,above left] at (1.15,1.03) {$h+\delta/2$};
		
	\end{tikzpicture}\caption{Graphs of $f$ and $h+\delta/2$ in the case of five critical points
		$\mathfrak{c}_{1},\dots,\mathfrak{c}_{5}$. Here, $\mathfrak{c}_{1}$,
		$\mathfrak{c}_{3}$, and $\mathfrak{c}_{5}$ are local minima, whereas
		$\mathfrak{c}_{2}$ and $\mathfrak{c}_{4}$ are local maxima.}
	\label{fig_LR} 
\end{figure}
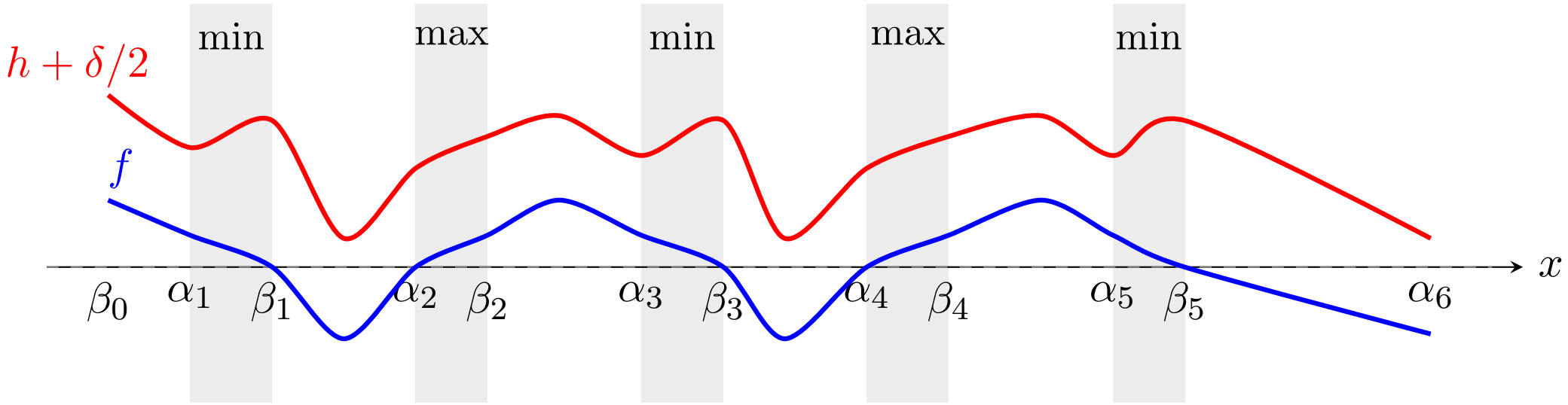

In summary, we have the following (cf. Figure~\ref{fig_LR}):
\begin{itemize}
	\item For every $x\in[p,q]$, 
	\[
	h(x)+\frac{\delta}{2}-f(x)\ge\frac{\delta}{6}>0.
	\]
	\item $p=\beta_{0}<\alpha_{1}\le\beta_{1}<\alpha_{2}\le\beta_{2}<\cdots<\alpha_{n}\le\beta_{n}<\alpha_{n+1}=q$. 
	\item We have 
	\[
	\begin{cases}
		f(\beta_{i})=0,\qquad h(\beta_{i})+\frac{\delta}{2}\ge\frac{\delta}{6}>0, & \mathfrak{c}_{i}(\cdot)\ \text{is a local minimum},\\
		f(\alpha_{i})=0,\qquad h(\alpha_{i})+\frac{\delta}{2}\ge\frac{\delta}{6}>0, & \mathfrak{c}_{i}(\cdot)\ \text{is a local maximum}.
	\end{cases}
	\]
	\item We have 
	\[
	f(x)>0\qquad\text{for }x\in(p,\beta_{1}),
	\]
	and 
	\[
	f(x)<0\qquad\text{for }x\in(\beta_{n},q).
	\]
	\item If $\mathfrak{c}_{i}(\cdot)$ is a local minimum, then 
	\[
	f(x)<0\qquad\text{for }x\in(\beta_{i},\alpha_{i+1}),
	\]
	whereas if $\mathfrak{c}_{i}(\cdot)$ is a local maximum, then 
	\[
	f(x)>0\qquad\text{for }x\in(\alpha_{i},\beta_{i+1}).
	\]
	In particular, for every $i\in\llbracket1,n\rrbracket$ and $x\in[\alpha_{i},\beta_{i}]$,
	\[
	f(x)\ge0,\qquad h(x)+\frac{\delta}{2}\ge\frac{\delta}{6}>0.
	\]
\end{itemize}

By the continuity of $f$ and $h$, we may choose points $\mathfrak{c}^{{\rm R}}_{i}$
sufficiently close to $\beta_{i}$ from the right when $\mathfrak{c}_{i}(\cdot)$
is a local minimum, and sufficiently close to $\alpha_{i}$ from the
left when $\mathfrak{c}_{i}(\cdot)$ is a local maximum so that 
\[
\mathfrak{c}^{{\rm R}}_{1}<\cdots<\mathfrak{c}^{{\rm R}}_{n},
\]
\[
\begin{cases}
	\mathfrak{c}^{{\rm R}}_{i}\in(\beta_{i},\beta_{i}+\delta/6)\cap(\beta_{i},\alpha_{i+1}) & \text{if}\ \mathfrak{c}_{i}(\cdot)\ \text{is a local minimum,}\\
	\mathfrak{c}^{{\rm R}}_{i}\in(\alpha_{i}-\delta/6,\alpha_{i})\cap(\beta_{i-1},\alpha_{i}) & \text{if}\ \mathfrak{c}_{i}(\cdot)\ \text{is a local maximum},
\end{cases}
\]
and 
\[
f(\mathfrak{c}^{{\rm R}}_{i})<0<h(\mathfrak{c}^{{\rm R}}_{i})+\frac{\delta}{2}.
\]

Then, there exists a smooth function $b^{{\rm R}}:[p,q]\to\mathbb{R}$
that satisfies the following. 
\begin{itemize}
	\item For all $x\in[p,q]$, 
	\[
	f(x)<b^{{\rm R}}(x)<h(x)+\delta/2.
	\]
	\item $b^{{\rm R}}$ has exactly $n$ zeros 
	\[
	\mathfrak{c}^{{\rm R}}_{1}<\cdots<\mathfrak{c}^{{\rm R}}_{n},
	\]
	such that for $i\in\llbracket1,n\rrbracket$, 
	\[
	(b^{{\rm R}})'(\mathfrak{c}^{{\rm R}}_{i})\ne0,
	\]
	and 
	\[
	\begin{cases}
		\mathfrak{c}^{{\rm R}}_{i}\in(\beta_{i},\beta_{i}+\delta/6) & \text{if}\ \mathfrak{c}_{i}(\cdot)\ \text{is a local minimum},\\
		\mathfrak{c}^{{\rm R}}_{i}\in(\alpha_{i}-\delta/6,\alpha_{i}) & \text{if}\ \mathfrak{c}_{i}(\cdot)\ \text{is a local maximum}.
	\end{cases}
	\]
	\item For $x\in(p,\mathfrak{c}^{{\rm R}}_{1})$, $b^{{\rm R}}(x)>0$. 
	\item For $i\in\llbracket1,n-1\rrbracket$, if $x\in(\mathfrak{c}^{{\rm R}}_{i},\mathfrak{c}^{{\rm R}}_{i+1})$
	and $\mathfrak{c}_{i}(\cdot)$ is a local minimum, then $b^{{\rm R}}(x)<0$. 
	\item For $i\in\llbracket1,n-1\rrbracket$, if $x\in(\mathfrak{c}^{{\rm R}}_{i},\mathfrak{c}^{{\rm R}}_{i+1})$
	and $\mathfrak{c}_{i}(\cdot)$ is a local maximum, then $b^{{\rm R}}(x)>0$. 
	\item For $x\in(\mathfrak{c}^{{\rm R}}_{n},q)$, $b^{{\rm R}}(x)<0$. 
\end{itemize}
In particular, for every $s\in I$,
\[
\begin{cases}
	\mathfrak{c}^{{\rm R}}_{i}\in(\beta_{i},\beta_{i}+\delta/6)\subset(\mathfrak{c}_{i}(s)-\delta/3,\mathfrak{c}_{i}(s)+\delta/2) & \text{if}\ \mathfrak{c}_{i}(\cdot)\ \text{is a local minimum},\\
	\mathfrak{c}^{{\rm R}}_{i}\in(\alpha_{i}-\delta/6,\alpha_{i})\subset(\mathfrak{c}_{i}(s)-\delta/2,\mathfrak{c}_{i}(s)+\delta/3) & \text{if}\ \mathfrak{c}_{i}(\cdot)\ \text{is a local maximum},
\end{cases}
\]
so that for all $i\in\llbracket1,n\rrbracket$ and $s\in I$, 
\[
\mathfrak{c}^{{\rm R}}_{i}\in(\mathfrak{c}_{i}(s)-\delta/2,\mathfrak{c}_{i}(s)+\delta/2).
\]
Moreover, for every $s \in I$,
\[
\left(\mathfrak{c}_i(s)-\delta/2,\mathfrak{c}_i(s)+\delta/2\right) \subset \left(\inf_{v\in I}\mathfrak{c}_{i}(v)-\delta,\sup_{v\in I}\mathfrak{c}_{i}(v)+\delta\right),
\]
so $\mathfrak{c}_i^{\rm R}$ belongs to the interval on the right.

Because the first and last critical points are minima, $b^{{\rm R}}$
is positive near $p$ and negative near $q$. We can therefore extend
$b^{{\rm R}}$ smoothly to $\mathbb{R}$, without introducing any
additional zero, so that
\[
b^{\rm R}(x)=-2x
\qquad\text{for }|x|>R,
\]
for some $R>\max\{|p|,|q|\}$.
Define
\[
U^{{\rm R}}(x):=-\int^{x}_{0}b^{{\rm R}}(z){\rm d}z.
\]
Then there exist constants $C_-$ and $C_+$ such that
\[
U^{\rm R}(x)=
\begin{cases}
	x^2+C_-, & x<-R,\\
	x^2+C_+, & x>R.
\end{cases}
\]
This implies that $U^{\rm R}$ satisfies
the growth condition \eqref{eq: growth2}.
Moreover, $\mathfrak{c}^{{\rm R}}_{1}<\cdots<\mathfrak{c}^{{\rm R}}_{n}$
are precisely the critical points of $U^{{\rm R}}$, and $-(U^{{\rm R}})'=b^{{\rm R}}$.
Thus $U^{{\rm R}}$ satisfies the first two assertions
and the right-hand inequality of the third assertion:
\[
\sup_{v\in I}\{-\partial_{x}U(v,y)\}\le-\left(U^{{\rm R}}\right)'(y).
\]

For $y\in[p,q]$, $i\in\llbracket1,n\rrbracket$, and $s\in I$, 
\[
\begin{aligned}U^{{\rm R}}(y)-U^{{\rm R}}(\mathfrak{c}^{{\rm R}}_{i}) & =-\int^{y}_{\mathfrak{c}^{{\rm R}}_{i}}b^{{\rm R}}(z){\rm d}z\\
	& =\int^{y}_{\mathfrak{c}_{i}(s)}\partial_{x}U(s,z){\rm d}z-\int^{y}_{\mathfrak{c}^{{\rm R}}_{i}}\{b^{{\rm R}}(z)+\partial_{x}U(s,z)\}{\rm d}z-\int^{\mathfrak{c}^{{\rm R}}_{i}}_{\mathfrak{c}_{i}(s)}\partial_{x}U(s,z){\rm d}z.
\end{aligned}
\]
Since 
\[
h(x)\le-\partial_{x}U(s,x)\le f(x)\le b^{{\rm R}}(x)\le h(x)+\delta/2\quad \text{for all}\ x\in[p,q] \ \text{and}\ s\in I,
\]
we have 
\[
\sup_{z\in[p,q]}\sup_{v\in I}\left|b^{{\rm R}}(z)+\partial_{x}U(v,z)\right|\le\frac{\delta}{2}.
\]
Combining this bound with
\[
\left|\mathfrak{c}^{{\rm R}}_{i}-\mathfrak{c}_{i}(v)\right|<\frac{\delta}{2}\quad\text{and}\quad\mathfrak{c}^{{\rm R}}_{i},\mathfrak{c}_{i}(v)\in[p,q] \quad \text{for} \ v\in I,
\]
we obtain, for every $s\in I$,
\[
\left|\left[U^{\rm R}(y)-U^{\rm R}(\mathfrak{c}_i^{\rm R})\right] - \left[U(s,y)-U(s,\mathfrak{c}_i(s))\right]\right| \le \frac{\delta}{2}(q-p) + \frac{\delta}{2}\sup_{z\in[p,q]}\sup_{v\in I} |\partial_x U(v,z)|.
\]
This proves \eqref{e_LR-depth}.

Let $\bm{y}^{{\rm R},x}_{\epsilon}$, $x\in\mathbb{R}$,
be the diffusion processes defined in \eqref{e_LR-y_def}. By construction,
\[
\left(U^{{\rm R}}\right)'(x)=-b^{{\rm R}}(x)\le\inf_{v\in I}\partial_{x}U(v,x)\quad;\quad x\in[p,q].
\]
Therefore, the comparison theorem for one-dimensional SDEs yields
\[
\bm{x}^{s,x}_{\epsilon}(t)\le\bm{y}^{{\rm R},x}_{\epsilon}(t)\ \text{for all}\ x\in[p,q],\ s\in[a,b],\ \text{and}\ t\in\left[0,\theta_{\epsilon}(b-s)\wedge{\bf H}_{\{p,q\}}\left(\bm{x}^{s,x}_{\epsilon}\right)\right].
\]

In the same way, one can construct a lower drift $b^{{\rm L}}:\mathbb{R}\to\mathbb{R}$ and the corresponding potential $U^{{\rm L}}:\mathbb{R}\to\mathbb{R}$,
yielding critical points 
\[
\mathfrak{c}^{{\rm L}}_{1}<\cdots<\mathfrak{c}^{{\rm L}}_{n}
\]
and the associated diffusion satisfying
\[
\bm{y}^{{\rm L},x}_{\epsilon}(t)\le\bm{x}^{s,x}_{\epsilon}(t)\ \text{for all}\ x\in[p,q],\ s\in[a,b],\ \text{and}\ t\in\left[0,\theta_{\epsilon}(b-s)\wedge{\bf H}_{\{p,q\}}\left(\bm{x}^{s,x}_{\epsilon}\right)\right].
\]
This completes the proof.

\begin{acknowledgement*}
J. L. is grateful to IMPA for the invitation and the opportunity for
fruitful discussions. The authors wish to thank C. Maes for
stimulating discussions on resonance.
        
C. L. has been partially supported by FAPERJ CNE E-26/201.117/2021, by
CNPq, Brazil Bolsa de Produtividade em Pesquisa PQ 305779/2022-2, and
by the French National Research Agency (ANR) via Project
ANR-25-CE40-6875-01 (ANR DySLoS).  J. L. has been supported by the
KIAS Individual Grant (HP093101) at the Korea Institute for Advanced
Study, the Basic Science Research Program through the National
Research Foundation of Korea (NRF) funded by the Ministry of Science
and ICT (RS-2026-25599088), and INHA UNIVERSITY Research Grant.

\end{acknowledgement*}

\subsubsection*{Statement on AI use}
We used AI tools to
\begin{itemize}
	\item search the physics literature on persistent currents and summarize relevant papers~\cite{BIL83,LDDB,HJ09,Par98,RSJ16},
	\item identify relevant papers on time-inhomogeneous parabolic PDEs~\cite{TL,KLL,LLZ},
	\item check the mathematical arguments for possible errors,
	\item edit the English and improve the clarity and flow of the exposition, and
	\item create Figure~\ref{fig_LR}.
\end{itemize}

\end{document}